\pdfoutput=1
\documentclass[onefignum,onetabnum]{siamart251216}

\usepackage{amsfonts,amssymb}
\usepackage{mathtools}
\usepackage{mathrsfs}
\usepackage{bm}
\usepackage{array}
\usepackage{graphicx}
\usepackage{placeins}
\usepackage[T1,OT1]{fontenc}
\DeclareTextCommandDefault{\k}[1]{{\fontencoding{T1}\selectfont\k{#1}}}

\renewcommand{\Re}{\operatorname{Re}}

\newsavebox\foobox
\newlength{\foodim}
\newcommand{\slantbox}[2][0]{\mbox{%
        \sbox{\foobox}{#2}%
        \foodim=#1\wd\foobox
        \hskip \wd\foobox
        \hskip -0.5\foodim
        \pdfsave
        \pdfsetmatrix{1 0 #1 1}%
        \llap{\usebox{\foobox}}%
        \pdfrestore
        \hskip 0.5\foodim
}}
\def\Laplace{\slantbox[-.45]{$\mathscr{L}$}}

\headers{Non-Markovian Diffusion and First-Passage Statistics}{S. Aktar, H. La Croix, A. Lindsay, and M. Rasoulzadeh}

\title{Non-Markovian Diffusion and First-Passage Statistics in Multiply Connected Domains: A Multipole Framework}

\author{Shomi Aktar\thanks{Department of Mathematics,
The University of Alabama, Tuscaloosa, AL 35487, USA.}
\and Hunter La Croix\thanks{Department of Applied and Computational Mathematics and Statistics,
University of Notre Dame, Notre Dame, IN 46556, USA.}
\and Alan Lindsay\footnotemark[2]\textsuperscript{ ,}\thanks{NSF-Simons National Institute for Theory and
Mathematics in Biology, Chicago, IL 60611, USA.}
\and Mojdeh Rasoulzadeh\footnotemark[1]\textsuperscript{ ,}\thanks{CONSERVE Research Group, Alabama Water Institute,
The University of Alabama, Tuscaloosa, AL 35487, USA. Corresponding author (\email{mrasoulzadeh@ua.edu}).}}

\begin{document}

\maketitle

\begin{abstract}
Transport of deformable particles, such as dumbbell-shaped polymers
and flexible filaments, through microstructured media can exhibit
non-Fickian behavior due to particle deformation, particle--solid
interactions, and extended residence times near pore-scale
constrictions.
We ask how microstructure and temporal memory together control capture, shielding, and confinement, and develop a semi-analytical framework for non-Markovian diffusion
in unbounded two-dimensional domains containing multiple
non-overlapping circular inclusions, with temporal memory represented
through a continuous-time random walk (CTRW) formulation.
In the Laplace domain, Fourier--Bessel multipole expansions
combined with Graf's addition theorem yield a
linear system for the expansion coefficients.
We consider point-source release in the presence of perfectly
absorbing traps and perfectly reflecting obstacles, for which
particle densities, survival probabilities, and first-passage
statistics are evaluated.
The method exhibits geometric convergence with increasing
multipole order for fixed, disjoint geometries.
For small, well-separated absorbing traps, matched asymptotic
expansions reduce the problem to an $N_T\times N_T$ system that
coincides with the small-radius limit of the monopole truncation.
For the selected parameters, particle capture occurs earlier for the generalized gamma distribution, followed by the exponential and truncated power-law distributions. When the mean waiting times are matched, the cumulative capture curves nearly coincide at moderate times, although differences persist during the early transient.
In configurations with absorbing and reflecting boundaries,
geometry controls access to the traps, while temporal memory
primarily governs the timing of capture.
Temporal memory enters the first-passage-time densities through a rescaling of the Laplace variable. Consequently, under appropriate conditions, the eventual capture fractions are independent of the waiting-time distribution.
\end{abstract}

\begin{keywords}
non-Markovian diffusion, continuous-time random walk,
first-passage statistics, Fourier--Bessel expansion,
geometric shielding, matched asymptotics
\end{keywords}

\begin{MSCcodes}
60K50, 35R09, 35B25, 65N80, 44A10
\end{MSCcodes}

\section{Introduction}
The diffusion of long and deformable particles, such as flexible polymer chains, microplastic fibers, filamentous microorganisms, and rod-shaped bacteria, plays an important role in natural and engineered porous media. Examples include the migration of microplastic fibers through soils and aquifers~\cite{fouty2024,cohen2025}, the movement of bacterial pathogens through plant xylem~\cite{meng2005}, and the transport of macromolecules through biological tissues and synthetic porous networks. Shape and flexibility matter in these settings~\cite{duroure2019}. Flexible DNA molecules settle in the cavities of a patterned medium and only occasionally jump through the holes that connect them~\cite{nykypanchuk2002}. In simulated porous media, stiff active filaments move with little hindrance, whereas flexible ones coil up and get stuck in the pores~\cite{mokhtari2019}. For polymerlike worms, the long-time diffusion depends on how the obstacles are arranged~\cite{sinaasappel2025}. Particle deformation, interactions with solid boundaries, and prolonged residence times near pore-scale constrictions can lead to non-Fickian transport behavior characterized by anomalous spreading and memory effects.
Accurately capturing these features often requires fine and multiscale spatial resolution and sophisticated numerical methods.

Alternatively, probabilistic approaches provide a  flexible framework for describing transport through the evolution of particle-position probability densities over ensembles of trajectories, without explicitly resolving particle deformation,  configuration, and microscale interactions. These models naturally incorporate heterogeneity and mechanisms such as trapping, retention, and straining. Broadly distributed trapping times have been measured for bacteria in porous media~\cite{bhattacharjee2019}. For flexible active filaments, the waiting times between unspiraling events become heavy tailed, and the motion can be modeled as a continuous-time random walk~\cite{mokhtari2019}. Intermittent random walks have also been observed for single molecules at solid--liquid interfaces~\cite{skaug2013}. In multiscale models of molecular crowding, such subdiffusion is represented by systems with internal states~\cite{mommer2009,blanc2016}, and first-passage analysis has been applied to the looping time of a polymer~\cite{amitai2012}. Moreover, probabilistic approaches provide the full first-passage-time distributions, rather than only mean quantities, making them well suited for quantifying uncertainty and variability in complex systems.

\begin{figure}[htbp]
    \centering
    \includegraphics[width=0.7\linewidth]
        {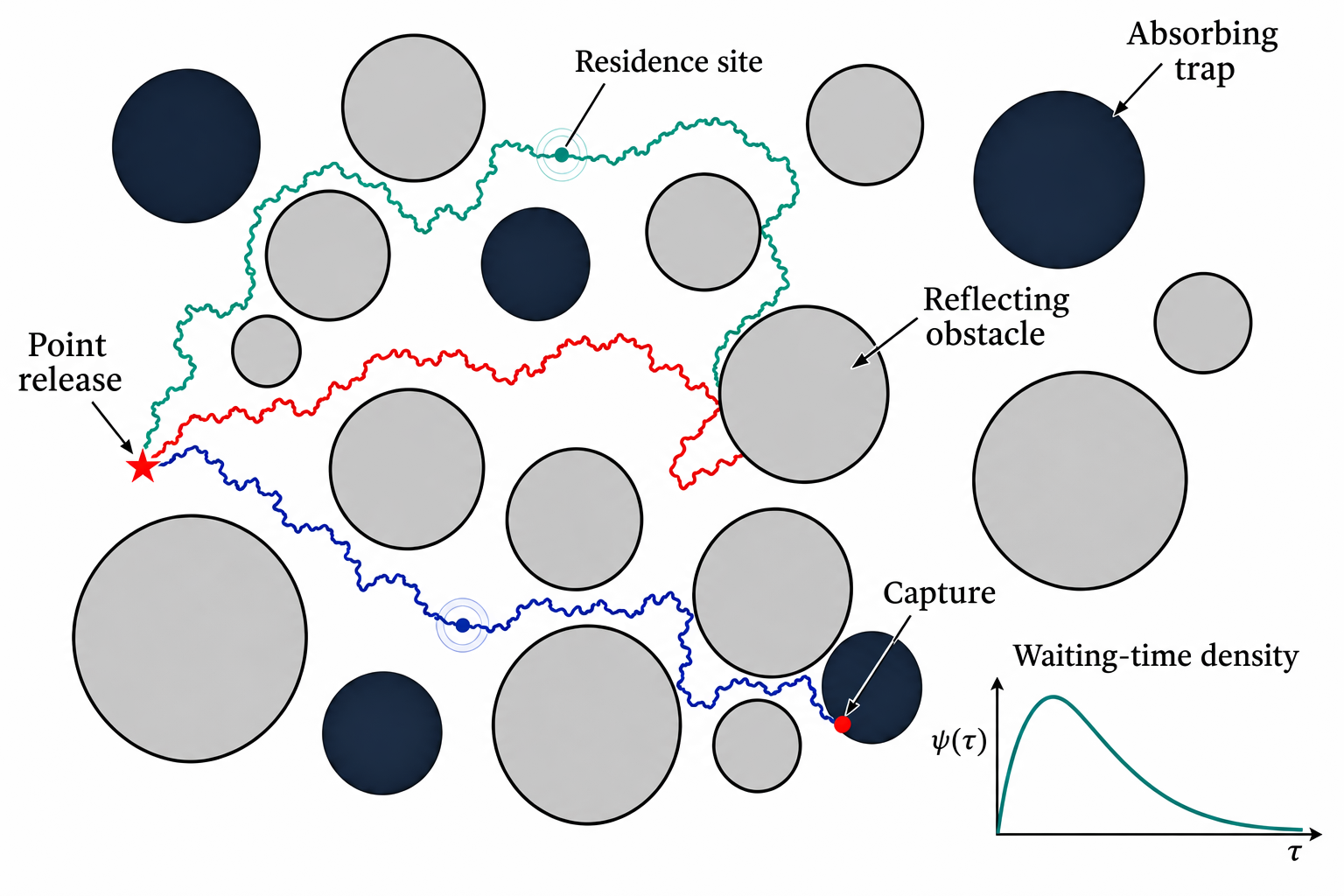}
    \caption{Schematic of non-Markovian diffusion in a multiply
    connected domain containing absorbing traps and reflecting
    obstacles. Temporal memory is represented statistically
    through the waiting-time density $\psi(\tau)$.}
    \label{fig:nonmarkovian_schematic}
\end{figure}

This paper addresses one question: how do microstructure
and temporal memory together affect the capture, shielding, and confinement of diffusing particles? We
investigate the non-Fickian diffusion of
deformable particles in the presence of spatially distributed circular
traps and reflecting obstacles. The particles are treated as points; their size and deformation are not resolved and enter only through the waiting-time statistics. While temporal memory influences
the time required for particles to reach a trap, the size,
location, and spatial arrangement of traps influence capture
probabilities and competition among traps, as shown schematically in \cref{fig:nonmarkovian_schematic}. Accounting for
these effects simultaneously introduces mathematical challenges
in determining particle concentrations and first-passage
statistics.

First-passage problems of this kind are central to the stochastic modeling of
intracellular transport and cellular signaling
\cite{bressloff2013intracellular,bressloff2014cell}. When the targets are small,
matched asymptotic analysis of the Laplace-transformed fluxes yields splitting
probabilities and conditional capture times \cite{bressloff2021narrow}, and
related approaches treat targets that are stochastically gated
\cite{bressloff2015gated} or partially reactive
\cite{grebenkov2020paradigm,bressloff2022encounter}. Memory adds further
difficulties. For subdiffusive motion, reactions cannot be included by simply
adding reaction terms to the transport equation \cite{lawley2020reaction}, and
absorption within a trap has been derived directly from a heavy-tailed
continuous-time random walk \cite{bressloff2023subdiffusion}. Memory can also have
counterintuitive effects on capture. Among many independent searchers, the fastest
subdiffusive searcher reaches a target sooner than the fastest normally diffusive
one, although the mean first-passage time of a single subdiffusive searcher is
infinite \cite{lawley2020subdiffusion}. We complement these studies by
computing full first-passage-time distributions of a single particle, for general
waiting-time densities, among absorbing and reflecting circles that need not be
small or well separated.

For classical diffusion, the Laplace transform reduces the
time-dependent transport equation to a modified Helmholtz
boundary-value problem. Hybrid asymptotic-numerical
methods for determining the full first-passage-time distribution
in two-dimensional domains containing multiple small absorbing
traps combine Laplace transforms, asymptotic
analysis, and numerical inversion to resolve capture-time
distributions over a broad range of times \cite{lindsay2016hybrid,Lindsay2022}. More recently,
boundary integral methods have been used to investigate
diffusion in complex planar geometries, including the effects
of shielding, confinement, and escape \cite{cherry2025}.
Here, we extend the Laplace-domain approach to non-Markovian
diffusion to investigate the combined effects of temporal
memory and trap geometry on particle capture and
first-passage statistics.

For domains containing circular perforations, Fourier--Bessel
multipole expansions provide an alternative semi-analytical
approach. Gordeliy, Crouch, and Mogilevskaya
\cite{gordeliy2008} employed this approach to solve transient
heat conduction in a medium containing two circular inclusions.
In three dimensions, Grebenkov \cite{grebenkov2020traps} used a generalized
method of separation of variables for the modified Helmholtz equation to obtain
survival probabilities and first-passage time distributions outside
non-overlapping, partially reactive spherical traps.
Building on the formulation of \cite{gordeliy2008}, we extend the approach to
non-Markovian diffusion in domains containing multiple circular absorbing
traps or reflecting obstacles. The Laplace transform
in time reduces the governing equation to a modified Helmholtz
equation with a transform-dependent parameter $\alpha(s)$
that incorporates the memory kernel $\widehat{M}(s)$.
The solution is constructed using local Fourier--Bessel
expansions centered at each circle, with interactions between the circles
through a coupled linear system for the expansion coefficients.

Series solutions in multiply connected domains have previously been employed to study
scattering by arrays of cylinders \cite{linton1990,martin2006} and
electrostatic fields in composite materials \cite{greengard1994,cheng1998}. For
Laplace problems in multiply connected domains, Trefethen \cite{trefethen2018}
showed that series with coefficients fitted to the boundary data by least
squares converge exponentially when those data are sufficiently smooth.
Lightning solvers extend this idea to domains with corners by using rational
functions with poles clustered near each corner
\cite{gopal2019corner,gopal2019helmholtz}, and a lightning method has recently
been developed for the heat equation \cite{LaCroix2026}. In the first-passage
setting, Iyaniwura and Ward \cite{iyaniwura2021cluster} combined a least-squares
approach with matched asymptotics to treat clusters of closely spaced small
traps. A notable advantage of the approach presented here is the application of Graf's addition theorem for circular inclusions, which yields the coefficient equations explicitly, bypassing the need for a least-squares solution.

In our work, we will consider the following representative waiting-time
distributions: exponential (EXP), truncated power-law
(TPL), and generalized gamma (GG). The exponential
distribution corresponds to memoryless transport
and provides a reference for comparison with
classical diffusion.  Power-law waiting times
provide a description of anomalous transport
associated with broadly distributed retention
times in heterogeneous media
\cite{cortis2004numerical,dentz2004time,
nissan2019anomalous}. A long-time
truncation  introduces a finite characteristic
retention time and permits a crossover toward
classical transport. The generalized gamma
distribution provides a flexible family of
waiting-time models whose shape and characteristic
time scales can be varied to examine different
degrees of temporal heterogeneity. Standard Gamma and EXP are special cases of GG.

We assess the accuracy of the proposed method by comparing
the computed first-passage quantities with independent reference
solutions for classical diffusion and with matched asymptotic
solutions for small absorbing traps.
We then examine the influence of waiting-time statistics on
spatial probability densities, survival probabilities, and
first-passage statistics.
Finally, we investigate geometric shielding by a ring of
reflecting obstacles surrounding an absorbing target and
particle capture in two finite lattices of absorbing and
reflecting circles.

The remainder of the paper is organized as follows.
\Cref{sec:GoverningEq} illustrates how memory effects emerge in particle diffusion when transport dynamics depend not only on particle position but also on particle configuration, including shape, orientation, and deformation.
In \cref{sec:mixed_bc_solution},  we develop the
Laplace-domain Fourier--Bessel solution for
multiple circular boundaries. In \cref{sec:asymptotics} we derive
a reduced asymptotic description for small traps. Numerical validation
and results for different memory kernels and
trap configurations are presented in
\cref{sec:results}. Finally,
\cref{sec:conclusions}
summarizes the
principal findings.

\section{Derivation of Governing Equations}
\label{sec:GoverningEq}
\paragraph{Configuration-induced memory: illustration through polymer kinetic theory}
\label{subsec:configuration_memory}

A motivating example is the micro--macro models of polymer kinetic
theory \cite{DuLiuYu2005,LinLiuZhang2007,HyonDuLiu2008,dkebiec2023corotational}.
These models commonly represent polymer configurations using
dumbbell approximations, including the linear Hookean spring
model and its nonlinear finitely extensible (FENE) counterpart.
We emphasize,
however, that the problem considered here is
\emph{not} a polymer solution; rather, it corresponds to an extra dilute suspension of deformable particles, wherein particle--particle interactions and the
collective feedback of the dispersed phase on the carrier flow are
assumed negligible.

Let $f(\mathbf{x},\bm{Q},t)$ denote the joint probability
density of particle position $\mathbf{x}$ and internal
configuration $\bm{Q}$, representing, for example,
orientation, curvature, or extension. In polymer kinetic theory,
the configuration distribution satisfies a
Fokker--Planck equation of the form
\begin{equation}
\frac{\partial f}{\partial t}
+(\bm{u}\cdot\nabla_{\mathbf{x}})f
+\nabla_{\bm{Q}}\cdot
\big(\nabla_{\mathbf{x}}\bm{u}\bm{Q}f\big)
=
\frac{2}{\zeta_f}
\nabla_{\bm{Q}}\cdot
\big(f\nabla_{\bm{Q}}\Psi(\bm{Q})\big)
+\frac{2k_BT}{\zeta_f}\Delta_{\bm{Q}}f,
\label{eq:polymer_FP}
\end{equation}
where $\bm{u}$ is the carrier-fluid velocity,
$\Psi$ is the configuration potential, and $\zeta_f$
is a friction coefficient. For a Hookean dumbbell,
$\Psi$ is quadratic in $\bm{Q}$, yielding a linear
restoring force, whereas FENE models account for
finite extensibility through a nonlinear potential. Here $k_B$ is the Boltzmann constant and $T$ the temperature.

To illustrate how unresolved configuration dynamics
can generate macroscopic memory, consider the reduced
one-dimensional kinetic model
\begin{equation}
\frac{\partial f}{\partial t}
+\frac{\partial}{\partial x}
\big((v_0+aQ)f\big)
+\frac{\partial}{\partial Q}(-\lambda_Q Qf)=\lambda_Q\sigma_Q^2\,\frac{\partial^2 f}{\partial Q^2},
\label{eq:reduced_configuration_model}
\end{equation}
where $v_0$ is a reference velocity, $a$ measures
the coupling between configuration and translation,
 $\lambda_Q>0$ is the configuration relaxation rate, and $\sigma_Q^2$ is the stationary variance of the Ornstein--Uhlenbeck configuration process.
Defining the moments
\[
c=\int f\,dQ,\qquad
m=\int Qf\,dQ,\qquad
C=\int Q^2f\,dQ,
\]
and adopting the closure $C\approx\sigma_Q^2c$
gives
\begin{equation}
\begin{aligned}
c_t+v_0c_x+am_x&=0,\\
m_t+v_0m_x+\lambda_Q m&=-a\sigma_Q^2c_x.
\end{aligned}
\label{eq:configuration_moments}
\end{equation}
Introducing the moving coordinate $\tilde{x}=x-v_0t$
and eliminating $m$ yields
\begin{equation}
\frac{\partial c}{\partial t}
=
D_Q\int_0^t
K(t-\tau)
\frac{\partial^2 c}{\partial\tilde{x}^2}
(\tilde{x},\tau)\,d\tau,
\label{eq:configuration_memory_equation}
\end{equation}
with
$D_Q=\frac{a^2\sigma_Q^2}{\lambda_Q}$,
$K(t)=\lambda_Q e^{-\lambda_Q t}$,
and an initially vanishing first configuration
moment, $m(\tilde{x},0)=0$.

Thus, within this
closure, temporal memory emerges from eliminating internal degrees of
freedom, even when the underlying configuration-resolved
dynamics are local in time.
\paragraph{Non-Markovian diffusion}
A complementary perspective on the emergence of temporal memory
is provided by the continuous-time random walk (CTRW) framework
\cite{scher1975,berkowitz2006}, which represents unresolved
pore-scale dynamics statistically through distributions of
particle displacements and waiting times. In particular,
configuration-dependent mobility, intermittent retention,
and geometric confinement may be incorporated through the
waiting-time density $\psi(t)$.

Unlike the dumbbell single-relaxation-time model described above,
the CTRW framework accommodates general waiting-time
distributions and their associated memory kernels.
We adopt this framework to formulate the macroscopic transport
equation and investigate first-passage statistics in multiply
connected domains.
The  classical random walk is extended by introducing
random waiting times $\tau_n$ between successive particle jumps.
The joint probability density function (PDF)
$\Psi(\boldsymbol{\xi},\tau)$ characterizes the statistics of
a spatial displacement $\boldsymbol{\xi}$ following a waiting
time $\tau$, allowing for coupling between these quantities.
The statistical properties of $\Psi$ govern the macroscopic
transport behavior, including Fickian and non-Fickian regimes.
Its marginals are the waiting-time density $\psi(\tau)$ and the jump-length density $\Lambda(\boldsymbol{\xi})$. We assume that jump lengths and waiting times are independent, so that $\Psi(\boldsymbol{\xi},\tau)=\Lambda(\boldsymbol{\xi})\,\psi(\tau)$ (uncoupled CTRW).

At the mesoscale, memory effects are incorporated through a generalized master equation (GME), which governs the evolution of the probability density $p(\mathbf{x},t)$ of finding a particle at position $\mathbf{x}$ at time $t$. For continuous spatial states, the GME takes the form
\begin{equation}
\label{eq:GME-cont}
\frac{\partial p(\mathbf{x},t)}{\partial t}
=
\int_0^t \int_{\mathbb{R}^d}
\Big[
K(\mathbf{x}',\mathbf{x},t-\tau)\,p(\mathbf{x}',\tau)
-
K(\mathbf{x},\mathbf{x}',t-\tau)\,p(\mathbf{x},\tau)
\Big]
\,d\mathbf{x}'\,d\tau,
\end{equation}
where $K(\mathbf{x}',\mathbf{x},t-\tau)$ is the memory kernel describing the probability flux from $\mathbf{x}'$ to $\mathbf{x}$ after a residence time $t-\tau$.
For small jumps (relative to the length scale over which $p$ varies), the transition kernel is taken in the uncoupled form
\(
K(\mathbf{x}',\mathbf{x},t-\tau)=M(t-\tau)\,\Lambda(\mathbf{x}-\mathbf{x}'),
\)
where $\Lambda(\mathbf{x}-\mathbf{x}')$ is the jump-length density and $M(t)$ is the memory kernel associated with the waiting-time statistics.
Using a Taylor series expansion about $\mathbf{x}$ and retaining terms up to second order, the GME reduces to the
Fokker--Planck equation with memory
\begin{equation}\label{eq:CTRWEq}
\frac{\partial p}{\partial t}(\mathbf{x},t)
=-
\int_0^t
M(t-\tau)
\left[
\nabla \cdot \big(v_\psi\,p(\mathbf{x},\tau)\big)
+\nabla^2 \big(-D_\psi\,p(\mathbf{x},\tau)\big)
\right]d\tau.
\end{equation}
Here, $v_\psi$ and $D_\psi$ are the drift and diffusion coefficients determined by the first two jump moments as
\begin{equation}
v_\psi = \int_{\mathbb{R}^d} \boldsymbol{\xi}\, \Lambda(\boldsymbol{\xi})\,d\boldsymbol{\xi},
\qquad
D_\psi = \frac{1}{2d}\int_{\mathbb{R}^d} |\boldsymbol{\xi}|^2\, \Lambda(\boldsymbol{\xi})\,d\boldsymbol{\xi},
\qquad
\widehat{M}(s)=\frac{s\,\widehat{\psi}(s)}{1-\widehat{\psi}(s)}, \label{eq:vDM}
\end{equation}
where $\overline{\tau} =\int_0^\infty \tau\,\psi(\tau)\,d\tau$,   $M(t)=\Laplace^{-1}\{\widehat{M}(s)\}$, and $\Laplace^{-1}$ denotes the inverse Laplace transform,
with $s$ denoting the Laplace variable. $v_\psi$ and $D_\psi$ have units of length and length$^2$, $\widehat M(s)$ has units of inverse time, $\widehat M(0)=1/\overline\tau$, and the long-time diffusivity is $D_\psi\widehat M(0)=D_\psi/\overline\tau$.

With exponential waiting times,
 the memory kernel is a delta function and
\cref{eq:CTRWEq} reduces to the classical
Fokker--Planck (advection--dispersion) equation.

The probability density
$p(\mathbf{x},t)$ in the CTRW framework may be interpreted, up to normalization,
as particle concentration, yielding a generalized
advection--dispersion equation with temporal memory
\cite{metzler2000,dentz2008transport,berkowitz2006,dentz2018mechanisms}.
This approach has been widely applied to solute transport (point-size particles)
in heterogeneous porous media
\cite{bijeljic2011signature,bijeljic2013predictions,
nissan2019anomalous,dentz2008transport,
rasoulzadeh2022anomalous}.

In the uncoupled CTRW, jump lengths
and waiting times are independent random variables.
Their distributions determine various  continuum transport
regimes, as summarized below:

\textit{{Jump-length distributions.}}
For jumps with finite variance, the diffusive scaling
limit yields classical diffusion, with an additional
advective term when the mean displacement is nonzero.
In contrast, heavy-tailed jumps satisfying
$\Lambda(\boldsymbol{\xi})\sim|\boldsymbol{\xi}|^{-d-\mu}$, $0<\mu<2$,
can yield a space-fractional diffusion equation,
\begin{equation}
\frac{\partial p}{\partial t}
=-D_\mu(-\Delta)^{\mu/2}p,
\label{eq:space_fractional}
\end{equation}
where $(-\Delta)^{\mu/2}$ denotes the fractional
Laplacian in $\mathbb R^d$. Exponentially tempered jump distributions
have finite moments and can produce a crossover
from L\'evy-like spreading at intermediate scales
to Fickian diffusion at large scales.

\textit{Waiting-time distributions.}
Exponential waiting times,
$\psi(\tau)=\lambda e^{-\lambda\tau}$,
yield Markovian transport. By contrast, power-law
waiting times,
$\psi(\tau)\sim\tau^{-1-\beta}$,
$0<\beta<1$, have a divergent mean and, for
finite-variance jumps, lead to subdiffusion,
$\langle|\mathbf{x}(t)|^2\rangle\sim t^\beta$.
The corresponding continuum limit is
\begin{equation}
\prescript{C}{}{D}_t^\beta p
=D\Delta p,
\label{eq:time_fractional}
\end{equation}
where $\prescript{C}{}{D}_t^\beta$ is the
Caputo fractional derivative. Exponentially
tempered power-law waiting times have finite
moments and can produce a crossover from
transient subdiffusion to Fickian transport
at long times.

More generally, combined heavy-tailed jump and
waiting-time distributions can yield space--time
fractional transport equations of the form
\begin{equation}
\prescript{C}{}{D}_t^\beta p
=
-\nabla\cdot(\bm{v}p)
-D_\mu(-\Delta)^{\mu/2}p,
\label{eq:space_time_fractional}
\end{equation}
under appropriate scaling assumptions, with
$0<\beta\leq 1$ and $0<\mu\leq 2$.
For $\beta=1$ and $\mu=2$, the classical
advection--diffusion equation is recovered.

Although space--time fractional transport equations account for both spatial and temporal nonlocality,
they represent particular continuum limits of the
more general CTRW framework. The latter accommodates
general jump and waiting-time distributions, including
those that do not lead to fractional transport
equations. In the present study, we restrict attention
to jump distributions with finite second moments,
retaining a local spatial transport operator while
allowing general waiting-time distributions and their
associated memory kernels. This formulation is
particularly relevant to the transport of deformable particles in porous
media, where pore geometry constrains spatial
displacements, while configuration-dependent mobility,
trapping, and retention can give rise to broad
waiting-time distributions.

\section{Non-Markovian Diffusion in Unbounded Perforated Domains with Mixed Absorbing and Reflecting Boundary Conditions}
\label{sec:mixed_bc_solution}

\subsection{Problem formulation}
\label{subsec:mixed_formulation}
We consider an unbounded two-dimensional perforated domain
containing $N_T$ circular inclusions,
\begin{equation}
    \Omega=\mathbb R^{2}\setminus\Omega_{\mathrm T},
    \qquad
    \Omega_{\mathrm T}=\bigcup_{k=1}^{N_T}\overline{\Omega}_k,
    \qquad
    \Omega_k=\left\{\mathbf x\in\mathbb R^2:\ |\mathbf x-\mathbf x_k|<R_k\right\},
    \label{eq:mixed_domain}
\end{equation}
where $\Omega_k$ is the $k$th circular inclusion (perforation), with center
$\mathbf x_k$ and radius $R_k>0$, and $\partial\Omega_{\mathrm T}=\bigcup_{k=1}^{N_T}\partial\Omega_k$.
The circles are assumed to be non-overlapping,
\begin{equation}
    |\mathbf x_k-\mathbf x_\ell|>R_k+R_\ell
    \qquad\text{for all }k\neq\ell,
    \label{eq:mixed_nonoverlap}
\end{equation}
where $|\mathbf x_k-\mathbf x_\ell|$ is the center-to-center distance between
circles $k$ and $\ell$.
Let $\mathcal D$ and $\mathcal N$ denote the index sets of
perfectly absorbing traps (Dirichlet) and reflecting (Neumann) obstacles
 with
\begin{align}
    &\mathcal D\cap\mathcal N=\varnothing,
    \qquad
    \mathcal D\cup\mathcal N=\{1,\ldots,N_T\},
    \label{eq:mixed_index_sets}\\
    &N_D=|\mathcal D|\geq1,\qquad
    N_N=|\mathcal N|\geq0,\qquad
    N_T=N_D+N_N.
    \label{eq:mixed_counts}
\end{align}

We study the evolution of the particle probability density
$p(\mathbf x,t;\boldsymbol\xi_0)$ of finding the particle at $\mathbf x\in\Omega$
at time $t$, given an initial release at $\boldsymbol\xi_0\in\Omega$. The
upscaled dynamics are governed by a non-Markovian diffusion equation with
memory (Eq.~\cref{eq:CTRWEq} with $v_\psi=0$),
\begin{align}
    \frac{\partial p}{\partial t}(\mathbf x,t;\boldsymbol\xi_0)
    &=
    \int_0^t M(t-\tau)\,\nabla\cdot\big(D_\psi\nabla p(\mathbf x,\tau;\boldsymbol\xi_0)\big)\,d\tau,
    && t>0,\ \mathbf x\in\Omega,
    \label{eq:mixed_memory_diffusion}\\
    p(\mathbf x,t;\boldsymbol\xi_0)&=0,
    && t>0,\ \mathbf x\in\partial\Omega_k,\ k\in\mathcal D,
    \label{eq:mixed_dirichlet_time}\\
    \mathbf J(\mathbf x,t;\boldsymbol\xi_0)\cdot\mathbf n_k&=0,
    && t>0,\ \mathbf x\in\partial\Omega_k,\ k\in\mathcal N,
    \label{eq:mixed_neumann_time}\\
    p(\mathbf x,0;\boldsymbol\xi_0)&=\delta(\mathbf x-\boldsymbol\xi_0),
    && \mathbf x\in\Omega,
    \label{eq:mixed_ic}
\end{align}
where $M(t)$ is the memory kernel with Laplace transform given in
\cref{eq:vDM}, $D_\psi$ is the jump-variance coefficient, and
$\mathbf J$ is the nonlocal probability flux
\begin{equation}
    \mathbf J(\mathbf x,t;\boldsymbol\xi_0)
    =
    -D_\psi\int_0^t M(t-\tau)\,\nabla p(\mathbf x,\tau;\boldsymbol\xi_0)\,d\tau,
    \quad
    \widehat{\mathbf J}(\mathbf x,s;\boldsymbol\xi_0)
    =
    -D_\psi\widehat M(s)\,\nabla\widehat p(\mathbf x,s;\boldsymbol\xi_0).
    \label{eq:mixed_probability_flux}
\end{equation}
$\mathbf n_k$ denotes the
unit normal on $\partial\Omega_k$ that points  into the
$k$-th circle.

\paragraph{Laplace-domain problem}
Taking the Laplace transform of \cref{eq:mixed_memory_diffusion}
and using \cref{eq:mixed_ic} gives the modified Helmholtz problem with a
point source,
\begin{align}
    \Delta\widehat p(\mathbf x,s;\boldsymbol\xi_0)-\alpha^2(s)\,\widehat p(\mathbf x,s;\boldsymbol\xi_0)
    &=-\frac{1}{D_\psi\widehat M(s)}\,\delta(\mathbf x-\boldsymbol\xi_0),
    && \mathbf x\in\Omega,
    \label{eq:mixed_helmholtz}\\
    \widehat p(\mathbf x,s;\boldsymbol\xi_0)&=0,
    && \mathbf x\in\partial\Omega_k,\ k\in\mathcal D,
    \label{eq:mixed_dirichlet_bc}\\
    \frac{\partial\widehat p}{\partial n_k}(\mathbf x,s;\boldsymbol\xi_0)&=0,
    && \mathbf x\in\partial\Omega_k,\ k\in\mathcal N,
    \label{eq:mixed_neumann_bc}\\
    \widehat p(\mathbf x,s;\boldsymbol\xi_0)&\longrightarrow0,
    && |\mathbf x|\longrightarrow\infty,
    \label{eq:mixed_far_field}
\end{align}
where
\begin{equation}
    \alpha(s)=\sqrt{\frac{s}{D_\psi\widehat M(s)}} .
    \label{eq:mixed_alpha_def}
\end{equation}
The square-root branch is selected such that $\Re\{\alpha(s)\}>0$, which
guarantees decay at infinity. The memory kernel enters the boundary-value
problem only through $\alpha(s)$ and through the factor
$1/(D_\psi\widehat M)$ of the source.

\paragraph{Memory kernels}
The exponential distribution (EXP) with rate $\lambda_0>0$ satisfies
\begin{equation}
    \psi_{\mathrm{EXP}}(t)=\lambda_0e^{-\lambda_0t},
    \qquad
    \widehat{\psi}_{\mathrm{EXP}}(s)=\frac{\lambda_0}{s+\lambda_0},
    \qquad
    \widehat{M}_{\mathrm{EXP}}(s)=\lambda_0.
    \label{eq:psi_exp_laplace}
\end{equation}
The instantaneous memory kernel
$M_{\mathrm{EXP}}(t)=\lambda_0\delta(t)$ recovers classical
Fickian diffusion with diffusivity $D_\psi\lambda_0$.

The truncated power-law (TPL) distribution describes
transient subdiffusion with an exponential cutoff at
the characteristic time $t_2=\tau_2t_1$
\cite{berkowitz2006,dentz2004time}:
\begin{equation}
    \psi_{\mathrm{TPL}}(t)
    =
    \frac{\tau_2^\beta e^{-1/\tau_2}}
    {t_1\Gamma(-\beta,1/\tau_2)}
    \frac{e^{-t/t_2}}{(1+t/t_1)^{1+\beta}},
    \qquad t>0.
    \label{eq:psi_tpl_time}
\end{equation}
Its Laplace transform is
\begin{equation}
    \widehat{\psi}_{\mathrm{TPL}}(s)
    =
    \frac{
        (1+\tau_2st_1)^\beta
        e^{t_1s}
        \Gamma\left(-\beta,t_1s+\frac{1}{\tau_2}\right)
    }{
        \Gamma\left(-\beta,\frac{1}{\tau_2}\right)
    },
    \label{eq:psi_tpl_laplace}
\end{equation}
where $t_1>0$ is the lower time cutoff, $\tau_2=t_2/t_1>1$ is the
dimensionless truncation ratio, $\beta\in(0,2)$ is the power-law exponent
controlling the strength of anomalous transport, and
$\Gamma(a,z)=\int_z^\infty u^{a-1}e^{-u}\,du$ is the upper incomplete gamma
function. Smaller values of $\beta$ produce a heavier tail in the
waiting-time distribution $\psi(t)\sim t^{-(1+\beta)}$ (for $t_1\ll t\ll t_2$)
and therefore greater delay in transport. The truncation ratio $\tau_2$
controls the duration of the anomalous regime: for $\tau_2t_1\ll t$ the
system has already transitioned to classical-like behavior, while for
$t_1\ll t\ll\tau_2t_1$ the system remains in the subdiffusive phase.

The standard gamma density is given as
\begin{equation}
\psi_{G}(t)=\frac{\lambda_0^{\kappa}}{\Gamma(\kappa)}t^{\kappa-1}e^{-\lambda_0t},
\quad
    \widehat{\psi}_{\text{G}}(s)=\left(\frac{\lambda_0}{\lambda_0+s}\right)^{\kappa},
    \label{eq:mixed_psi_gamma}
\end{equation}
where $\kappa>0$ is the shape parameter and $\lambda_0>0$ is the rate
parameter. The condition $\Re\{\alpha(s)\}>0$ can be met for all $\Re s>0$ only if $\kappa\le2$. For $\kappa=1$ the EXP kernel is recovered. The gamma
distribution has the long-time Fickian limit with effective diffusivity
$D_{\rm eff,G}=D_\psi\lambda_0/\kappa$. For $0<\kappa<1$,
$\widehat M_{\rm G}(s)\sim\lambda_0^\kappa s^{1-\kappa}$ as $s\to\infty$,
reflecting a potentially faster early-time response.
For $\kappa=2$,
\begin{equation}
    \widehat{M}_{\mathrm{G}}(s)
    =\frac{\lambda_0^2}{s+2\lambda_0},
    \qquad
    M_{\mathrm{G}}(t)=\lambda_0^2e^{-2\lambda_0t},
    \label{eq:gamma_exponential_memory}
\end{equation}
which is the exponential memory of (2.4) with
$\lambda_Q=2\lambda_0$ and $D_Q=D_\psi\lambda_0/2$.
The gamma law with $\kappa=2$ therefore corresponds to
the single-relaxation-time configuration model of \cref{sec:GoverningEq}.

The generalized gamma (GG) waiting-time density is
\begin{equation}
    \psi_{\mathrm{GG}}(t)
    =\frac{q\lambda_g^{a/q}}{\Gamma(a/q)}
    t^{a-1}e^{-\lambda_gt^q},
    \quad t>0,\quad     \widehat{\psi}_{\mathrm{GG}}(s)
    =
    \frac{1}{\Gamma(a/q)}
    \sum_{n=0}^{\infty}
    \frac{(-s)^n}{n!}
    \frac{\Gamma((a+n)/q)}{\lambda_g^{n/q}},
    \label{eq:mixed_psi_GG_time}
\end{equation}
where $a,q,\lambda_g>0$ control the short-time behavior,
tail decay, and characteristic time scale, respectively.
The series converges for all $s$ when $q>1$.

The mean waiting times are $1/\lambda_0$ (EXP), $\kappa/\lambda_0$ (Gamma), and
   $ \langle t\rangle_{\mathrm{GG}}
    =\lambda_g^{-1/q}
    \frac{\Gamma((a+1)/q)}{\Gamma(a/q)}$.
The TPL mean waiting time and the
numerical evaluation of the associated transforms are
discussed in Appendix~\ref{appendix:kernel_transforms}.

\paragraph{Source and homogeneous parts}
The particular solution associated with the point-source initial
condition is
\begin{equation}
    \widehat p_{\mathrm{src}}(\mathbf x,s;\boldsymbol\xi_0)
    =\frac{1}{2\pi D_\psi\widehat M(s)}\,K_0\!\left(\alpha(s)\,|\mathbf x-\boldsymbol\xi_0|\right),
    \label{eq:mixed_source_solution}
\end{equation}
where $K_n(\cdot)$ denotes the modified Bessel function of the second kind of
order $n$. We write $\widehat p=\widehat p_{\mathrm{src}}+\widehat p_h$, so the
homogeneous part satisfies
\begin{subequations}
\begin{align}
    \Delta\widehat p_h-\alpha^2(s)\,\widehat p_h&=0,
    && \mathbf x\in\Omega,
    \label{eq:mixed_homogeneous_pde}\\
    \widehat p_h&=-\widehat p_{\mathrm{src}},
    && \mathbf x\in\partial\Omega_k,\ k\in\mathcal D,
    \label{eq:mixed_homogeneous_dirichlet}\\
    \frac{\partial\widehat p_h}{\partial n_k}&=-\frac{\partial\widehat p_{\mathrm{src}}}{\partial n_k},
    && \mathbf x\in\partial\Omega_k,\ k\in\mathcal N,
    \label{eq:mixed_homogeneous_neumann}\\
    \widehat p_h&\to0,
    && |\mathbf x|\to\infty .
    \label{eq:mixed_homogeneous_far}
\end{align}
\end{subequations}
This decomposition isolates the logarithmic singularity at the release
point $\boldsymbol\xi_0$ and allows the remaining homogeneous field to be
represented by multipole expansions centered at the circles.

\subsection{Multipole and Fourier expansion}
\label{subsec:mixed_basis}

For each circle $k$ we introduce local polar coordinates $(r_k,\theta_k)$
of the point $\mathbf x$, centered at $\mathbf x_k$,
\begin{equation}
    \mathbf x-\mathbf x_k=r_k(\cos\theta_k,\sin\theta_k),
    \qquad
    r_k=|\mathbf x-\mathbf x_k|,
    \qquad k=1,\ldots,N_T .
    \label{eq:mixed_local_coordinates}
\end{equation}
The homogeneous solution is represented as the superposition
\begin{equation}
    \widehat p_h(\mathbf x,s;\boldsymbol\xi_0)=\sum_{k=1}^{N_T}\widehat p_k(\mathbf x,s;\boldsymbol\xi_0).
    \label{eq:mixed_superposition}
\end{equation}

\paragraph{Boundary-normalized radial basis}
To obtain identity self-interaction blocks for both boundary types, we
define a single boundary-adapted radial function,
\begin{equation}
    \mathcal R_{n,k}(r_k)
    =
    \frac{K_n(\alpha r_k)}{\mathcal Q_{n,k}},
    \qquad
    \mathcal Q_{n,k}
    =
    \begin{cases}
    K_n(\alpha R_k), & k\in\mathcal D,\\[1mm]
    \alpha K_n'(\alpha R_k), & k\in\mathcal N,
    \end{cases}
    \qquad n=0,1,2,\ldots,
    \label{eq:mixed_radial_basis}
\end{equation}
where $K_n(\cdot)$ is the modified Bessel function of the second kind and the
prime denotes differentiation with respect to its argument, so that
$\partial K_n(\alpha r_k)/\partial r_k=\alpha K_n'(\alpha r_k)$. For a
Dirichlet circle the normalization gives
\begin{equation}
    \mathcal R_{n,k}(R_k)=1,
    \qquad k\in\mathcal D,
    \label{eq:mixed_dirichlet_normalization}
\end{equation}
and for a Neumann circle
\begin{equation}
    \left.\frac{\partial}{\partial r_k}\mathcal R_{n,k}(r_k)\right|_{r_k=R_k}=1,
    \qquad k\in\mathcal N .
    \label{eq:mixed_neumann_normalization}
\end{equation}
The normalization requires $\mathcal Q_{n,k}\neq0$.

For each circle, we expand the local field in normalized cylindrical
harmonics,
\begin{equation}
    \widehat p_k(\mathbf x,s;\boldsymbol\xi_0)
    =
    A_{0,k}(s)\,\mathcal R_{0,k}(r_k)
    +\sum_{n=1}^{\infty}\mathcal R_{n,k}(r_k)
    \Big[A_{n,k}(s)\cos(n\theta_k)+B_{n,k}(s)\sin(n\theta_k)\Big],
    \label{eq:mixed_local_expansion}
\end{equation}
where $A_{n,k}(s)$ and $B_{n,k}(s)$ are the unknown normalized cosine and
sine Fourier coefficients associated with circle $k$.

\paragraph{Boundary operator}
Define the boundary operator
\begin{equation}
    \mathcal B_k u=
    \begin{cases}
    u\big|_{r_k=R_k}, & k\in\mathcal D,\\[2mm]
    \displaystyle\left.\frac{\partial u}{\partial r_k}\right|_{r_k=R_k}, & k\in\mathcal N .
    \end{cases}
    \label{eq:mixed_boundary_operator}
\end{equation}
The mixed boundary conditions \crefrange{eq:mixed_dirichlet_bc}{eq:mixed_neumann_bc}
can then be written compactly as
\begin{equation}
    \mathcal B_k\widehat p=0,
    \qquad k=1,\ldots,N_T,
    \label{eq:mixed_compact_boundary_condition}
\end{equation}
and, by \crefrange{eq:mixed_dirichlet_normalization}{eq:mixed_neumann_normalization},
\begin{equation}
    \mathcal B_k\mathcal R_{n,k}=1,
    \qquad n=0,1,2,\ldots,\quad k=1,\ldots,N_T .
    \label{eq:mixed_self_identity}
\end{equation}
Consequently, the self-interaction block is an identity matrix for both
Dirichlet and Neumann circles.

The boundary operator acts on the regular functions $I_m(\alpha r_k)$ that
appear when fields generated elsewhere are re-expanded about $\mathbf x_k$.
We denote the result by the receiver factor
\begin{equation}
    \mathcal S_{m,k}=\mathcal B_k I_m(\alpha r_k)=
    \begin{cases}
    I_m(\alpha R_k), & k\in\mathcal D,\\[1mm]
    \alpha I_m'(\alpha R_k), & k\in\mathcal N,
    \end{cases}
    \qquad m=0,1,2,\ldots,
    \label{eq:mixed_source_receiver_factor}
\end{equation}
where $I_m(\cdot)$ is the modified Bessel function of the first kind. The
symbol $\mathcal S_{m,k}$ is distinct from the source coefficients
$S_{0,k}$, $S^{c}_{m,k}$, $S^{s}_{m,k}$ defined in
\crefrange{eq:mixed_S0}{eq:mixed_Ss}, which include the prefactor
$1/(2\pi D_\psi\widehat M)$.

\paragraph{Graf's addition theorem and translated fields}
The single-circle field \cref{eq:mixed_local_expansion} in complex Fourier
form reads
\begin{equation}
    \widehat p_\ell
    =\sum_{n=-\infty}^{\infty}c_{n,\ell}(s)\,
    \frac{K_{|n|}(\alpha r_\ell)}{\mathcal Q_{|n|,\ell}}\,e^{in\theta_\ell},
    \label{eq:mixed_complex_expansion}
\end{equation}
where
\begin{equation}
    c_{0,\ell}=A_{0,\ell},\qquad
    c_{n,\ell}=\tfrac12\big(A_{n,\ell}-iB_{n,\ell}\big),\qquad
    c_{-n,\ell}=\tfrac12\big(A_{n,\ell}+iB_{n,\ell}\big).
    \label{eq:mixed_complex_coefficients}
\end{equation}
To enforce the boundary condition on circle $k$, the contributions from all
other circles are expressed in the local coordinate system
$(r_k,\theta_k)$. Let
\begin{equation}
    d_{k\ell}=|\mathbf x_\ell-\mathbf x_k|,
    \qquad
    \phi_{k\ell}=\arg(\mathbf x_\ell-\mathbf x_k),
    \label{eq:mixed_dkl_phikl}
\end{equation}
where $\phi_{k\ell}$ is the angle of the vector pointing from the center of
circle $k$ to the center of circle $\ell$. For $r_k<d_{k\ell}$, Graf's
addition theorem \cite{watson1944,abramowitz1964} gives
\begin{equation}
    K_{|n|}(\alpha r_\ell)\,e^{in\theta_\ell}
    =(-1)^{n}\sum_{m=-\infty}^{\infty}
    K_{|n-m|}(\alpha d_{k\ell})\,I_m(\alpha r_k)\,e^{im\theta_k}\,e^{i(n-m)\phi_{k\ell}} .
    \label{eq:mixed_graf}
\end{equation}
Substituting \cref{eq:mixed_graf} into \cref{eq:mixed_complex_expansion} yields
\begin{equation}
    \widehat p_\ell(\mathbf x,s;\boldsymbol\xi_0)
    =\sum_{m=-\infty}^{\infty}I_m(\alpha r_k)
    \left[\sum_{n=-\infty}^{\infty}(-1)^{n}\,c_{n,\ell}(s)\,
    \frac{K_{|n-m|}(\alpha d_{k\ell})}{\mathcal Q_{|n|,\ell}}\,e^{i(n-m)\phi_{k\ell}}\right]e^{im\theta_k}.
    \label{eq:mixed_translated_complex}
\end{equation}
Here $n$ is the mode index on the source circle $\ell$ and $m$ the mode index
on the receiving circle $k$. The factor $(-1)^n$ does not depend on the
boundary types, because $\mathcal B_k$ acts only on the regular factor
$I_m(\alpha r_k)$ and the normalization only on the singular factor through
$\mathcal Q_{|n|,\ell}$.

Applying $\mathcal B_k$ to \cref{eq:mixed_translated_complex} replaces
$I_m(\alpha r_k)$ by $\mathcal S_{|m|,k}$. Collecting the $\cos(m\theta_k)$
and $\sin(m\theta_k)$ terms, the translated field generated by circle $\ell$
on $\partial\Omega_k$ may be written in the real Fourier form
\begin{equation}
    \mathcal B_k\widehat p_\ell
    =\mathcal A_{0,k\ell}(s)
    +\sum_{m=1}^{\infty}\Big[\mathcal A_{m,k\ell}(s)\cos(m\theta_k)+\mathcal B_{m,k\ell}(s)\sin(m\theta_k)\Big],
    \label{eq:mixed_neighbor_reexpanded}
\end{equation}
with
\begin{equation}
    \mathcal A_{0,k\ell}
    =\mathcal S_{0,k}\Bigg[A_{0,\ell}\frac{K_0(\alpha d_{k\ell})}{\mathcal Q_{0,\ell}}
    +\sum_{n=1}^{\infty}(-1)^n\frac{K_n(\alpha d_{k\ell})}{\mathcal Q_{n,\ell}}
    \big(A_{n,\ell}\cos(n\phi_{k\ell})+B_{n,\ell}\sin(n\phi_{k\ell})\big)\Bigg],
    \label{eq:mixed_A0_explicit}
\end{equation}
\begin{equation}
\begin{aligned}
    \mathcal A_{m,k\ell}
    &=2\,\mathcal S_{m,k}A_{0,\ell}\frac{K_m(\alpha d_{k\ell})}{\mathcal Q_{0,\ell}}\cos(m\phi_{k\ell})
    \\
    &\quad+\mathcal S_{m,k}\sum_{n=1}^{\infty}(-1)^n\frac{A_{n,\ell}}{\mathcal Q_{n,\ell}}
    \Big[K_{|n-m|}(\alpha d_{k\ell})\cos((n-m)\phi_{k\ell})
    \\
    &\hspace{42mm}+K_{n+m}(\alpha d_{k\ell})\cos((n+m)\phi_{k\ell})\Big]
    \\
    &\quad+\mathcal S_{m,k}\sum_{n=1}^{\infty}(-1)^n\frac{B_{n,\ell}}{\mathcal Q_{n,\ell}}
    \Big[K_{|n-m|}(\alpha d_{k\ell})\sin((n-m)\phi_{k\ell})
    \\
    &\hspace{42mm}+K_{n+m}(\alpha d_{k\ell})\sin((n+m)\phi_{k\ell})\Big],
    \quad m\ge1,
\end{aligned}
\label{eq:mixed_Am_explicit}
\end{equation}
and
\begin{equation}
\begin{aligned}
    \mathcal B_{m,k\ell}
    &=2\,\mathcal S_{m,k}A_{0,\ell}\frac{K_m(\alpha d_{k\ell})}{\mathcal Q_{0,\ell}}\sin(m\phi_{k\ell})
    \\
    &\quad+\mathcal S_{m,k}\sum_{n=1}^{\infty}(-1)^n\frac{A_{n,\ell}}{\mathcal Q_{n,\ell}}
    \Big[-K_{|n-m|}(\alpha d_{k\ell})\sin((n-m)\phi_{k\ell})
    \\
    &\hspace{42mm}+K_{n+m}(\alpha d_{k\ell})\sin((n+m)\phi_{k\ell})\Big]
    \\
    &\quad+\mathcal S_{m,k}\sum_{n=1}^{\infty}(-1)^n\frac{B_{n,\ell}}{\mathcal Q_{n,\ell}}
    \Big[K_{|n-m|}(\alpha d_{k\ell})\cos((n-m)\phi_{k\ell})
    \\
    &\hspace{42mm}-K_{n+m}(\alpha d_{k\ell})\cos((n+m)\phi_{k\ell})\Big],
    \quad m\ge1.
\end{aligned}
\label{eq:mixed_Bm_explicit}
\end{equation}

\subsection{Source term and boundary conditions}
\label{subsec:mixed_source}

Let
\begin{equation}
    \rho_k=|\boldsymbol\xi_0-\mathbf x_k|,
    \qquad
    \phi_k=\arg(\boldsymbol\xi_0-\mathbf x_k)
    \label{eq:mixed_source_local_coordinates}
\end{equation}
denote the polar coordinates of the source point relative to the center of
circle $k$. Provided that $R_k<\rho_k$, which holds because
$\boldsymbol\xi_0\in\Omega$, Graf's addition theorem for $n=0$ gives
\begin{equation}
    K_0\!\left(\alpha|\mathbf x-\boldsymbol\xi_0|\right)
    =\sum_{m=-\infty}^{\infty}K_{|m|}(\alpha\rho_k)\,I_m(\alpha r_k)\,e^{im(\theta_k-\phi_k)},
    \qquad r_k<\rho_k,
    \label{eq:mixed_graf_source}
\end{equation}
that is,
\begin{equation}
    K_0\!\left(\alpha|\mathbf x-\boldsymbol\xi_0|\right)
    =K_0(\alpha\rho_k)I_0(\alpha r_k)
    +2\sum_{m=1}^{\infty}K_m(\alpha\rho_k)I_m(\alpha r_k)\cos\!\left[m(\theta_k-\phi_k)\right].
    \label{eq:mixed_source_graf}
\end{equation}
To enforce the boundary condition on circle $k$, we apply the boundary
operator to \cref{eq:mixed_source_graf}, which replaces $I_m(\alpha r_k)$ by
$\mathcal S_{m,k}$.
This gives
\begin{equation}
    \mathcal B_k\,\widehat p_{\mathrm{src}}
    =S_{0,k}+\sum_{m=1}^{\infty}\Big[S^{c}_{m,k}\cos(m\theta_k)+S^{s}_{m,k}\sin(m\theta_k)\Big],
    \label{eq:mixed_source_after_boundary_operator}
\end{equation}
where
\begin{equation}
    S_{0,k}=\frac{K_0(\alpha\rho_k)\,\mathcal S_{0,k}}{2\pi D_\psi\widehat M(s)},
    \label{eq:mixed_S0}
\end{equation}
and
\begin{equation}
    S^{c}_{m,k}=\frac{2K_m(\alpha\rho_k)\,\mathcal S_{m,k}\cos(m\phi_k)}{2\pi D_\psi\widehat M(s)},
    \qquad
    S^{s}_{m,k}=\frac{2K_m(\alpha\rho_k)\,\mathcal S_{m,k}\sin(m\phi_k)}{2\pi D_\psi\widehat M(s)},
    \qquad m\ge1 .
    \label{eq:mixed_Ss}
\end{equation}
Therefore, the boundary condition for the homogeneous correction on circle
$k$ is
\begin{equation}
    \mathcal B_k\widehat p_h=-\mathcal B_k\widehat p_{\mathrm{src}},
    \qquad k=1,\ldots,N_T .
    \label{eq:mixed_homogeneous_bc_compact}
\end{equation}

\subsection{Boundary matching and coupled modal system}
\label{subsec:mixed_matching}

On the boundary of circle $k$, the homogeneous field is the sum of the
self-field generated by circle $k$ and the translated fields generated by
all other circles,
\begin{equation}
    \mathcal B_k\widehat p_h
    =\mathcal B_k\widehat p_k+\sum_{\substack{\ell=1\\ \ell\neq k}}^{N_T}\mathcal B_k\widehat p_\ell .
    \label{eq:mixed_boundary_decomposition}
\end{equation}
Then, by \cref{eq:mixed_self_identity} and \cref{eq:mixed_neighbor_reexpanded},
\begin{equation}
\begin{aligned}
    \mathcal B_k\widehat p_h
    &=A_{0,k}+\sum_{m=1}^{\infty}A_{m,k}\cos(m\theta_k)+\sum_{m=1}^{\infty}B_{m,k}\sin(m\theta_k)
    \\
    &\quad+\sum_{\substack{\ell=1\\ \ell\neq k}}^{N_T}
    \Bigg[\mathcal A_{0,k\ell}+\sum_{m=1}^{\infty}\Big(\mathcal A_{m,k\ell}\cos(m\theta_k)+\mathcal B_{m,k\ell}\sin(m\theta_k)\Big)\Bigg].
\end{aligned}
\label{eq:mixed_expanded_boundary}
\end{equation}
Matching Fourier coefficients with \cref{eq:mixed_homogeneous_bc_compact}
and \cref{eq:mixed_source_after_boundary_operator} gives, for every
$k=1,\ldots,N_T$,
\begin{equation}
    \begin{gathered}
    A_{0,k}+\sum_{\substack{\ell=1\\ \ell\neq k}}^{N_T}\mathcal A_{0,k\ell}=-S_{0,k},
    \\
    A_{m,k}+\sum_{\substack{\ell=1\\ \ell\neq k}}^{N_T}\mathcal A_{m,k\ell}=-S^{c}_{m,k},
    \qquad
    B_{m,k}+\sum_{\substack{\ell=1\\ \ell\neq k}}^{N_T}\mathcal B_{m,k\ell}=-S^{s}_{m,k},
    \qquad m\ge1 .
    \end{gathered}
    \label{eq:mixed_mode_equations}
\end{equation}
The equations have the same form for
Dirichlet and Neumann circles; the boundary type enters only through
$\mathcal S_{m,k}$ (receiving circle) and $\mathcal Q_{n,\ell}$ (source
circle).

\subsection{Truncated block system and global assembly}
\label{subsec:mixed_matrices}

For numerical computation, the infinite Fourier series is truncated at
order $N$. Thus, for each circle $k$, the normalized cosine and sine
coefficient vectors and the corresponding truncated forcing vectors are
defined by
\begin{equation}
    \mathbf A_k=\big[A_{0,k}\ A_{1,k}\ \cdots\ A_{N,k}\big]^{T},
    \qquad
    \mathbf B_k=\big[B_{1,k}\ \cdots\ B_{N,k}\big]^{T},
    \label{eq:mixed_coefficient_vectors}
\end{equation}
\begin{equation}
    \mathbf b^{A}_k=-\big[S_{0,k}\ S^{c}_{1,k}\ \cdots\ S^{c}_{N,k}\big]^{T},
    \qquad
    \mathbf b^{B}_k=-\big[S^{s}_{1,k}\ \cdots\ S^{s}_{N,k}\big]^{T}.
    \label{eq:mixed_forcing_vectors}
\end{equation}

The matrix that couples source circle $\ell$ to receiving circle $k$ carries the radial factor $\mathcal S_{m,k}/\mathcal Q_{n,\ell}$. We denote it by $\mathbf F_{k\ell}$ ($k,\ell\in\mathcal D$), $\mathbf G_{k\ell}$ ($k\in\mathcal D$, $\ell\in\mathcal N$), $\mathbf H_{k\ell}$ ($k\in\mathcal N$, $\ell\in\mathcal D$), or $\mathbf L_{k\ell}$ ($k,\ell\in\mathcal N$).
Each interaction matrix, denoted generically by
$\mathbf T_{k\ell}\in\{\mathbf F_{k\ell},\mathbf G_{k\ell},\mathbf H_{k\ell},\mathbf L_{k\ell}\}$,
is partitioned into cosine and sine blocks,
\begin{equation}
    \mathbf T_{k\ell}=
    \begin{bmatrix}
    \mathbf T^{AA}_{k\ell} & \mathbf T^{AB}_{k\ell}\\[1mm]
    \mathbf T^{BA}_{k\ell} & \mathbf T^{BB}_{k\ell}
    \end{bmatrix},
    \qquad
    \begin{aligned}
    &\mathbf T^{AA}_{k\ell}\in\mathbb C^{(N+1)\times(N+1)},&
    &\mathbf T^{AB}_{k\ell}\in\mathbb C^{(N+1)\times N},\\
    &\mathbf T^{BA}_{k\ell}\in\mathbb C^{N\times(N+1)},&
    &\mathbf T^{BB}_{k\ell}\in\mathbb C^{N\times N},
    \end{aligned}
    \label{eq:mixed_matrix_partition}
\end{equation}
so that the truncated translation relations read
\begin{equation}
    \boldsymbol{\mathcal A}^{(k\ell)}=\mathbf T^{AA}_{k\ell}\mathbf A_\ell+\mathbf T^{AB}_{k\ell}\mathbf B_\ell,
    \qquad
    \boldsymbol{\mathcal B}^{(k\ell)}=\mathbf T^{BA}_{k\ell}\mathbf A_\ell+\mathbf T^{BB}_{k\ell}\mathbf B_\ell,
    \label{eq:mixed_translated_blocks}
\end{equation}
with
\begin{equation}
    \boldsymbol{\mathcal A}^{(k\ell)}=\big[\mathcal A_{0,k\ell}\ \ \mathcal A_{1,k\ell}\ \cdots\ \mathcal A_{N,k\ell}\big]^T,
    \qquad
    \boldsymbol{\mathcal B}^{(k\ell)}=\big[\mathcal B_{1,k\ell}\ \cdots\ \mathcal B_{N,k\ell}\big]^T .
    \label{eq:mixed_translated_vectors}
\end{equation}
The superscripts $AA,AB,BA,BB$ identify cosine and sine coupling only; they
do not identify the boundary type. The entries of the four blocks, obtained by
collecting the coefficients of $A_{n,\ell}$ and $B_{n,\ell}$ in
\crefrange{eq:mixed_A0_explicit}{eq:mixed_Bm_explicit}, are listed in Appendix~\ref{appendix:EntriesofCouplingMatricesND}.

With this notation, the truncated Fourier-mode equations
\cref{eq:mixed_mode_equations} for circle $k$ take the form
\begin{equation}
    \mathbf X_k+\sum_{\substack{\ell=1\\ \ell\neq k}}^{N_T}\mathbf T_{k\ell}\mathbf X_\ell=\mathbf b_k,
    \qquad k=1,\ldots,N_T,
    \label{eq:mixed_local_stacked_system}
\end{equation}
where
\begin{equation}
    \mathbf X_k(s)=\begin{bmatrix}\mathbf A_k(s)\\[1mm]\mathbf B_k(s)\end{bmatrix},
    \qquad
    \mathbf b_k(s)=\begin{bmatrix}\mathbf b^{A}_k(s)\\[1mm]\mathbf b^{B}_k(s)\end{bmatrix},
    \label{eq:mixed_Xk_bk}
\end{equation}
and $\mathbf X$ and $\mathbf b$ collect $\mathbf X_k$ and $\mathbf b_k$ for $k=1,\ldots,N_T$.
The resulting global linear system is
\begin{equation}
    \mathbf T(s)\mathbf X(s)=\mathbf b(s),
    \label{eq:mixed_normalized_global_linear_system}
\end{equation}
where
\begin{equation}
    \mathbf T(s)=
    \begin{bmatrix}
    \mathbf I_{2N+1} & \mathbf T_{12} & \cdots & \mathbf T_{1N_T}\\
    \mathbf T_{21} & \mathbf I_{2N+1} & \cdots & \mathbf T_{2N_T}\\
    \vdots & \vdots & \ddots & \vdots\\
    \mathbf T_{N_T1} & \mathbf T_{N_T2} & \cdots & \mathbf I_{2N+1}
    \end{bmatrix}.
    \label{eq:mixed_global_matrix_structure}
\end{equation}
Here $\mathbf I_{2N+1}$ is the identity matrix of order $2N+1$.  The system has $N_T(2N+1)$ unknowns.

\subsection{Laplace-domain and time-domain solution}
\label{subsec:mixed_solution}

Once the truncated system has been solved for the coefficients
$\{A_{n,k},B_{n,k}\}$, the Laplace-domain probability density at any
$\mathbf x\in\Omega$ is
\begin{equation}
\begin{aligned}
    \widehat p(\mathbf x,s;\boldsymbol\xi_0)
    &=\frac{K_0\!\left(\alpha|\mathbf x-\boldsymbol\xi_0|\right)}{2\pi D_\psi\widehat M(s)}
    +\sum_{k=1}^{N_T}A_{0,k}(s)\,\mathcal R_{0,k}(r_k)
    \\
    &\quad+\sum_{k=1}^{N_T}\sum_{n=1}^{N}\mathcal R_{n,k}(r_k)
    \Big[A_{n,k}(s)\cos(n\theta_k)+B_{n,k}(s)\sin(n\theta_k)\Big].
\end{aligned}
\label{eq:mixed_final_solution}
\end{equation}
The time-domain density is recovered by numerical inversion,
\begin{equation}
    p(\mathbf x,t;\boldsymbol\xi_0)=\Laplace^{-1}\big\{\widehat p(\mathbf x,s;\boldsymbol\xi_0)\big\}(t),
    \label{eq:mixed_time_solution}
\end{equation}
using the de~Hoog algorithm \cite{dehoog1982}.

\subsection{First-passage quantities}
\label{subsec:mixed_fpt}

Only the Dirichlet circles absorb probability. With the flux
\cref{eq:mixed_probability_flux} and $\mathbf n_k=-\mathbf e_{r_k}$ pointing
into the circle, the probability absorption rate at trap $k\in\mathcal D$ is
\begin{equation}
    f_k(t;\boldsymbol\xi_0)=\int_{\partial\Omega_k}\mathbf J(\mathbf x,t;\boldsymbol\xi_0)\cdot\mathbf n_k\,dS,
    \qquad k\in\mathcal D,
    \label{eq:mixed_fk_time}
\end{equation}
with Laplace transform
\begin{equation}
    \widehat f_k(s;\boldsymbol\xi_0)
    =D_\psi\widehat M(s)\,R_k\int_{-\pi}^{\pi}\left.\frac{\partial\widehat p}{\partial r_k}\right|_{r_k=R_k}d\theta_k,
    \qquad k\in\mathcal D,
    \label{eq:mixed_circle_flux}
\end{equation}
so each term is the rate at which probability enters trap $k$. The Neumann
circles satisfy
\begin{equation}
    \mathbf J\cdot\mathbf n_k=0,
    \qquad k\in\mathcal N,
    \label{eq:mixed_neumann_zero_flux}
\end{equation}
and therefore contribute no absorption flux. The total first-passage-time
density is then
\begin{equation}
    f_{\rm FPT}(t;\boldsymbol\xi_0)=\sum_{k\in\mathcal D}f_k(t;\boldsymbol\xi_0).
    \label{eq:mixed_absorption_flux}
\end{equation}

\paragraph{Closed-form flux}
Only the $m=0$ Fourier mode of $\partial\widehat p/\partial r_k$ survives the
angular integration in \cref{eq:mixed_circle_flux}. For a Dirichlet circle
$k\in\mathcal D$, the $m=0$ component of the source and of the translated
fields of all other circles (Dirichlet or Neumann) near $\partial\Omega_k$ is
$I_0(\alpha r_k)\,\mathcal T_k$, where
\begin{equation}
    \begin{aligned}
    \mathcal T_k
    &=\frac{K_0(\alpha\rho_k)}{2\pi D_\psi\widehat M(s)}
    \\
    &\quad+\sum_{\substack{\ell=1\\ \ell\neq k}}^{N_T}
    \Bigg[A_{0,\ell}\frac{K_0(\alpha d_{k\ell})}{\mathcal Q_{0,\ell}}
    +\sum_{n=1}^{N}(-1)^n\frac{K_n(\alpha d_{k\ell})}{\mathcal Q_{n,\ell}}
    \big(A_{n,\ell}\cos n\phi_{k\ell}+B_{n,\ell}\sin n\phi_{k\ell}\big)\Bigg],
    \end{aligned}
    \label{eq:mixed_Tk}
\end{equation}
which follows from \cref{eq:mixed_A0_explicit} and \cref{eq:mixed_S0} with
$\mathcal S_{0,k}=I_0(\alpha R_k)$. Since
$\partial_r I_0(\alpha r)=\alpha I_1(\alpha r)$ and
$\partial_r K_0(\alpha r)=-\alpha K_1(\alpha r)$,
\begin{equation}
    \widehat f_k(s)
    =2\pi R_k\,\alpha\,D_\psi\widehat M(s)
    \Big[I_1(\alpha R_k)\,\mathcal T_k-A_{0,k}\frac{K_1(\alpha R_k)}{K_0(\alpha R_k)}\Big],
    \qquad k\in\mathcal D .
    \label{eq:mixed_flux_modal}
\end{equation}
The zeroth cosine equation in \cref{eq:mixed_mode_equations} for
$k\in\mathcal D$ gives $I_0(\alpha R_k)\mathcal T_k+A_{0,k}=0$. Eliminating
$\mathcal T_k$ in \cref{eq:mixed_flux_modal} and using the Wronskian
identity $I_0(z)K_1(z)+I_1(z)K_0(z)=1/z$ at $z=\alpha R_k$ gives
\begin{equation}
    \widehat f_k(s)=-\frac{2\pi D_\psi\widehat M(s)\,A_{0,k}(s)}{I_0(\alpha R_k)\,K_0(\alpha R_k)},
    \qquad k\in\mathcal D .
    \label{eq:mixed_flux_A0}
\end{equation}

\paragraph{Survival and cumulative first-passage probability}
The survival probability, the first-passage-time density and the
cumulative first-passage probability are
\begin{equation}
    \begin{gathered}
    P(t;\boldsymbol\xi_0)=\int_{\Omega}p(\mathbf x,t;\boldsymbol\xi_0)\,d\mathbf x,
    \qquad
    f_{\rm FPT}(t;\boldsymbol\xi_0)=-\frac{dP}{dt},
    \\
    F(t;\boldsymbol\xi_0)=1-P(t;\boldsymbol\xi_0)=\int_0^t f_{\rm FPT}(\tau;\boldsymbol\xi_0)\,d\tau .
    \end{gathered}
    \label{eq:mixed_survival_fpt}
\end{equation}
Definitions \cref{eq:mixed_absorption_flux} and \cref{eq:mixed_survival_fpt}
are consistent: integrating the conservation law
$\partial p/\partial t+\nabla\cdot\mathbf J=0$ over $\Omega$ and applying the
divergence theorem gives $-dP/dt=\sum_{k\in\mathcal D}f_k(t)=f_{\rm FPT}$,
since the Neumann boundaries contribute nothing by
\cref{eq:mixed_neumann_zero_flux} and the contribution from
$|\mathbf x|\to\infty$ vanishes at every finite $t$. With
$\widehat f_{\rm FPT}(s)=\sum_{k\in\mathcal D}\widehat f_k(s)$ and $P(0)=1$,
\begin{equation}
    \widehat P(s;\boldsymbol\xi_0)=\frac{1-\widehat f_{\rm FPT}(s;\boldsymbol\xi_0)}{s},
    \qquad
    \widehat F(s;\boldsymbol\xi_0)=\frac{\widehat f_{\rm FPT}(s;\boldsymbol\xi_0)}{s},
    \label{eq:mixed_survival_laplace}
\end{equation}
so the survival probability is obtained from the boundary fluxes, without
integrating $p$ over the unbounded domain.

Although the Neumann circles do not absorb probability, they modify the
multipole coefficients and consequently alter transport pathways,
shielding, residence times, and the absorption at the Dirichlet circles.

\section{Small-radius Asymptotics for Traps}
\label{sec:asymptotics}

When all circles are absorbing
($\mathcal{N}=\emptyset$, $N_T=N_D$) and traps are small compared with their separations and with the
distance to the release point, the Laplace-domain problem
\crefrange{eq:mixed_helmholtz}{eq:mixed_far_field} admits a reduced description
by matched asymptotic expansions, following \cite{lindsay2016hybrid,Lindsay2022,LaCroix2026}.
The result is an $N_T\times N_T$ linear system for the trap fluxes, which
complements the multipole system of \cref{subsec:mixed_basis} and makes
the dependence on the geometry and on the memory kernel explicit.

We write the trap radii as
\begin{equation}
R_k=\varepsilon a_k,
\qquad 0<\varepsilon\ll1,
\qquad a_k=\mathcal{O}(1),
\qquad k=1,\ldots,N_T,
\label{eq:small_radii}
\end{equation}
and assume that the centers are well separated in the limit as $\varepsilon\to0$,
$d_{k\ell}=|\mathbf{x}_\ell-\mathbf{x}_k|=\mathcal{O}(1)$ for $k\neq\ell$,
and that the release point is not close to any trap,
$\rho_k=|\boldsymbol{\xi}_0-\mathbf{x}_k|=\mathcal{O}(1)$.

\paragraph{Green's function}
The free-space Green's function of \cref{eq:mixed_helmholtz} with source at
$\mathbf{x}'$ is
\begin{equation}
G(\mathbf{x},s;\mathbf{x}')
=\frac{1}{2\pi D_\psi\widehat{M}(s)}\,
K_0\big(\alpha(s)\,|\mathbf{x}-\mathbf{x}'|\big),
\label{eq:greens}
\end{equation}
so that $G(\mathbf{x},s;\boldsymbol{\xi}_0)=\widehat{p}_{\mathrm{src}}(\mathbf{x},s;\boldsymbol{\xi}_0)$,
\cref{eq:mixed_source_solution}. Using
$K_0(z)=-\log z+\log2-\gamma_e+\mathcal{O}(z^2\log z)$ as $z\to0$, where
$\gamma_e$ is the Euler--Mascheroni constant,
\begin{equation}
G(\mathbf{x},s;\mathbf{x}')
= -\frac{\log|\mathbf{x}-\mathbf{x}'|}{2\pi D_\psi\widehat{M}(s)}
+\mathcal{R}(s)+o(1),
\quad
\mathcal{R}(s)
=\frac{\log2-\gamma_e-\log\alpha(s)}{2\pi D_\psi\widehat{M}(s)},
\qquad \mathbf{x}\to\mathbf{x}',
\label{eq:greens_local}
\end{equation}
where $\log\alpha$ is the principal branch.

\paragraph{Inner problem}
Near trap $k$ we introduce the stretched variable and inner solution
\begin{equation}
\mathbf{z}=\frac{\mathbf{x}-\mathbf{x}_k}{\varepsilon},
\qquad
v(\mathbf{z},s)=\widehat{p}(\mathbf{x}_k+\varepsilon\mathbf{z},s;\boldsymbol{\xi}_0).
\label{eq:inner_variables}
\end{equation}
Since $\rho_k=\mathcal{O}(1)$, the source lies in the outer region and
\crefrange{eq:mixed_helmholtz}{eq:mixed_far_field} become
\begin{equation}
\Delta_{\mathbf{z}}v-\varepsilon^2\alpha^2(s)\,v=0,
\quad |\mathbf{z}|>a_k,
\qquad
v=0,\quad |\mathbf{z}|=a_k .
\label{eq:inner_problem}
\end{equation}
We work in the regime $\varepsilon|\alpha(s)|\ll1$, which excludes only
the early-time limit $t\to0^{+}$ (large $|s|$). The leading-order inner
solution is then
\begin{equation}
v\sim\sigma_k\nu_k\log\frac{|\mathbf{z}|}{a_k},
\qquad
\nu_k=-\frac{1}{\log(\varepsilon a_k)}=-\frac{1}{\log R_k},
\label{eq:inner_solution}
\end{equation}
where $\sigma_k(s)$ is an amplitude to be determined. In the logarithmic term \cref{eq:inner_solution}, the quantity $a_k$ can be replaced by the logarithmic capacitance of the shape to extend this theory to absorbers of general shape (see \cite{Lindsay2022}). Writing its far
field in outer variables gives the matching condition
\begin{equation}
\widehat{p}\sim
\sigma_k\nu_k\log|\mathbf{x}-\mathbf{x}_k|+\sigma_k,
\qquad \mathbf{x}\to\mathbf{x}_k .
\label{eq:matching}
\end{equation}

\paragraph{Outer problem}
The leading-order outer solution $\widehat p_0$, which contains all
orders in the logarithmic gauges $\nu_1,\ldots,\nu_{N_T}$, satisfies
\cref{eq:mixed_helmholtz} in
$\mathbb{R}^2\setminus\{\mathbf{x}_1,\ldots,\mathbf{x}_{N_T}\}$ together
with the singular behavior \cref{eq:matching} at each center.
By \cref{eq:greens_local}, each logarithmic singularity is produced by a
multiple of $G(\mathbf{x},s;\mathbf{x}_k)$, so
\begin{equation}
\widehat{p}_0(\mathbf{x},s;\boldsymbol{\xi}_0)
=G(\mathbf{x},s;\boldsymbol{\xi}_0)
-2\pi D_\psi\widehat{M}(s)\sum_{\ell=1}^{N_T}\sigma_\ell\nu_\ell\,
G(\mathbf{x},s;\mathbf{x}_\ell).
\label{eq:outer_solution}
\end{equation}
The logarithmic terms of \cref{eq:outer_solution} agree with
\cref{eq:matching} automatically. Equating the regular parts as
$\mathbf{x}\to\mathbf{x}_k$ gives
\begin{equation}
\sigma_k
=G(\mathbf{x}_k,s;\boldsymbol{\xi}_0)
-2\pi D_\psi\widehat{M}(s)\Big(\sigma_k\nu_k\,\mathcal{R}(s)
+\sum_{\substack{\ell=1\\ \ell\neq k}}^{N_T}\sigma_\ell\nu_\ell\,G(\mathbf{x}_k,s;\mathbf{x}_\ell)\Big),
\qquad k=1,\ldots,N_T ,
\label{eq:strengths}
\end{equation}
or, in matrix form with $\boldsymbol{\sigma}=(\sigma_1,\ldots,\sigma_{N_T})^T$,
\begin{equation}
\Big(\mathbf{I}+2\pi D_\psi\widehat{M}(s)\,\mathcal{G}\mathcal{V}\Big)\boldsymbol{\sigma}
=\mathbf{g},
\qquad
\mathcal{G}_{k\ell}=
\begin{cases}
\mathcal{R}(s), & k=\ell,\\
G(\mathbf{x}_k,s;\mathbf{x}_\ell), & k\neq\ell,
\end{cases}
\label{eq:linear_system}
\end{equation}
where $\mathcal{V}=\mathrm{diag}(\nu_1,\ldots,\nu_{N_T})$ and
$\mathbf{g}=\big(G(\mathbf{x}_1,s;\boldsymbol{\xi}_0),\ldots,
G(\mathbf{x}_{N_T},s;\boldsymbol{\xi}_0)\big)^T$.

\paragraph{First-passage quantities}
On a small circle about $\mathbf{x}_k$, with $\mathbf{n}_k=-\mathbf{e}_{r_k}$
as in \cref{eq:mixed_circle_flux},
$\widehat{\mathbf{J}}\cdot\mathbf{n}_k
=D_\psi\widehat{M}\,\partial_{r_k}\widehat{p}
\sim D_\psi\widehat{M}\,\sigma_k\nu_k/r_k$. Integrating over the circle
gives the absorption rate of trap $k$,
\begin{equation}
\widehat{f}_k(s;\boldsymbol{\xi}_0)
=2\pi D_\psi\widehat{M}(s)\,\nu_k\,\sigma_k(s).
\label{eq:flux_asymptotic}
\end{equation}
The survival and cumulative first-passage probabilities then follow from
\cref{eq:mixed_survival_laplace}. As a check,
$\int_{\mathbb{R}^2}G(\mathbf{x},s;\mathbf{x}')\,d\mathbf{x}
=1/(D_\psi\widehat{M}\alpha^2)=1/s$, so integrating
\cref{eq:outer_solution} over $\mathbb{R}^2$ gives
$\int_{\mathbb{R}^2}\widehat{p}_0\,d\mathbf{x}=\big(1-\sum_{k=1}^{N_T}\widehat{f}_k\big)/s$, in
agreement with \cref{eq:mixed_survival_laplace}; the difference between
integrating over $\mathbb{R}^2$ and over $\Omega$ is
$\mathcal{O}(\varepsilon^2\log\varepsilon)$.

With $\tilde{\sigma}_k=2\pi D_\psi\widehat{M}(s)\,\sigma_k$, the system
\cref{eq:linear_system} becomes
\begin{equation}
\big(\mathbf{I}+\mathcal{K}(\alpha)\mathcal{V}\big)\tilde{\boldsymbol{\sigma}}
=\mathbf{k}_0(\alpha),
\qquad
\mathcal{K}_{k\ell}=
\begin{cases}
\log2-\gamma_e-\log\alpha, & k=\ell,\\
K_0(\alpha d_{k\ell}), & k\neq\ell,
\end{cases}
\label{eq:asymptotic_system_alpha}
\end{equation}
where
$\mathbf{k}_0(\alpha)=\big(K_0(\alpha\rho_1),\ldots,K_0(\alpha\rho_{N_T})\big)^T
=2\pi D_\psi\widehat{M}(s)\,\mathbf{g}$
and $\widehat{f}_k=\nu_k\tilde{\sigma}_k$, so the approximate fluxes
depend on $s$ and $\widehat{M}$ only through $\alpha(s)$, as the exact
fluxes do (Eq.~\cref{eq:subordination}).

We now show how this asymptotic approximation relates to the multipole
system. Retaining only the monopole terms ($N=0$) in the mode equations
\cref{eq:mixed_mode_equations} and eliminating $A_{0,k}$ with
\cref{eq:mixed_flux_A0} gives
\begin{equation}
\widehat f_k\,K_0(\alpha R_k)
+\sum_{\substack{\ell=1\\ \ell\neq k}}^{N_T}I_0(\alpha R_\ell)\,\widehat f_\ell\,K_0(\alpha d_{k\ell})
=K_0(\alpha\rho_k),
\qquad k=1,\ldots,N_T.
\label{eq:monopole_system}
\end{equation}
When $\alpha R_k\ll1$, that is $\varepsilon|\alpha|\ll1$, we have
$I_0(\alpha R_\ell)=1+\mathcal{O}\big((\alpha R_\ell)^2\big)$ and
$K_0(\alpha R_k)=-\log R_k+\log2-\gamma_e-\log\alpha
+\mathcal{O}\big((\alpha R_k)^2\log(\alpha R_k)\big)
=\nu_k^{-1}+\mathcal{K}_{kk}+\cdots$, with $\mathcal{K}$ as in
\cref{eq:asymptotic_system_alpha}. To leading order this turns
\cref{eq:monopole_system} into
$\mathcal{V}^{-1}\widehat{\mathbf f}+\mathcal{K}\widehat{\mathbf f}
=\mathbf{k}_0(\alpha)$, which is
\cref{eq:asymptotic_system_alpha} with
$\widehat{\mathbf f}=\mathcal{V}\tilde{\boldsymbol\sigma}$. The asymptotic
system is therefore the small-$\alpha R_k$ limit of the monopole
truncation. The neglected terms are algebraic in $\varepsilon$; the
remainders in the expansions of $I_0$ and $K_0$ are
$\mathcal{O}\big((\varepsilon\alpha)^2\log(\varepsilon\alpha)\big)$ and the
higher multipoles contribute at $\mathcal{O}(\varepsilon^2)$. Since $\widehat f_k=\mathcal{O}(1/|\log\varepsilon|)$, the resulting error in the fluxes is $\mathcal{O}(\varepsilon^2/|\log\varepsilon|)$ at fixed $s$.

\section{Numerical Results and Validation}
\label{sec:results}
All results are reported in dimensionless form. We introduce a reference length $L_0$ and a characteristic time $t^*$, and define
\begin{equation}
    \mathbf{x}=L_0\mathbf{x}', \qquad
    t=t^*t', \qquad
    s=\frac{s'}{t^*}, \qquad
    p=L_0^{-2}p', \qquad
    \widehat{M}'(s')=t^*\,\widehat{M}(s).
    \label{eq:scaling}
\end{equation}
The dimensionless diffusion coefficient is $D_\psi'=D_\psi/L_0^2$. We take $L_0=\sqrt{D_\psi}$, so that $D_\psi'=1$. Waiting-time parameters are in units of $t^*$, and primes are omitted.

\subsection{Five non-overlapping traps}
Results are presented for the effects of the memory kernel on
the probability density, breakthrough behavior, survival probability, and
first-passage-time distribution.
We first validate the method for five absorbing traps
by comparison with an independent solver for the EXP kernel
and the small-radius asymptotic solutions of Section~4.
We then examine the influence of temporal memory on
the spatial probability density and first-passage statistics.

\begin{figure}[htbp]
    \centering
    \includegraphics[width=0.28\linewidth]
        {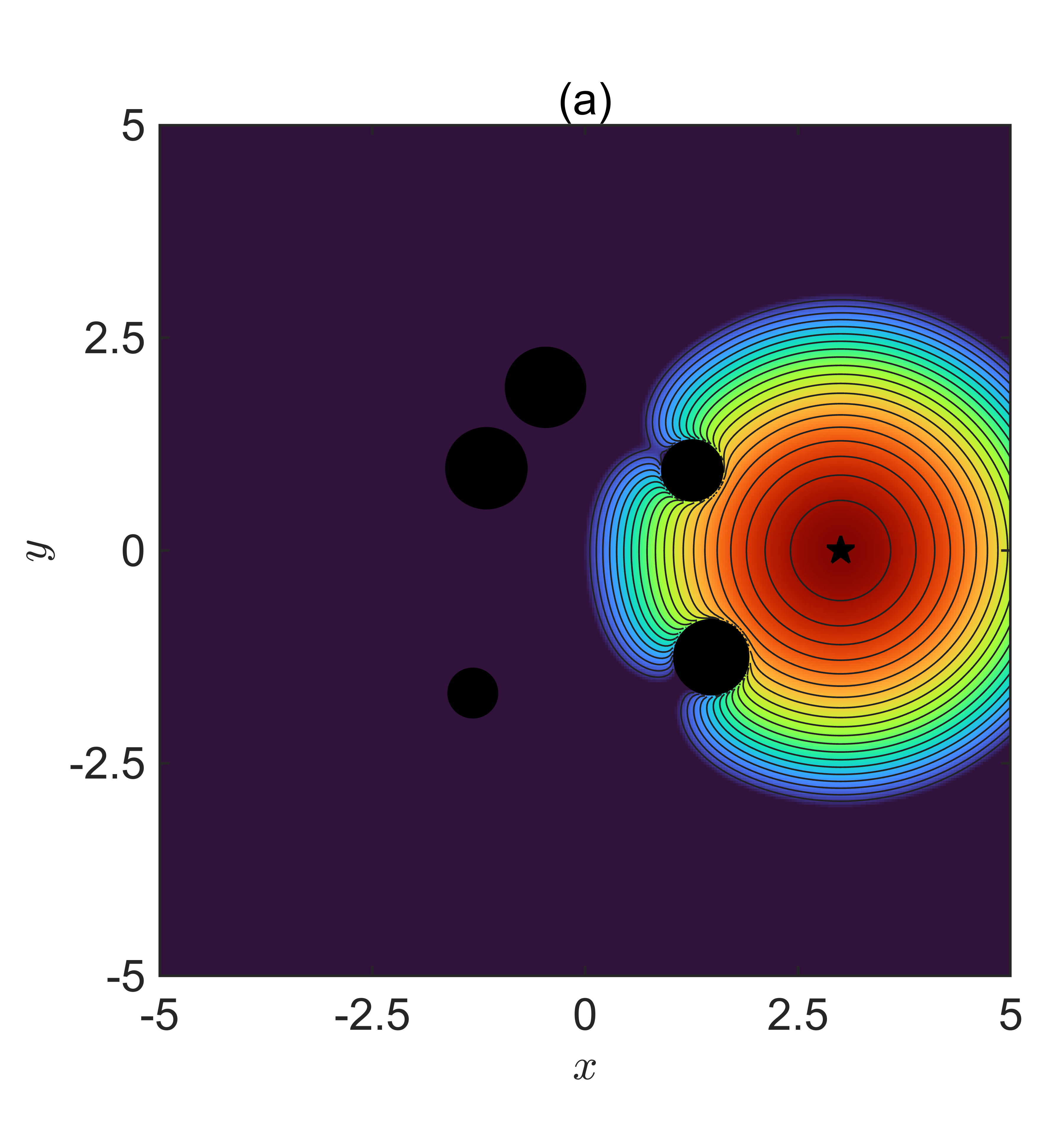}%
    \hfill
    \includegraphics[width=0.28\linewidth]
        {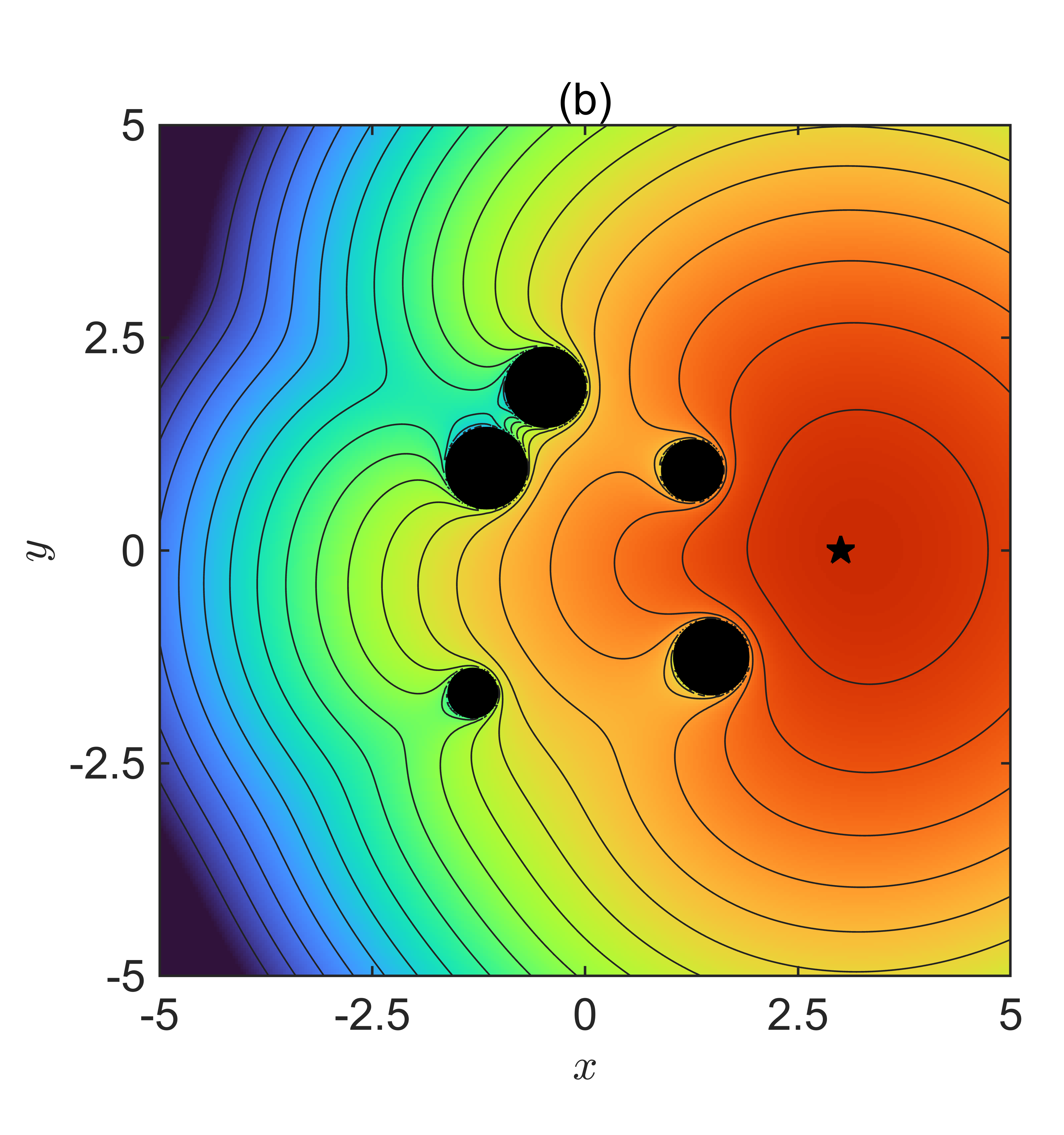}%
    \hfill
    \includegraphics[width=0.28\linewidth]
        {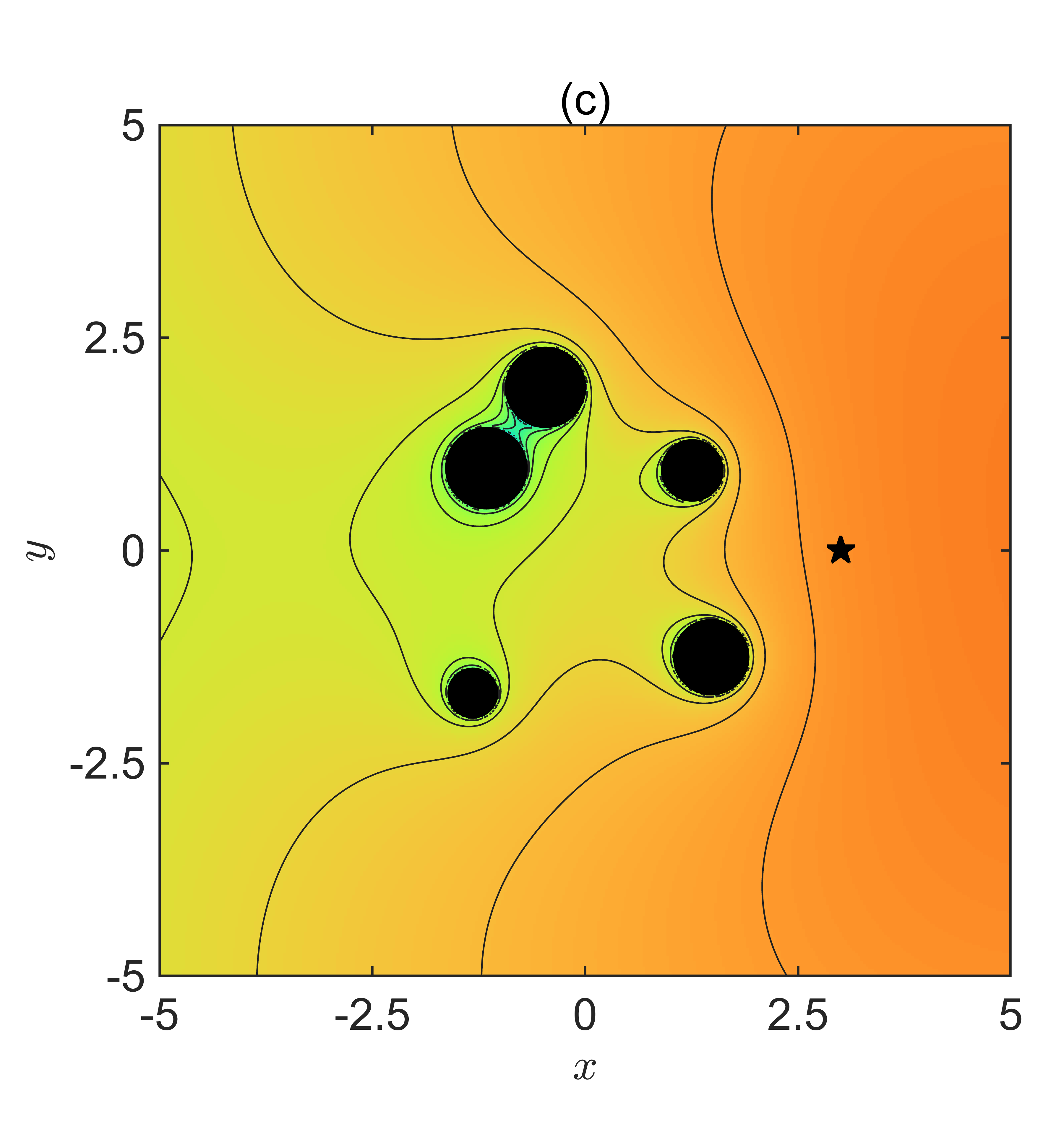}%
    \hfill
    \includegraphics[width=0.098\linewidth]
        {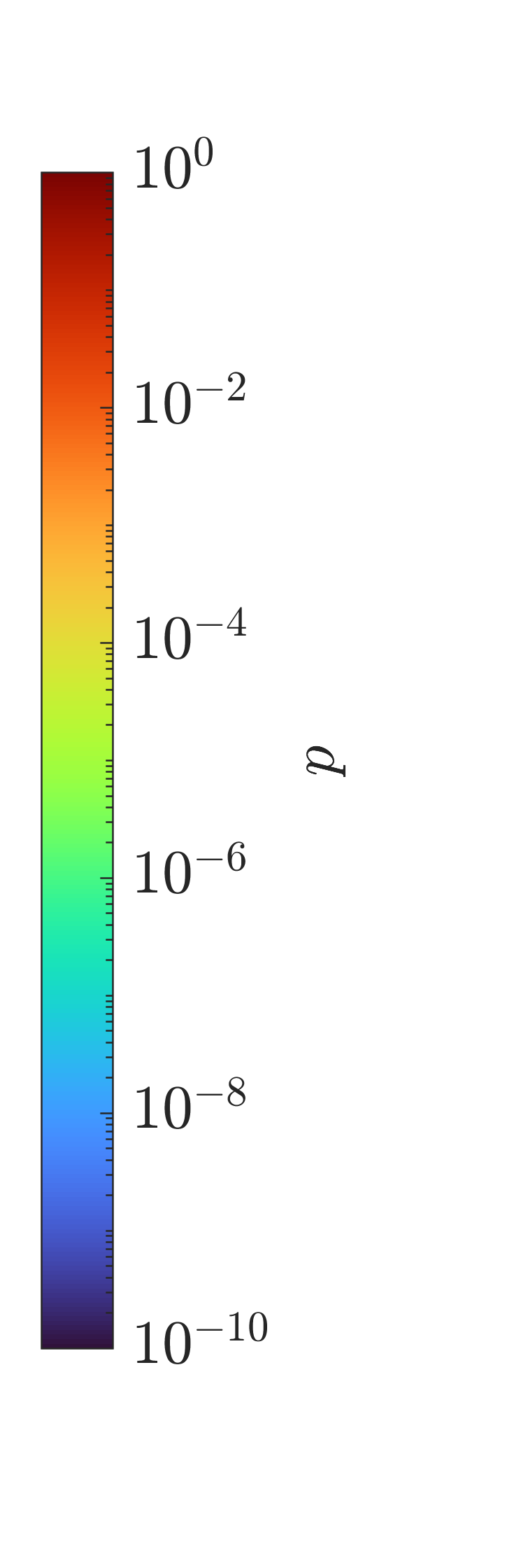}

    \caption{Spatial distribution of the probability density
    $p(\mathbf{x},t;\boldsymbol{\xi}_0)$ for the EXP kernel at
    (a) $t=0.1$, (b) $t=1$, and (c) $t=10$, obtained using the
    Fourier--Bessel method. All panels share a logarithmic color
    scale ranging from $10^{-10}$ to $1$ and show contours of
    constant probability density. Black disks represent absorbing
    traps, and the black star indicates the release location.}
    \label{fig:exp_density_snapshots}
\end{figure}

\paragraph{Validation for the EXP kernel}
\label{subsec:lindsay_validation}
Five
non-overlapping and non-aligned circular traps are considered (\cref{fig:exp_density_snapshots}).
The geometry is generated by rejection sampling with a fixed random seed,
so that  all simulations are
performed for exactly the same configuration.
The  radii are drawn  from
$[0.25,0.50]$, with a minimum gap of $0.20$ between any two circles.
A unit point mass is  released at
 \(\boldsymbol{\xi}_0=(3,0)\) (black star).
 Inversion uses the de~Hoog algorithm with $M=20$ and
$\mathrm{tol}=10^{-9}$.

\cref{fig:exp_density_snapshots} illustrates the spatiotemporal
evolution of the probability density following the point release for the EXP waiting-time distribution with $\lambda_0=1$ (no memory).

The Fourier truncation order $N$ is selected by monitoring the maximum residual
of the absorbing boundary condition:
\begin{equation}
    \mathcal{E}_{\mathrm{BC}}(N,s)
    =
    \max_{1\leq k\leq N_T}
    \max_{0\leq\theta_k\leq 2\pi}
    \left|
    \widehat p
    \left(
    R_k,\theta_k,s;\boldsymbol{\xi}_0
    \right)
    \right|,
    \label{eq:boundary_residual_results}
\end{equation}
evaluated at $190$ equally spaced points on each circle. For the five traps we use $N=12$, for which $\mathcal{E}_{\mathrm{BC}}<10^{-7}$ for all kernels in \cref{tab:kernels}, and $N=14$ in the comparison below. The narrow gaps in \cref{subsec:faraday_cage,subsec:lattice_arrays} require larger $N$.

\begin{figure}[htbp]
    \centering
\includegraphics[width=0.7\linewidth,trim=0 0 0 8mm,clip]
    {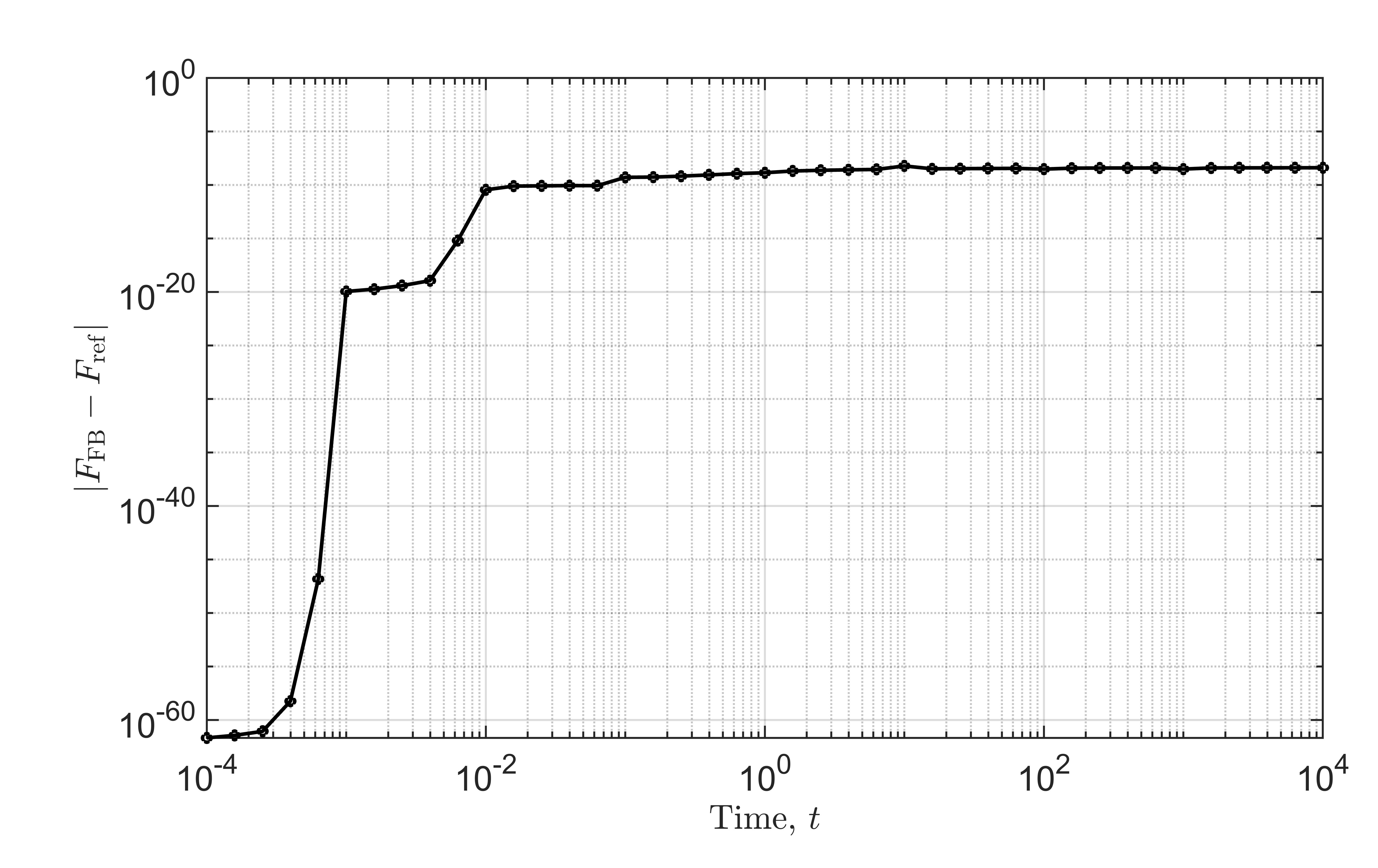}

    \caption{Independent validation of the five-circle EXP solution
    against the  method of
La Croix and Lindsay~\cite{LaCroix2026}.
    Absolute difference between the two solutions using their
    respective Laplace inversion methods.}
    \label{fig:lindsay_fpt_panel}
\end{figure}

The classical EXP case is compared with a calculation based on the
 lightning method of
La Croix and Lindsay~\cite{LaCroix2026}.
\Cref{fig:lindsay_fpt_panel} shows the absolute difference
between the two solutions.

\begin{figure}[htbp]
    \centering
    \includegraphics[width=0.28\linewidth]
    {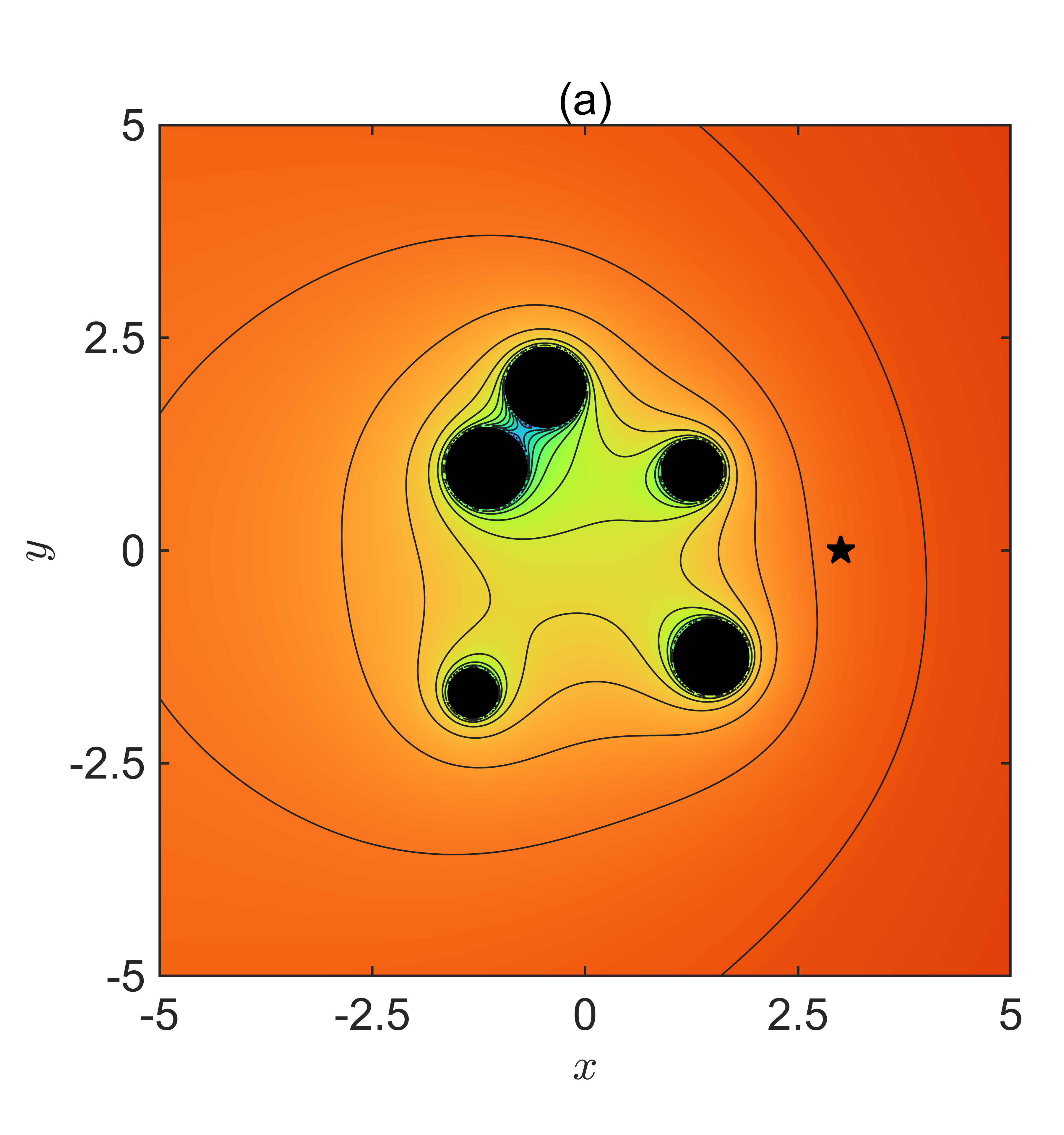}
    \hfill
    \includegraphics[width=0.28\linewidth]
    {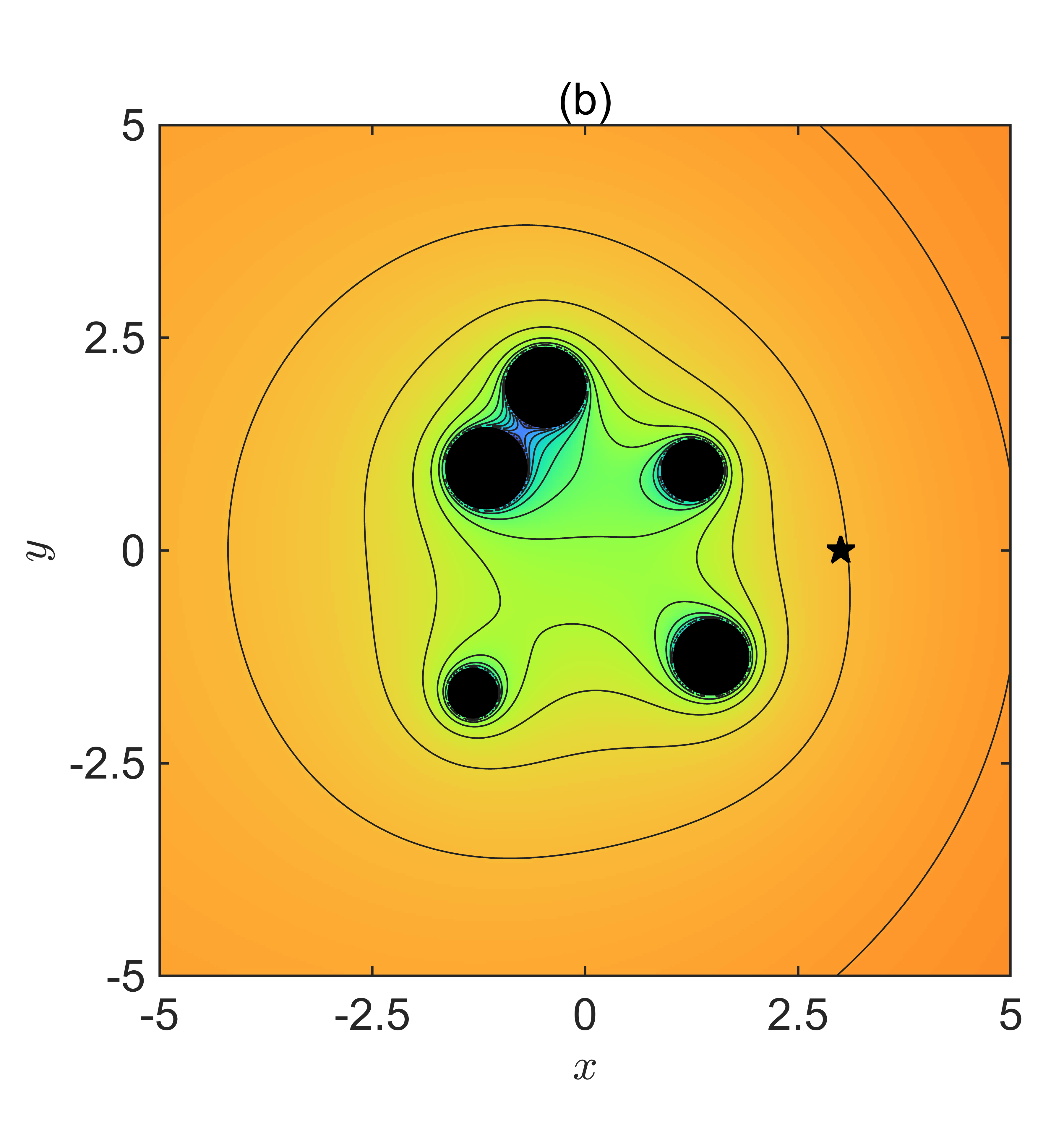}
    \hfill
    \includegraphics[width=0.28\linewidth]
    {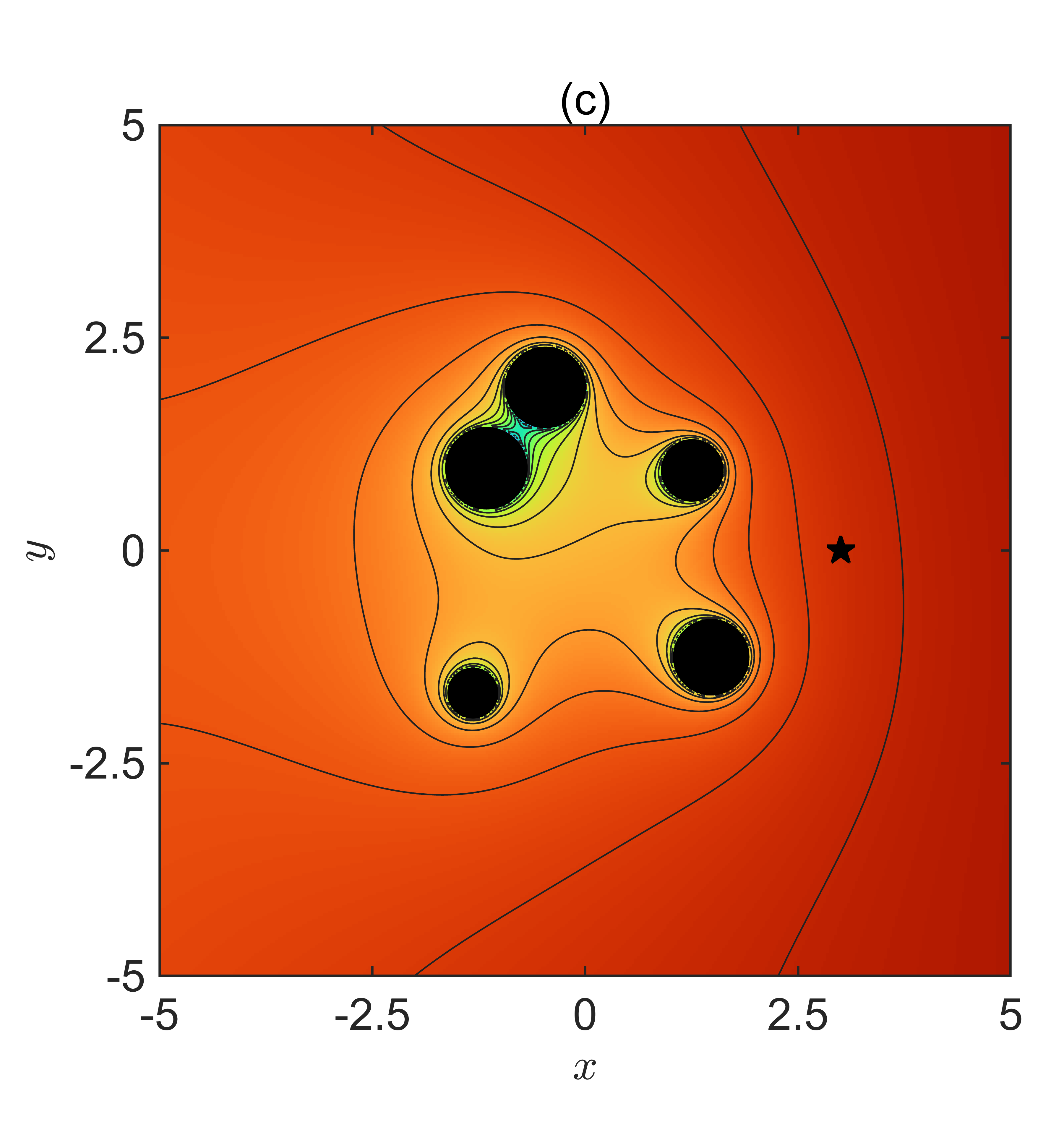}
    \hfill
    \includegraphics[width=0.098\linewidth]
    {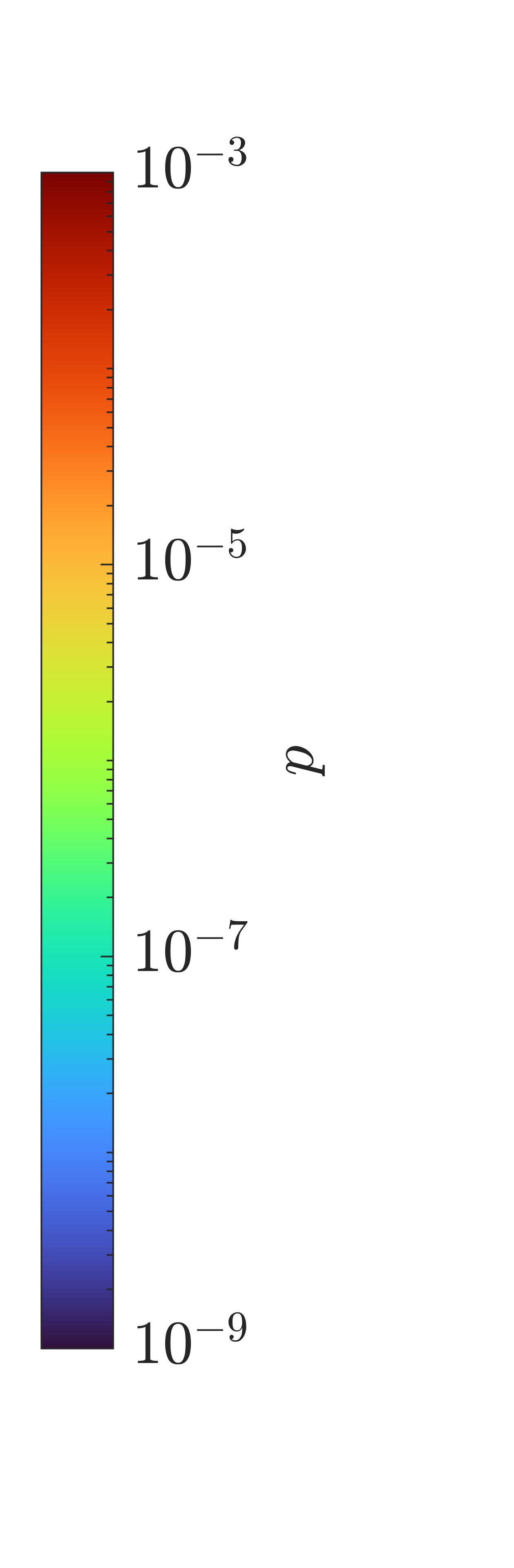}
    \caption{
    Probability-density fields at $t=100$ for the five-circle
    geometry:
    (a) EXP, (b) GG, and (c) TPL.
    All panels share a common logarithmic color scale and
    contour levels. Black disks represent absorbing traps,
    and the black star indicates the release location.
    The probability density vanishes on the absorbing
    boundaries.
   }
    \label{fig:spatial_kernel_comparison}
\end{figure}

\FloatBarrier
\paragraph{Effect of the memory kernel on first-passage statistics}
\label{subsec:kernel_comparison}
\Cref{fig:spatial_kernel_comparison} compares the spatial
probability-density fields at $t=100$ for the EXP, GG, and TPL
kernels, using the parameters listed in
\cref{tab:kernels}.
\begin{table}[htbp]
\centering
\caption{Memory kernels used in the simulations.}
\label{tab:kernels}
\small
\begin{tabular}{l>{\raggedright\arraybackslash}p{3.6cm}
                  >{\raggedright\arraybackslash}p{5.0cm}}
\hline
\textbf{Kernel} & \textbf{Parameters} &
\textbf{Transport character} \\
\hline
EXP & $\lambda_0=1$ &
    Classical (Fickian); $\langle t\rangle=1$ \\
TPL & $\beta=0.5,\; t_1=1,\; \tau_2=10$ &
    Subdiffusive for $t_1\ll t\ll t_2$, Fickian for
    $t\gg t_2$; $\langle t\rangle=2.411$ \\
GG & $a=0.5,\; q=2,\; \lambda_g=1$ &
    Fickian at late times;
    $\langle t\rangle=0.338$ \\
\hline
\end{tabular}
\end{table}

 Traps located closer to the release
point intercept part of the probability flux that would otherwise
reach more distant traps, resulting in a shielding effect.

While the geometry determines the spatial distribution of
absorption, temporal memory influences the rate of probability
spreading and the amount of probability remaining in the domain
at a given time. The differences among the density fields
therefore reflect the interplay between temporal memory,
spatial spreading, and geometric shielding.

\begin{figure}[htbp]
    \centering
    \includegraphics[width=0.49\linewidth]
    {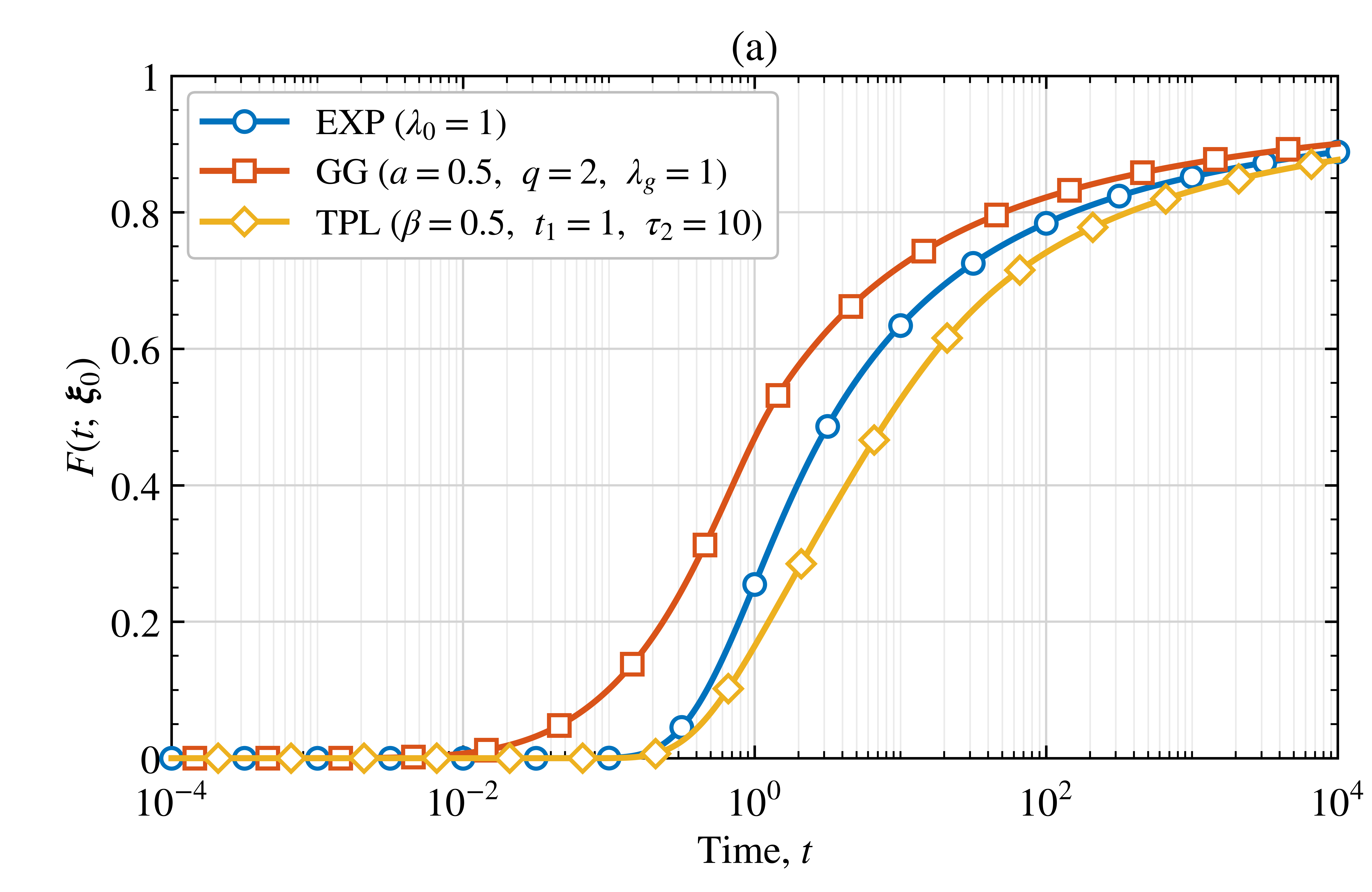}
    \hfill
    \includegraphics[width=0.49\linewidth]
    {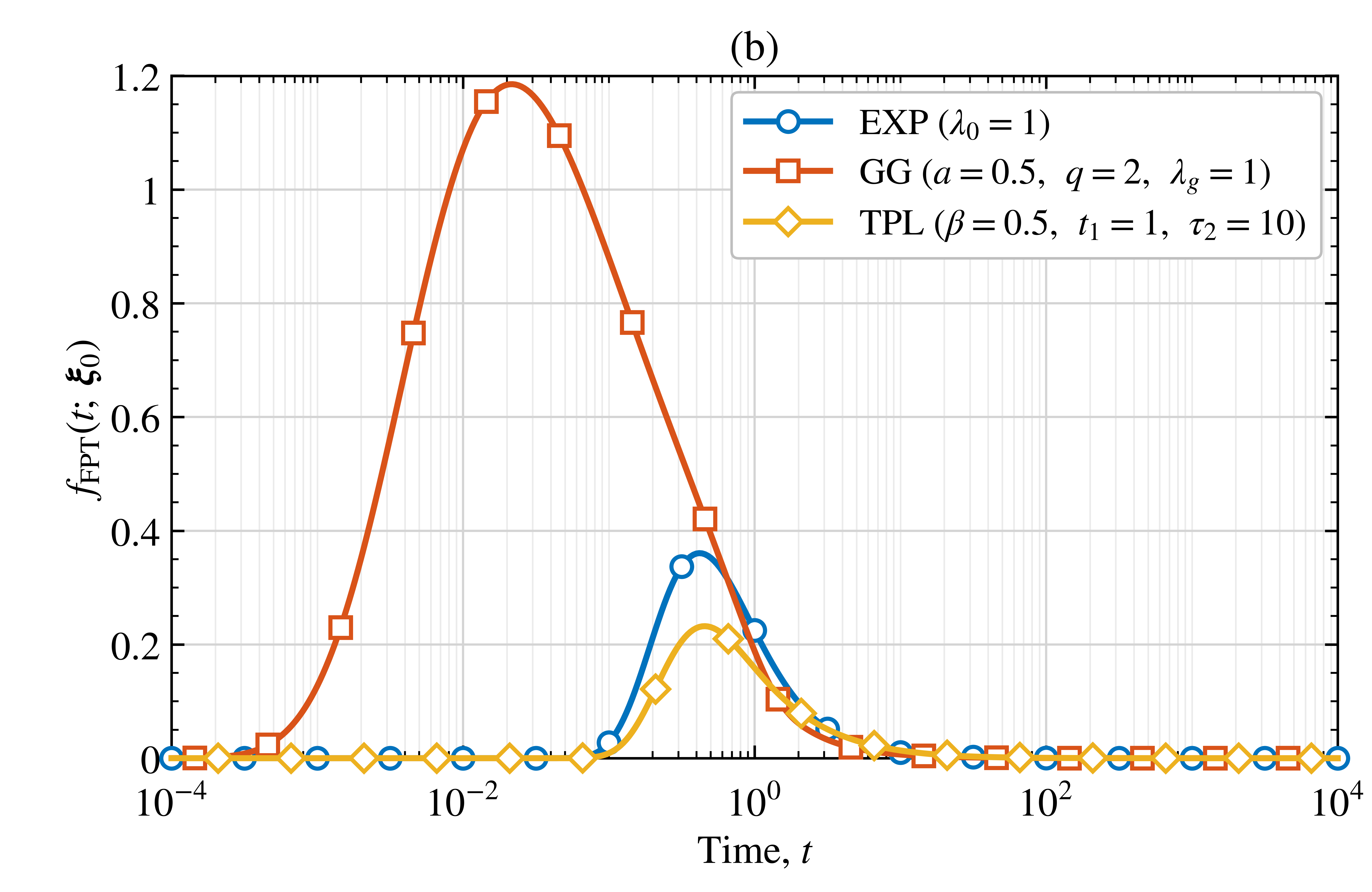}
    \caption{
    Effect of the memory kernel on first-passage statistics for
    the five-circle geometry:
    (a) cumulative first-passage probability and
    (b) total first-passage-time density for the EXP, GG,
    and TPL kernels.
   }
    \label{fig:physical_btc_comparison}
\end{figure}

\Cref{fig:physical_btc_comparison} compares the cumulative
first-passage probability $F(t;\boldsymbol{\xi}_0)$ and the total
first-passage-time density $f_{\mathrm{FPT}}(t;\boldsymbol{\xi}_0)$
for the EXP, GG, and TPL kernels.

For the selected parameters, GG accelerates particle capture
relative to EXP, whereas TPL delays it. The GG first-passage-time
density exhibits an earlier and higher peak, while TPL produces
a lower and slightly later peak and a broader temporal response.

\paragraph{Relation between kernels and late-time behavior}

The Laplace-domain first-passage densities depend on the memory
kernel through $\alpha(s)$. The expansion coefficients in
\cref{eq:mixed_flux_A0} contain the prefactor
$1/(D_\psi\widehat M(s))$, which cancels the corresponding
prefactor in the absorption flux.
Denoting by $\widehat f^{\,\mathrm{F}}_{\mathrm{FPT}}$
the Fickian solution with diffusivity $D_\psi$, we obtain
\begin{equation}
    \widehat f_{\mathrm{FPT}}(s)
    =
    \widehat f^{\,\mathrm{F}}_{\mathrm{FPT}}
    \left(\frac{s}{\widehat M(s)}\right),
    \qquad
    \widehat F(s)
    =
    \frac{1}{s}
    \widehat f^{\,\mathrm{F}}_{\mathrm{FPT}}
    \left(\frac{s}{\widehat M(s)}\right).
    \label{eq:subordination}
\end{equation}
The geometry therefore enters through the Fickian solution,
while the temporal memory modifies its Laplace-domain argument.

The waiting-time distributions considered here have finite first
and second moments, so that
$\widehat M(s)=\widehat M(0)+O(s)$ as $s\to0$.
Consequently, all  models recover Fickian transport at late
times, with an effective diffusivity
$    D_{\mathrm{eff}}
    =
    D_\psi\widehat M(0)
    =
    \frac{D_\psi}{\langle t\rangle}$.

\begin{figure}[htbp]
    \centering
    \includegraphics[width=0.49\linewidth]
    {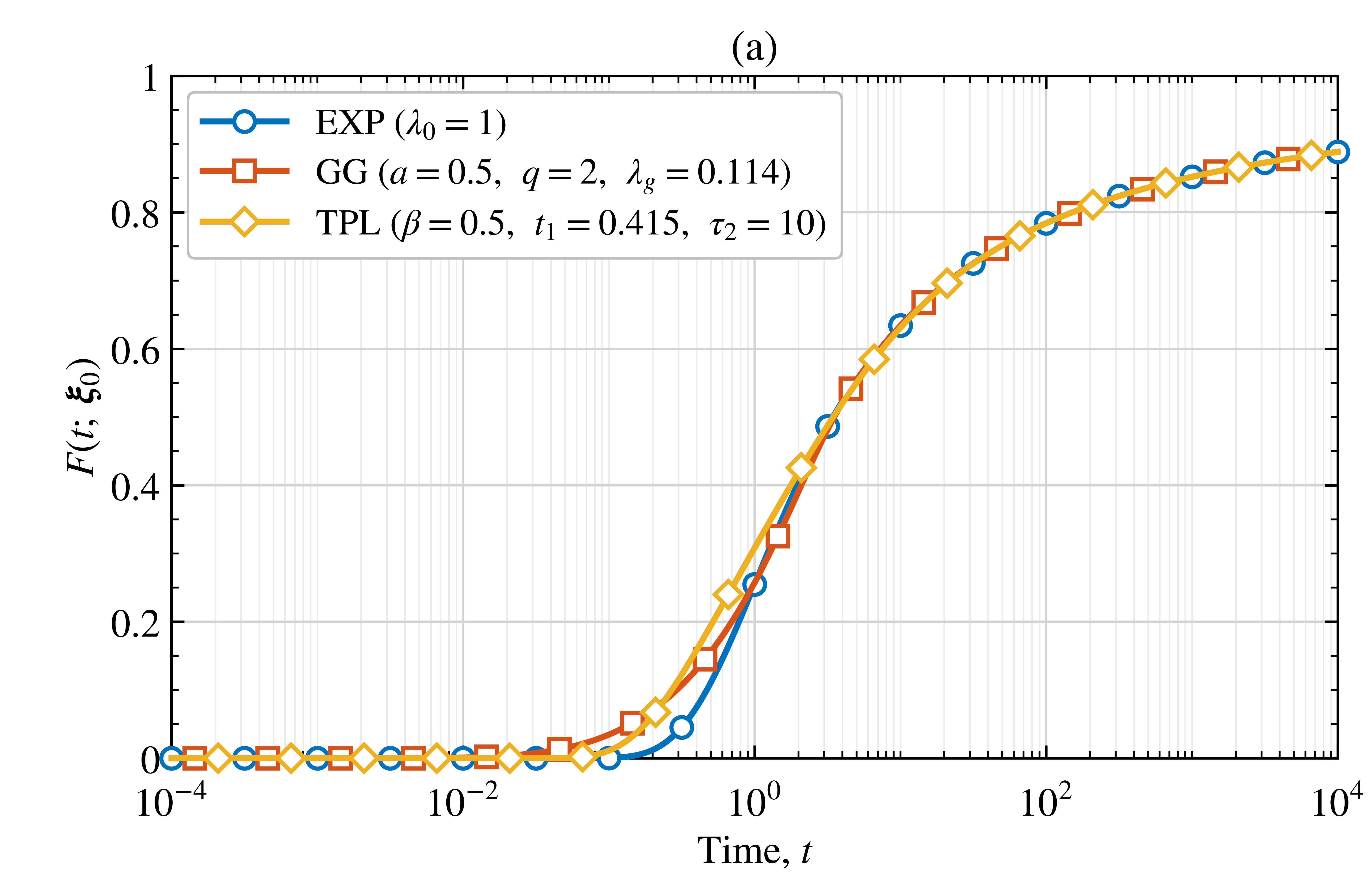}
    \hfill
    \includegraphics[width=0.49\linewidth]
    {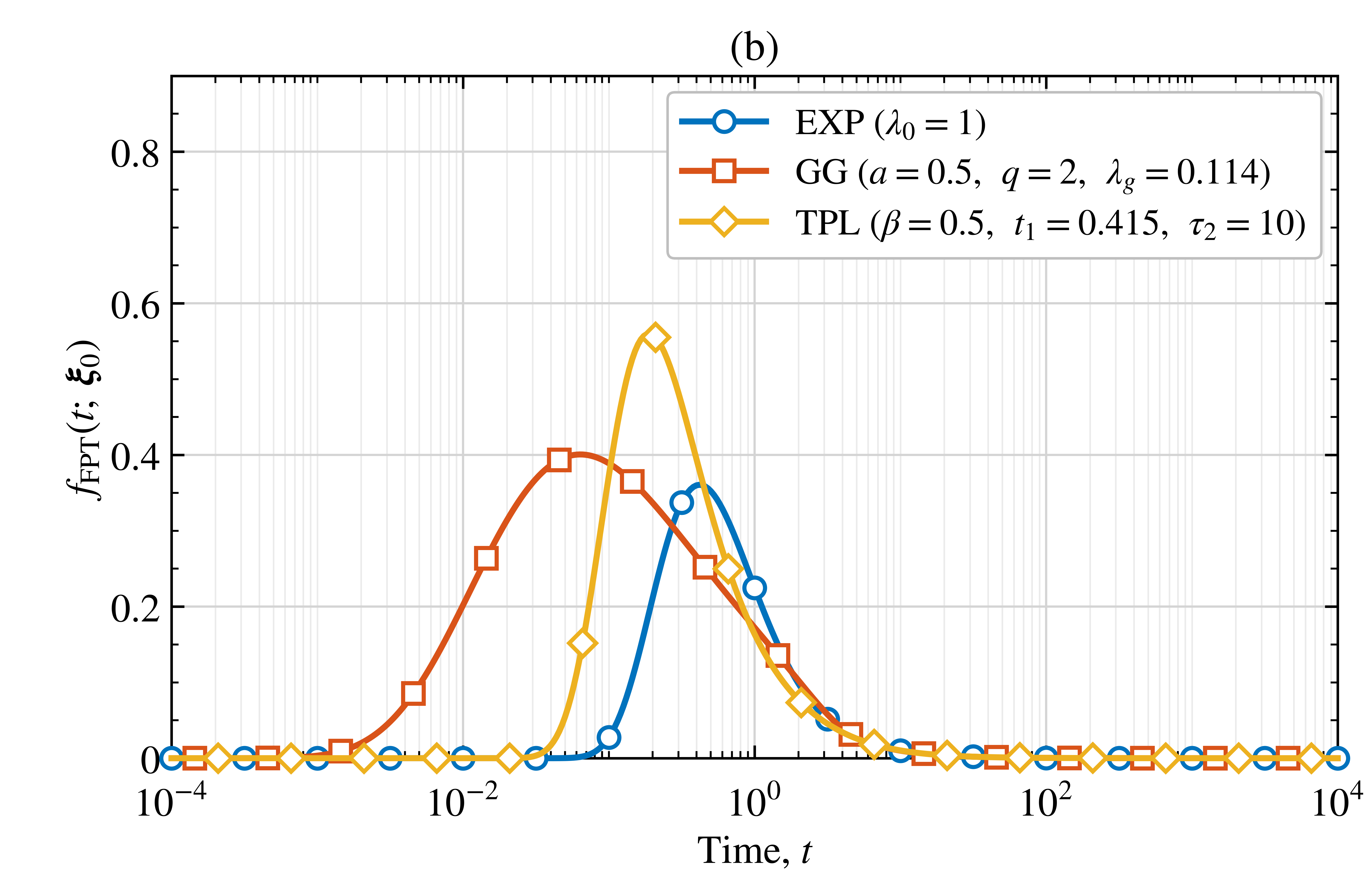}
    \caption{Effect of the waiting-time distribution at equal mean waiting
    times, $\langle t\rangle=1$, for the five-circle geometry:
    (a) cumulative first-passage probability and
    (b) total first-passage-time density. The shape parameters are those of
    \cref{tab:kernels}; only $\lambda_g$ and $t_1$ are changed.}
    \label{fig:equal_mean_kernels}
\end{figure}

The ordering in \cref{fig:physical_btc_comparison} follows the mean waiting times. At fixed shape parameters, \cref{eq:subordination} implies that rescaling the waiting times to unit mean gives $F_{\langle t\rangle=1}(t)=F(\langle t\rangle\,t)$ (\cref{fig:equal_mean_kernels}). At equal means the cumulative curves differ by less than $0.01$ for $t\ge5$. They separate only at early times, by at most about $0.085$, near  $t=0.45$. GG is ahead until $t\approx0.25$, because $\psi(t)\sim t^{-1/2}$ as $t\to0$ makes very short waits likely, and TPL is ahead from then until $t\approx3.5$. The delay of TPL in \cref{fig:physical_btc_comparison} is therefore an effect of its larger mean. With the mean fixed, its many short waits make the early arrivals faster than for EXP.

Equation~\cref{eq:subordination} also applies to the individual
trap absorption densities. Since $s/\widehat M(s)\to0$ as
$s\to0$ for the kernels considered here, the eventual capture
fractions of the individual traps are independent of the memory
kernel.

\paragraph{Sensitivity to the memory-kernel parameters}

The sensitivity of the first-passage statistics is examined
by varying one kernel parameter at a time.

\begin{figure}[htbp]
    \centering
    \includegraphics[width=0.43\linewidth]
    {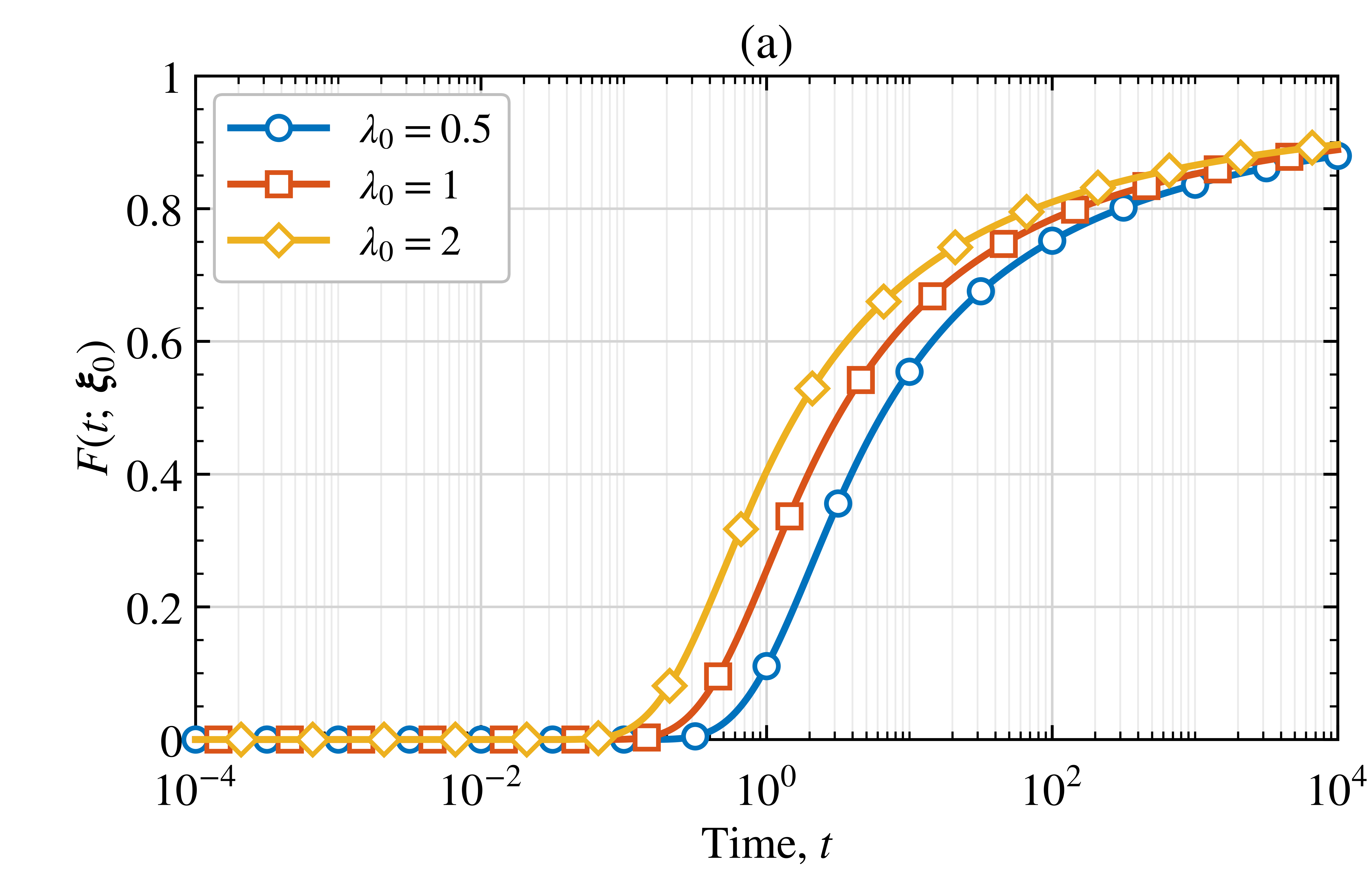}
    \quad
    \includegraphics[width=0.43\linewidth]
    {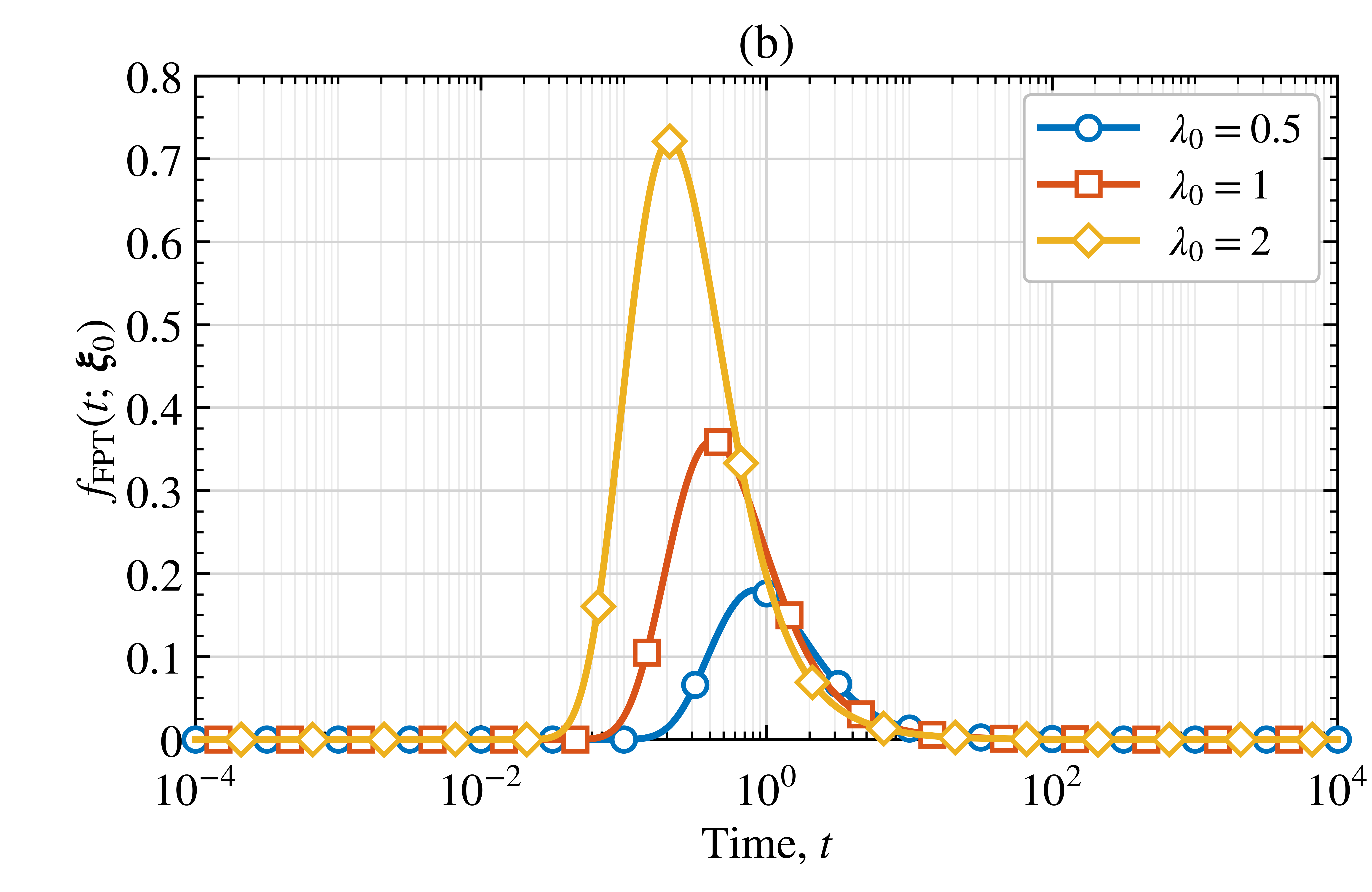}
    \caption{EXP sensitivity to $\lambda_0=0.5$, $1$, and $2$:
    (a) cumulative first-passage probability and
    (b) first-passage-time density.}
    \label{fig:exp_rate_sensitivity}
\end{figure}

For EXP, increasing $\lambda_0$ accelerates capture through
the exact time rescaling (\cref{fig:exp_rate_sensitivity}).

\begin{figure}[htbp]
    \centering
    \includegraphics[width=0.43\linewidth]
    {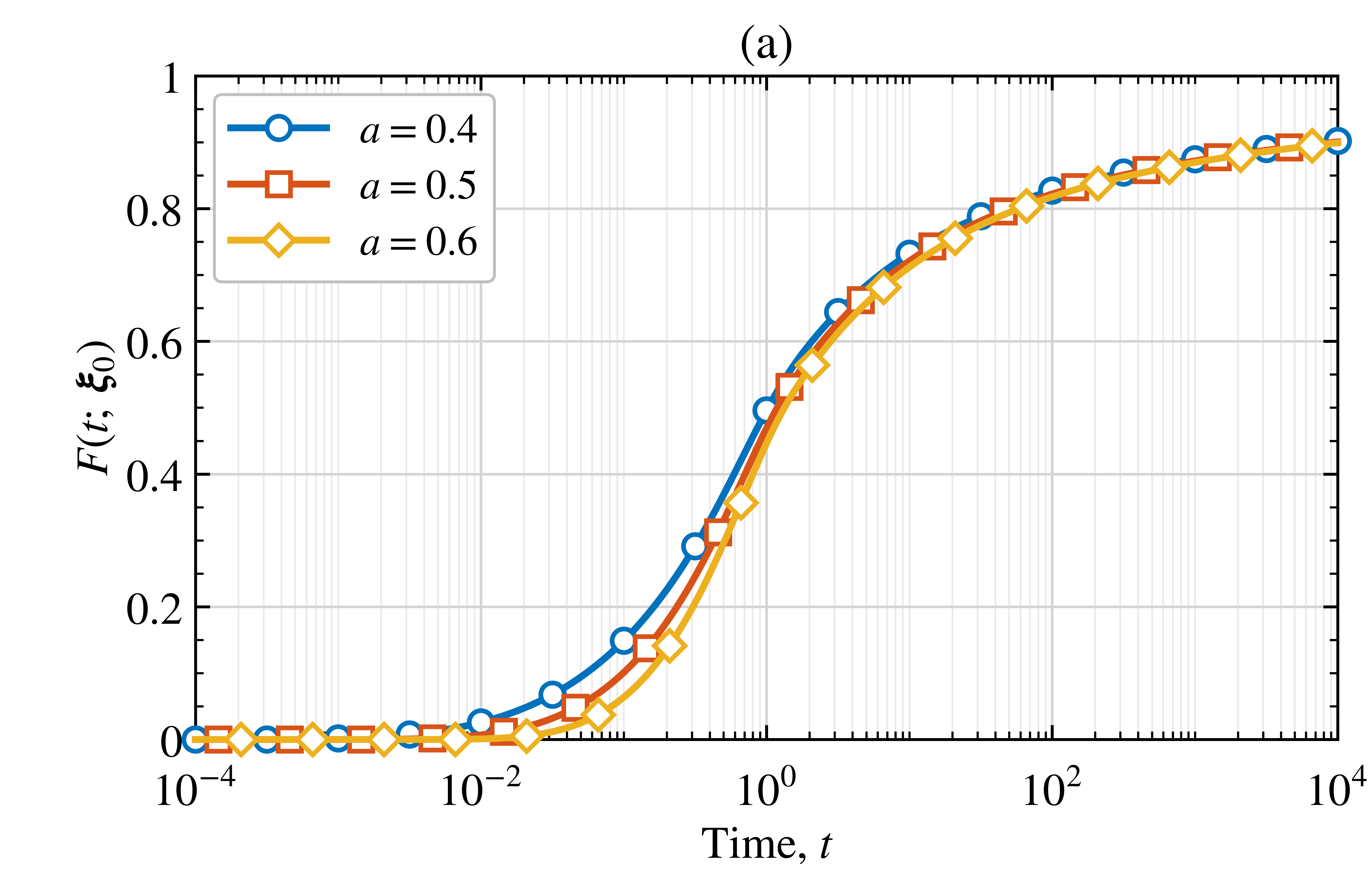}
    \quad
    \includegraphics[width=0.43\linewidth]
    {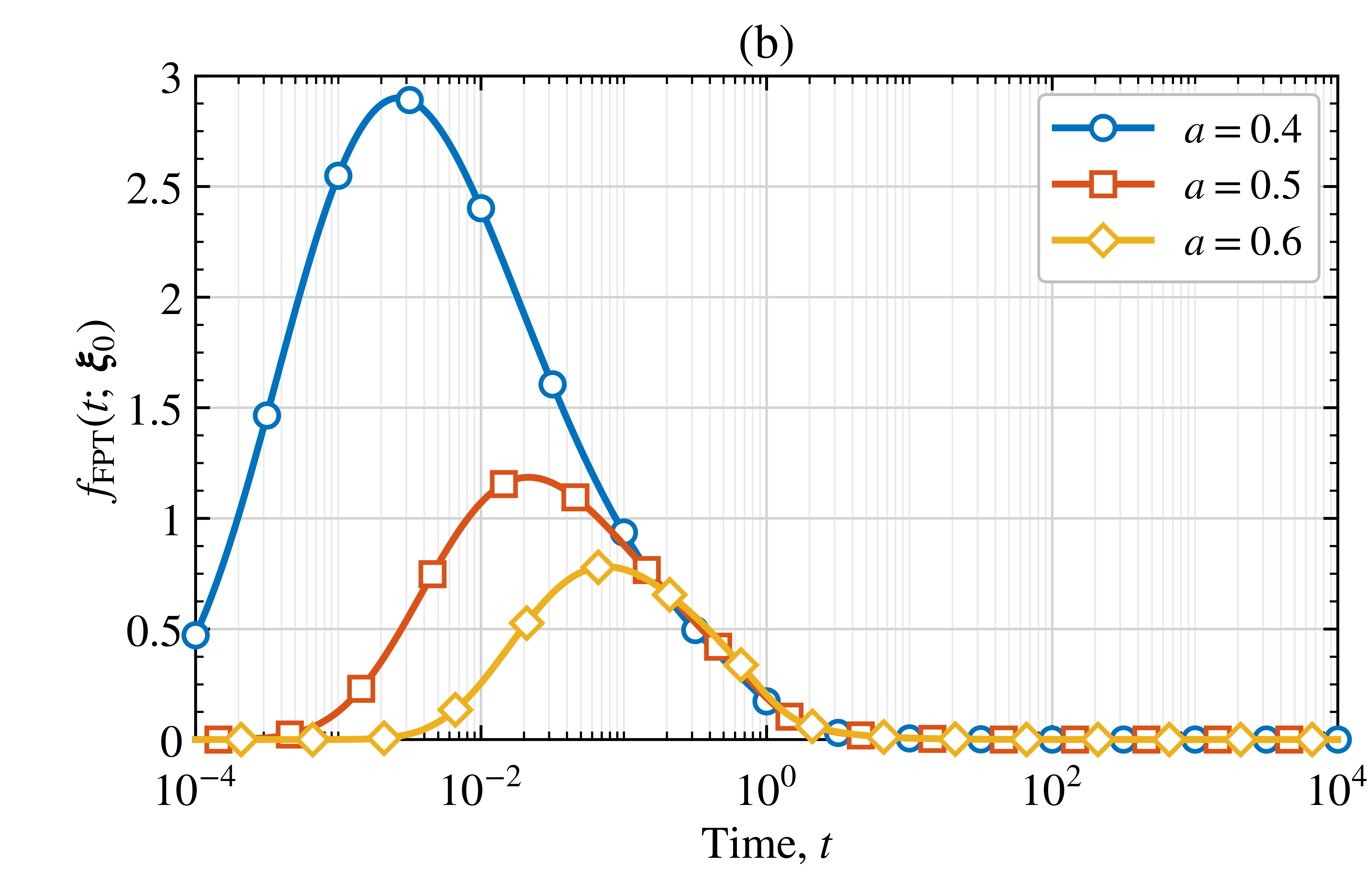}

    \includegraphics[width=0.43\linewidth]
    {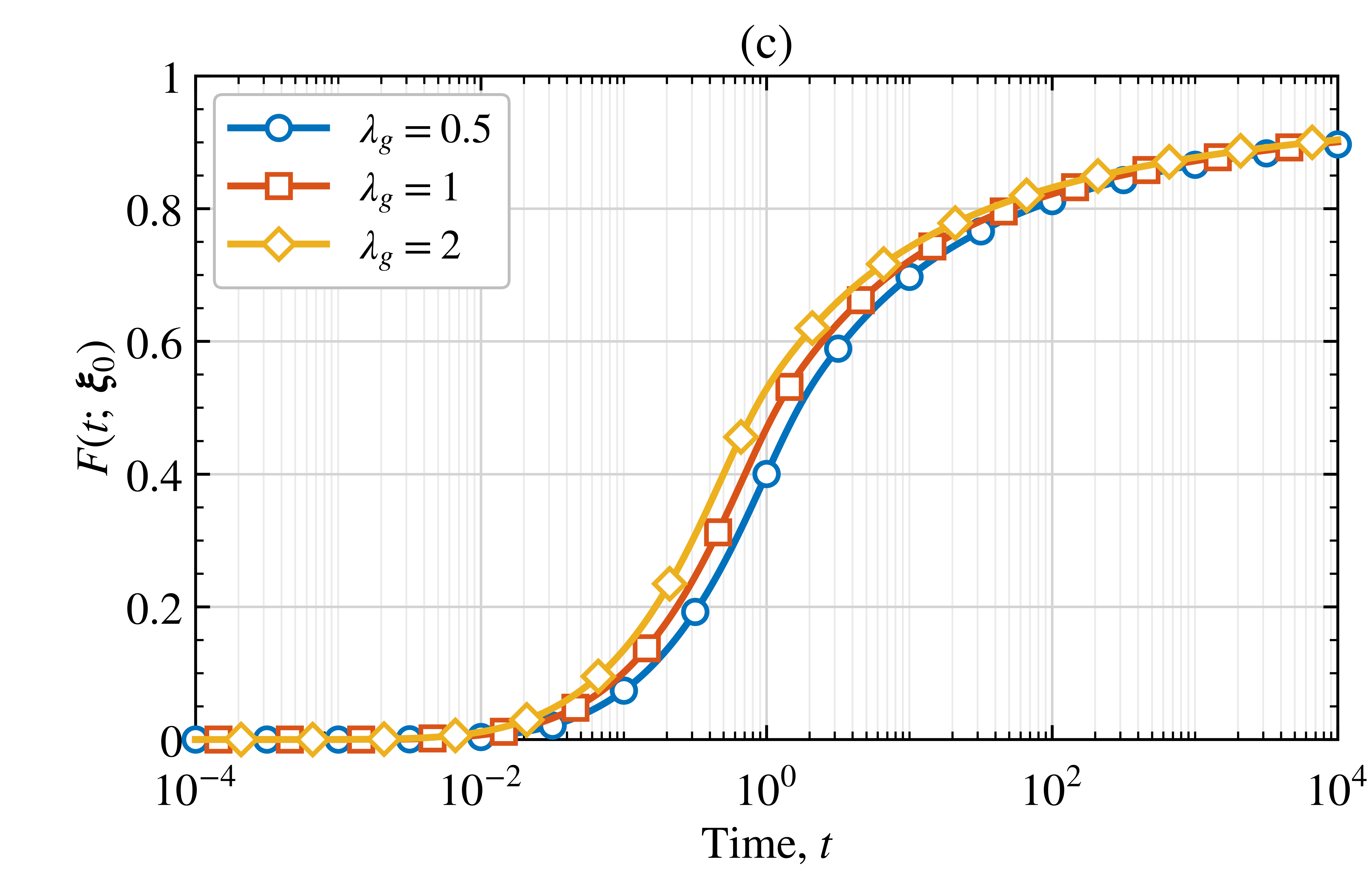}
    \quad
    \includegraphics[width=0.43\linewidth]
    {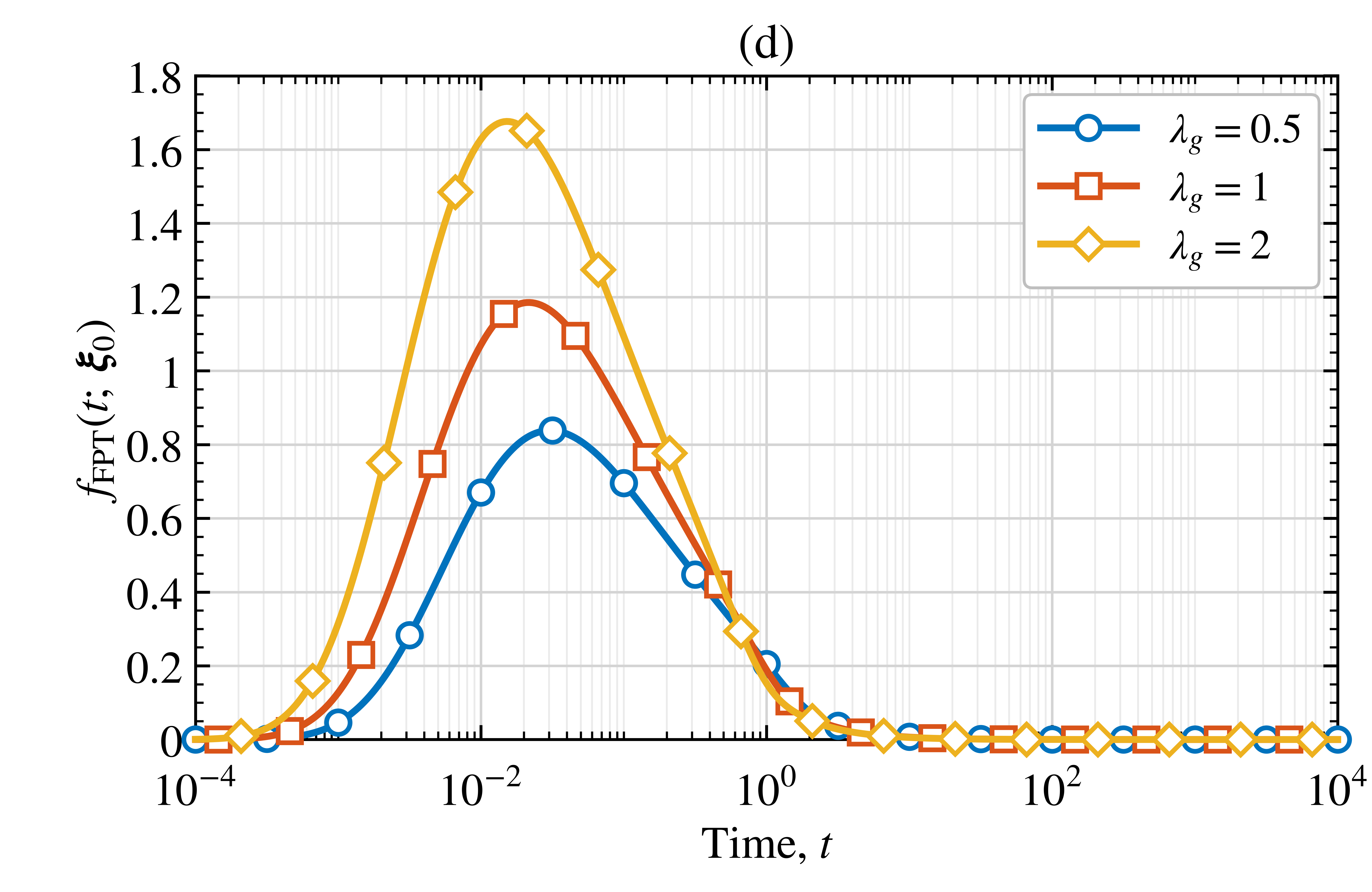}

    \caption{GG sensitivity to (a,b) $a=0.4$, $0.5$, and $0.6$
    with $\lambda_g=1$, and (c,d) $\lambda_g=0.5$, $1$, and $2$
    with $a=0.5$. In both cases, $q=2$.}
    \label{fig:gg_parameter_sensitivity}
\end{figure}

For GG, varying $\lambda_g$ rescales time by
$\lambda_g^{1/q}$, whereas varying $a$ also modifies
the shape of the first-passage distribution
(\cref{fig:gg_parameter_sensitivity}).

\begin{figure}[htbp]
    \centering
    \includegraphics[width=0.43\linewidth]
    {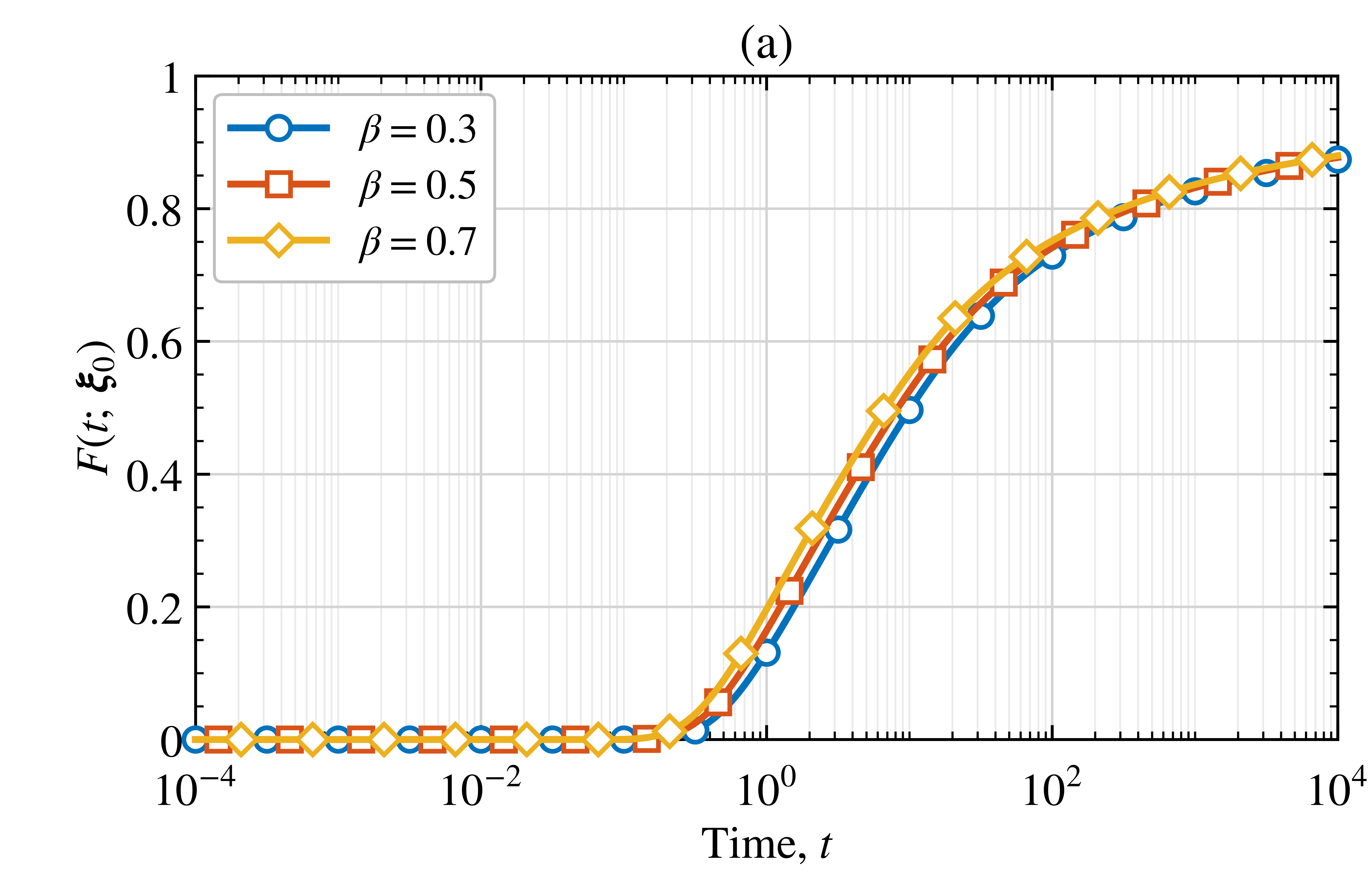}
    \quad
    \includegraphics[width=0.43\linewidth]
    {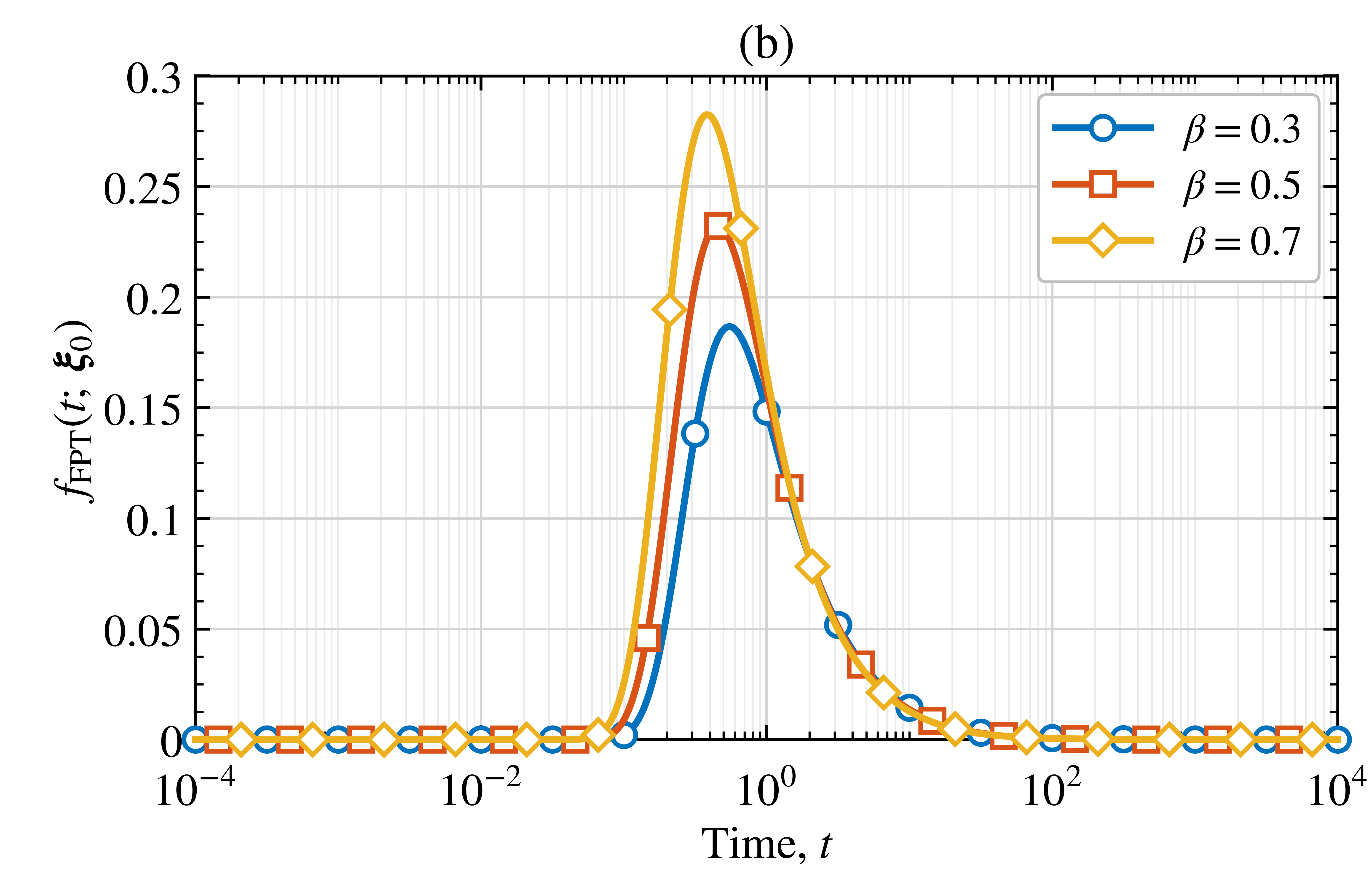}

    \includegraphics[width=0.43\linewidth]
    {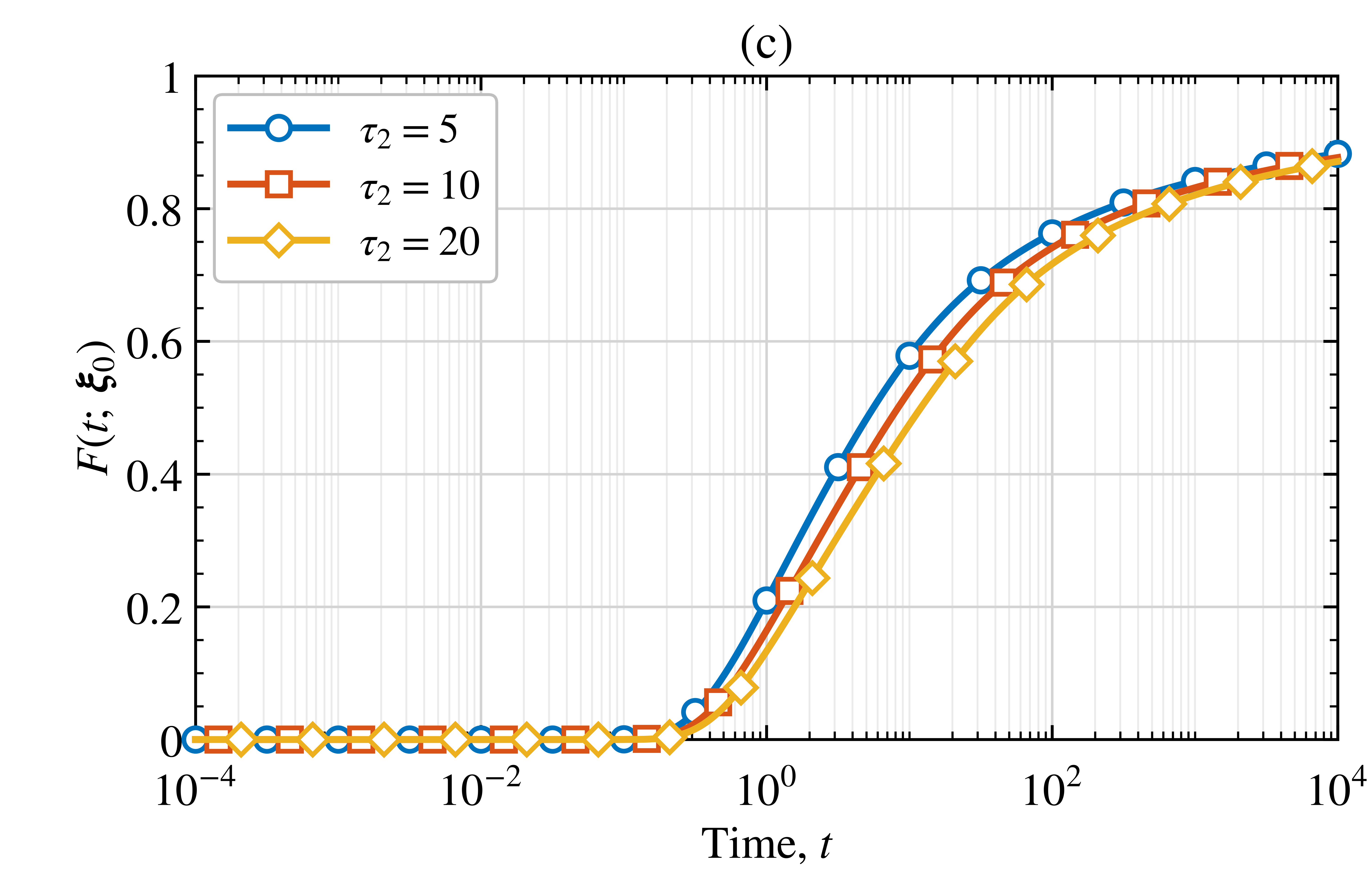}
    \quad
    \includegraphics[width=0.43\linewidth]
    {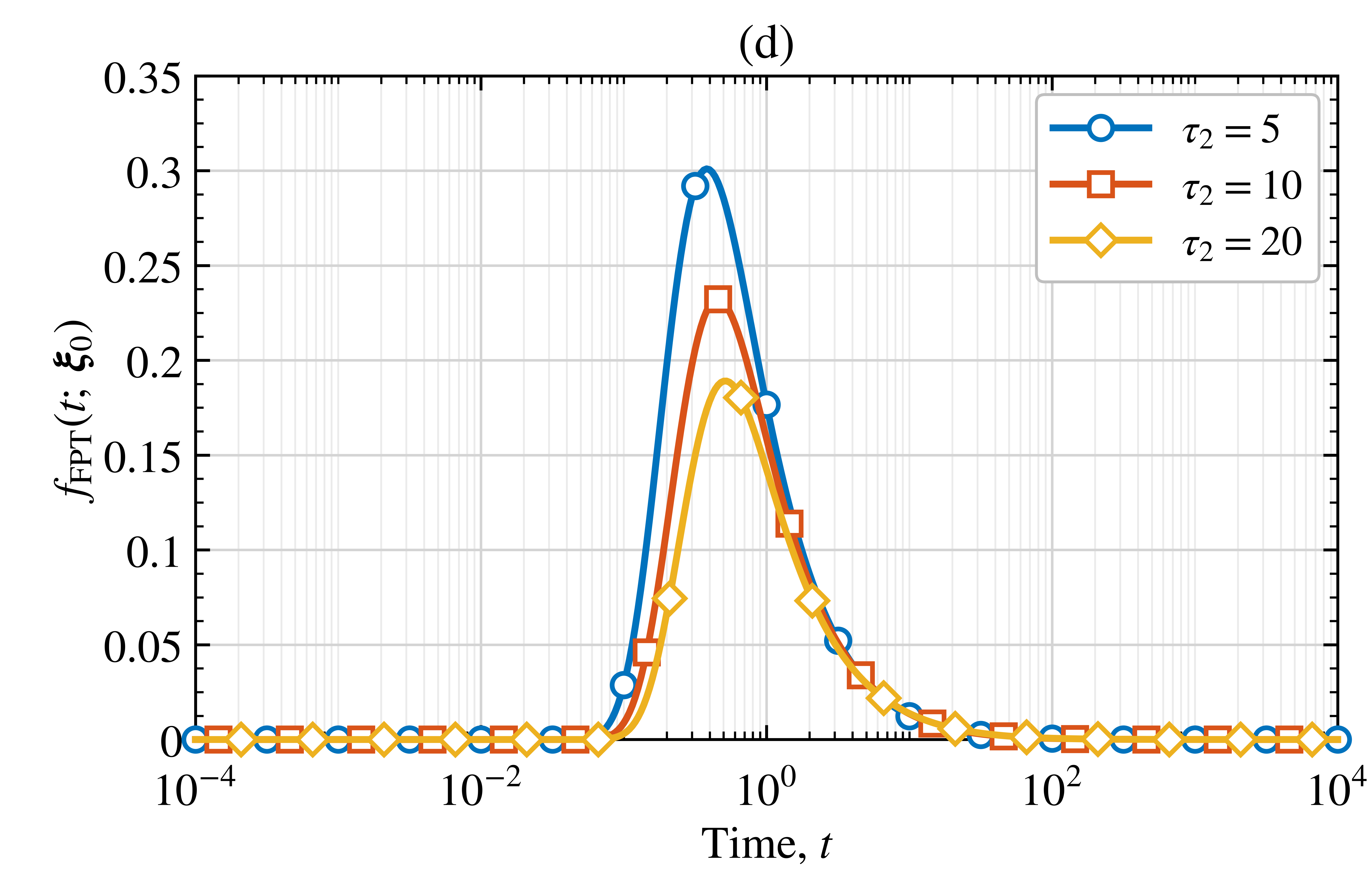}

    \caption{TPL sensitivity to (a,b) $\beta=0.3$, $0.5$, and $0.7$
    with $\tau_2=10$, and (c,d) $\tau_2=5$, $10$, and $20$
    with $\beta=0.5$. In both cases, $t_1=1$.}
    \label{fig:tpl_parameter_sensitivity}
\end{figure}

For TPL, decreasing $\beta$ or increasing $\tau_2$
enhances long waiting events and delays capture
(\cref{fig:tpl_parameter_sensitivity}).

\FloatBarrier
\paragraph{Small-radius limit}
\label{subsec:small_radius_results}
We compare the Fourier--Bessel solution for the five absorbing traps with the
leading-order asymptotic solution of \cref{sec:asymptotics}. The trap centers
and release point $\boldsymbol{\xi}_0=(3,0)$ remain fixed, while the radii are
scaled as $R_k=\varepsilon R_k^{(0)}$, with
$\varepsilon\in\{0.3,0.2,0.1,0.05,0.025\}$. The asymptotic solution assumes
well-separated traps and $|\alpha(s)|R_k\ll1$. In addition to EXP, GG, and
TPL, we include the Gamma distribution with $\kappa=2$ and $\lambda_0=1$.

The discrepancy in total cumulative capture is measured by
\begin{equation}
    E(\varepsilon)
    =
    \max_{t\in\mathcal{T}}
    \left|F_{\mathrm{FB}}(t)-F_{\mathrm{AS}}(t)\right|,
    \qquad \mathcal{T}=[0.1,100],
\end{equation}
where $F_{\mathrm{FB}}$ and $F_{\mathrm{AS}}$ are the Fourier--Bessel and
asymptotic cumulative first-passage probabilities, summed over the five traps.
The maximum is taken over sampled times, with additional samples near the
Gamma arrival times.

For Gamma, the analytical jumps at the propagation fronts
are subtracted in the Laplace domain and restored after
numerical inversion. Both one-sided limits at each jump
are included in the discrepancy calculation.

\begin{figure}[htbp]
    \centering
    \begin{minipage}[t]{0.50\linewidth}
        \centering
        (a)\\[2pt]
        \includegraphics[width=\linewidth]
            {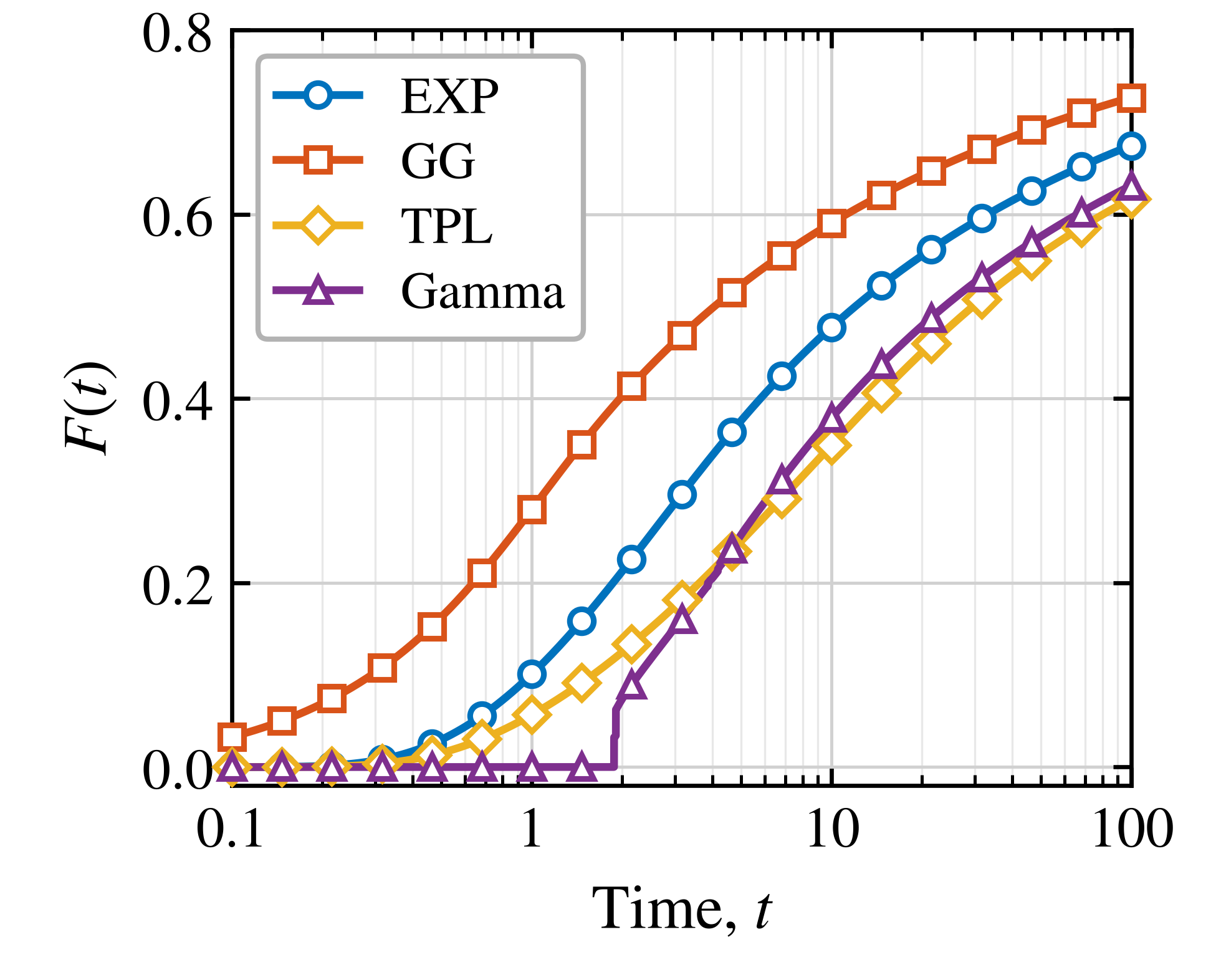}
    \end{minipage}
    \hfill
    \begin{minipage}[t]{0.49\linewidth}
        \centering
        (b)\\[2pt]
        \includegraphics[width=\linewidth]
            {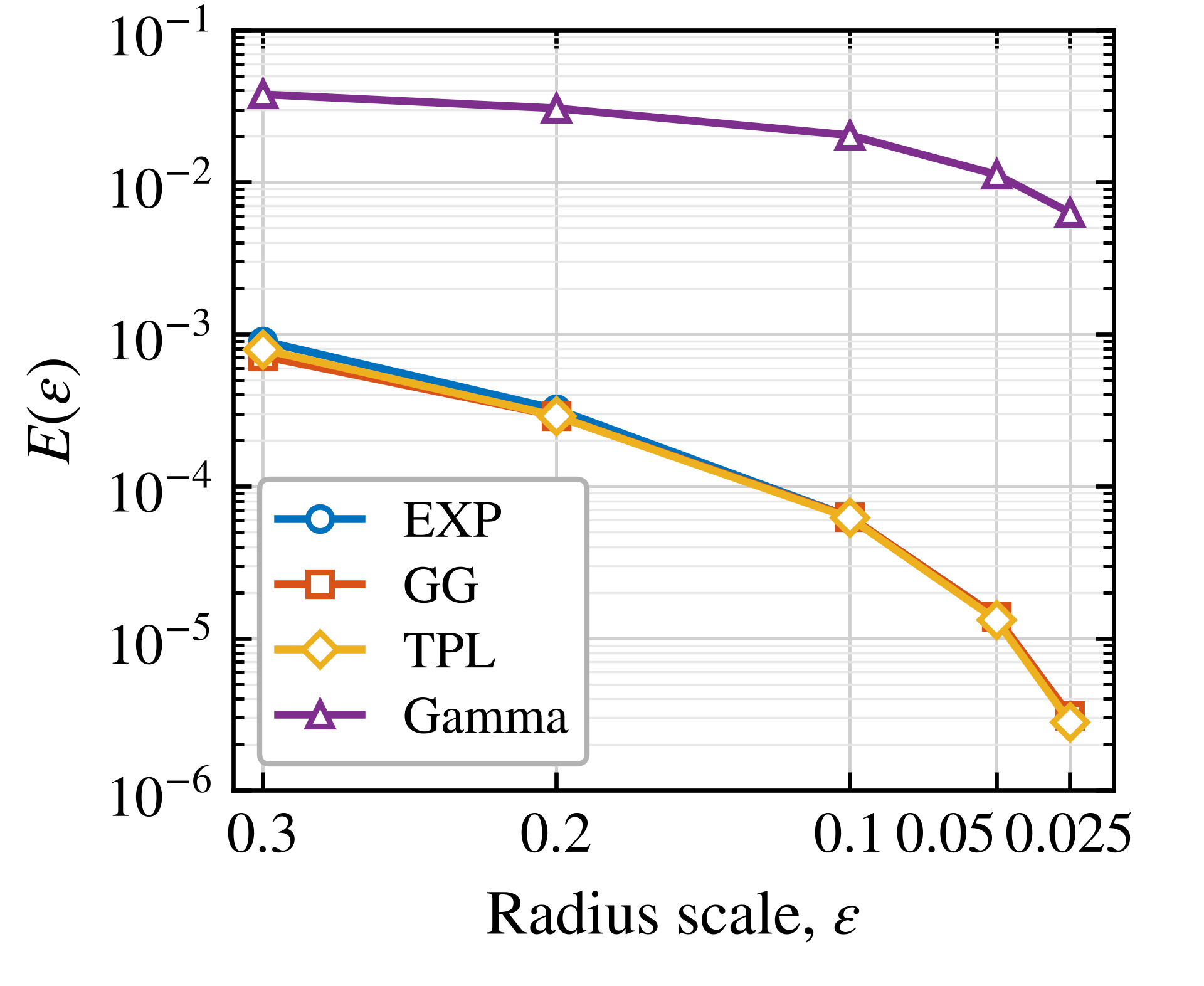}
    \end{minipage}
    \caption{Fourier--Bessel and small-radius asymptotic solutions for five
    absorbing traps. (a) Cumulative first-passage probability at
    $\varepsilon=0.2$: Fourier--Bessel (curves) and asymptotic (markers).
    (b) Maximum absolute discrepancy over $0.1\leq t\leq100$ as a function of
    the radius scale $\varepsilon$.}
    \label{fig:small_radius_comparison}
\end{figure}

At $\varepsilon=0.2$, the two solutions agree closely except for the Gamma
response near its propagation front
(\cref{fig:small_radius_comparison}(a)). The maximum discrepancies are
$3.22\times10^{-4}$, $2.91\times10^{-4}$, and $2.90\times10^{-4}$ for EXP, GG,
and TPL, respectively, and $3.06\times10^{-2}$ for Gamma. For EXP, GG, and TPL, the discrepancy decreases approximately as
$\varepsilon^{2.2}$ for $\varepsilon\leq0.1$
(\cref{fig:small_radius_comparison}(b)), consistent with the
$\mathcal{O}(\varepsilon^2/|\log\varepsilon|)$ error expected from
\cref{sec:asymptotics}. The larger Gamma
discrepancy, attained near $t=1.91$, arises at the finite-speed front, where
$\alpha(s)=O(|s|)$ at high frequencies and the small-radius condition fails.
It is also sensitive to the resolution of the numerical inversion.

\FloatBarrier
\subsection{Faraday-cage shielding}
\label{subsec:faraday_cage}
We investigate the interplay between geometric confinement and temporal
memory using the Faraday-cage configuration of Cherry et al.~\cite{cherry2025}.
In this configuration, an absorbing disk of unit radius centered at
the origin is surrounded by eight reflecting disks whose centers are
uniformly distributed on a circle of radius three,
\begin{equation}
    \mathbf{x}_k
    =3\left(\cos\frac{k\pi}{4},\sin\frac{k\pi}{4}\right),
    \qquad k=0,\ldots,7.
\end{equation}
A unit point mass is released at $\boldsymbol{\xi}_0=(5,0)$.

Following Cherry et al.~\cite{cherry2025}, we characterize the confinement by the
ratio $\rho$ of the open portion of the octagon connecting the centers
of the reflecting disks to its total perimeter. For equal reflector
radii $R$, the minimum separation $g$ between adjacent disks and the
confining ratio are given by
\begin{equation}
    g=6\sin(\pi/8)-2R,
    \qquad
    \rho=\frac{g}{6\sin(\pi/8)}.
    \label{eq:cage_gap}
\end{equation}
The four radii $R=0.75,1,1.1$, and $1.125$ correspond to
$\rho\simeq0.347,0.129,0.042$, and $0.020$, respectively.
The smallest gap considered is $g\simeq0.0461$.
The limiting configuration $\rho=1$ represents the bare absorbing
disk without surrounding reflectors.

For a given waiting-time law, a reduction in cumulative capture
relative to the bare target indicates geometric shielding.
Unlike the very long-time calculations in Cherry et al.~\cite{cherry2025},
the present investigation emphasizes the transient regime,
where the influence of temporal memory is most pronounced.

\paragraph{Numerical convergence}
We assess the convergence of the Fourier--Bessel solution
for the EXP kernel with increasing truncation order $N$,
using the local density in the gap between adjacent reflectors
and the cumulative capture $F(t)$. The gap density is evaluated
from \cref{eq:mixed_final_solution} at 41 equally spaced points
spanning the central $92\%$ of the gap.
The cumulative capture is compared in the time domain using
\begin{equation}
    E_F(N)=
    \max_{t\in\mathcal T}
    |F_N(t)-F_{N_{\mathrm{ref}}}(t)|,
    \qquad
    \mathcal T=\{10,20,40,80\}.
\end{equation}
Both comparisons use a reference solution with
$N_{\mathrm{ref}}=128$.

\begin{figure}[htbp]
    \centering
    \includegraphics[width=0.49\linewidth]
        {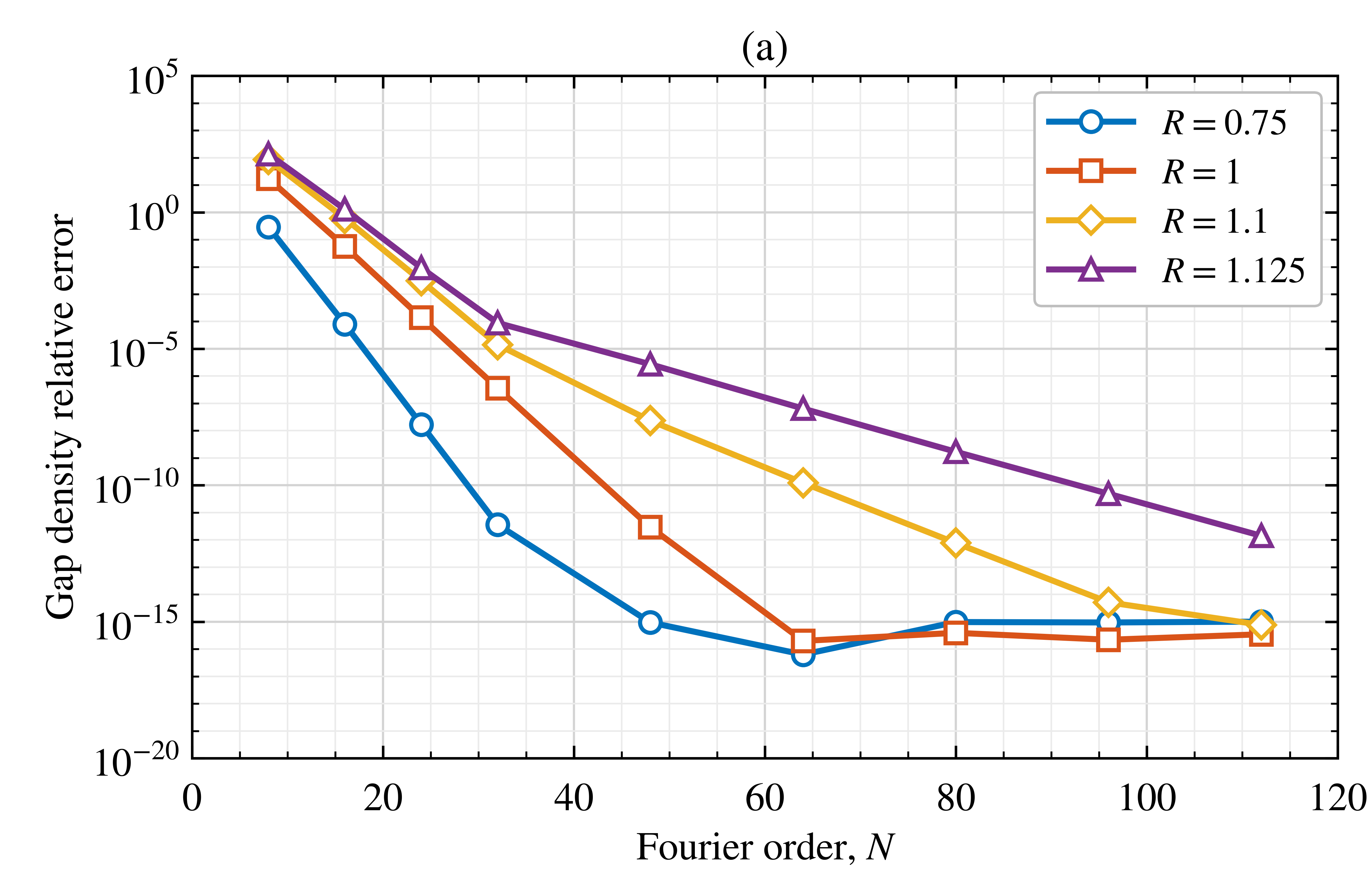}
    \hfill
    \includegraphics[width=0.49\linewidth]
        {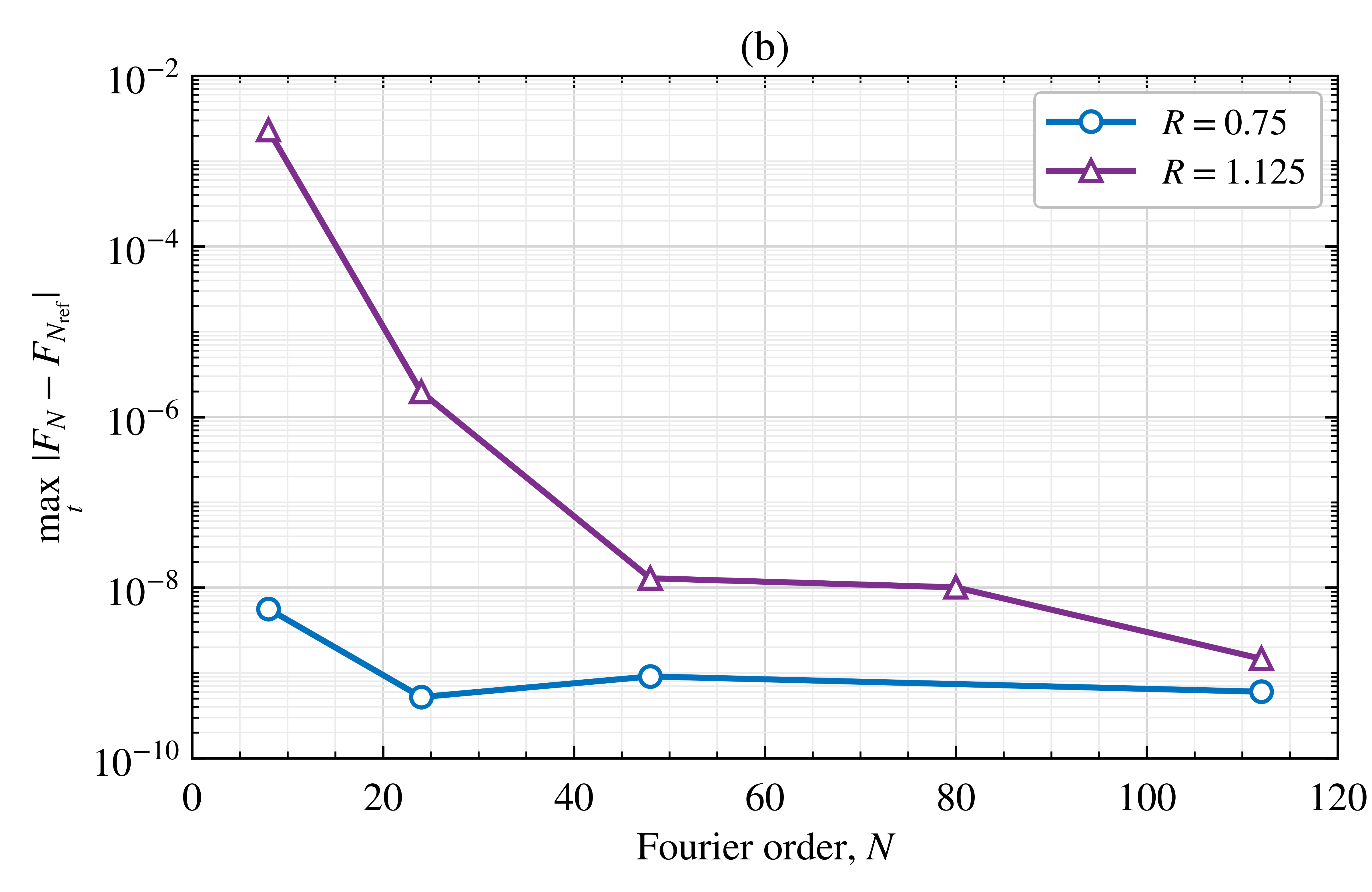}
    \caption{Fourier-order convergence for the EXP kernel:
    (a) relative discrepancy in the Laplace-domain gap density, and (b) maximum absolute discrepancy in cumulative
    capture, $E_F(N)$.}
    \label{fig:cage_convergence}
\end{figure}

As the gap narrows, convergence of the local density slows
due to stronger interactions between neighboring reflectors
(\cref{fig:cage_convergence}(a)).
At the selected production orders, the relative gap-density
discrepancy is below approximately $2\times10^{-10}$.
Cumulative capture requires fewer modes: even for the tightest
cage ($R=1.125$), the discrepancy is approximately $10^{-8}$
at $N=48$. For $R=0.75$, it reaches a plateau near $10^{-9}$,
comparable to the inversion discrepancy
(\cref{fig:cage_convergence}(b)).

For the EXP, GG, and TPL capture calculations and the density
fields, we use $N=32,48,64$, and $96$ for
$R=0.75,1,1.1$, and $1.125$, respectively.
The Gamma capture calculations use $N=24,32,48$, and $64$.

\paragraph{Geometric shielding in the Fickian limit}
We first consider the EXP kernel with $\lambda_0=1$,
corresponding to classical diffusion.

\begin{figure}[H]
    \centering
    \includegraphics[width=\linewidth,height=0.82\textheight,keepaspectratio]
        {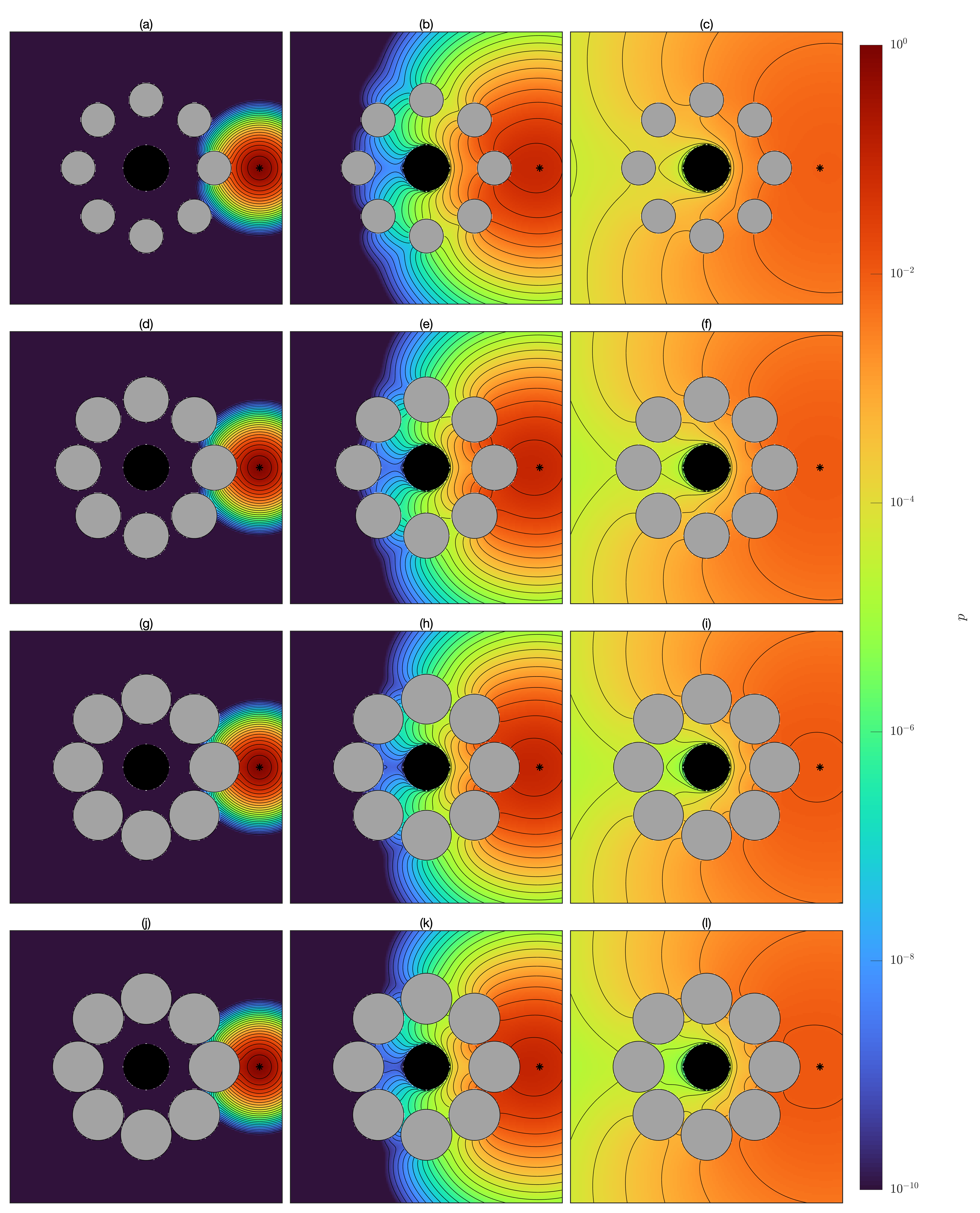}
    \caption{Probability density for the EXP kernel at
    $t=0.1,1,10$ (columns) and
    $\rho=0.347,0.129,0.042,0.020$ (rows).
    All panels share a logarithmic color scale from $10^{-10}$ to $1$.
    Black and gray disks denote absorbing and reflecting boundaries,
    respectively; the star marks the release point.}
    \label{fig:cage_exp_density}
\end{figure}

\begin{figure}[htbp]
    \centering
    \includegraphics[width=\linewidth]
        {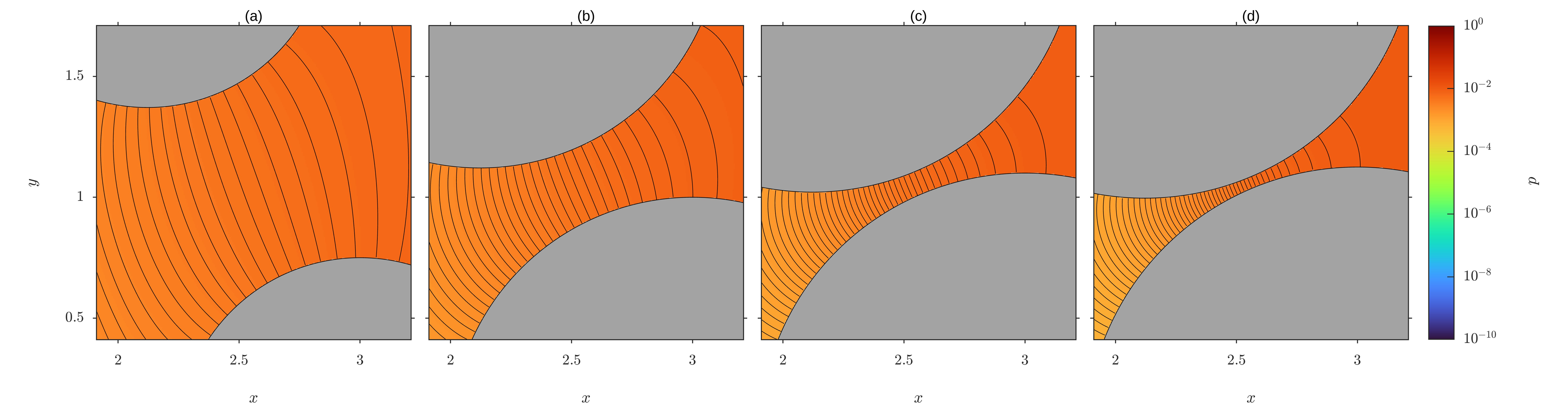}
    \caption{Magnified density fields in the source-facing gap for the EXP
    kernel at $t=10$: (a) $\rho=0.347$, (b) $\rho=0.129$, (c) $\rho=0.042$,
    and (d) $\rho=0.020$. Gray regions are the reflecting disks. All panels
    share a logarithmic color scale from $10^{-10}$ to $1$ and 55
    logarithmically spaced contour levels.}
    \label{fig:cage_gap_geometry}
\end{figure}

\cref{fig:cage_exp_density} shows the density fields at
$t=0.1$, $1$, and $10$ for the four confining ratios.
Narrower gaps restrict
access to the central absorber and delay capture.
\Cref{fig:cage_gap_geometry} magnifies the source-facing gap at $t=10$; the
corresponding full fields are shown in the third column of
\cref{fig:cage_exp_density}. As the gap narrows, the contours crowd together,
so the density changes more rapidly along the passage.

\begin{figure}[htbp]
    \centering
    \includegraphics[width=0.58\linewidth]
        {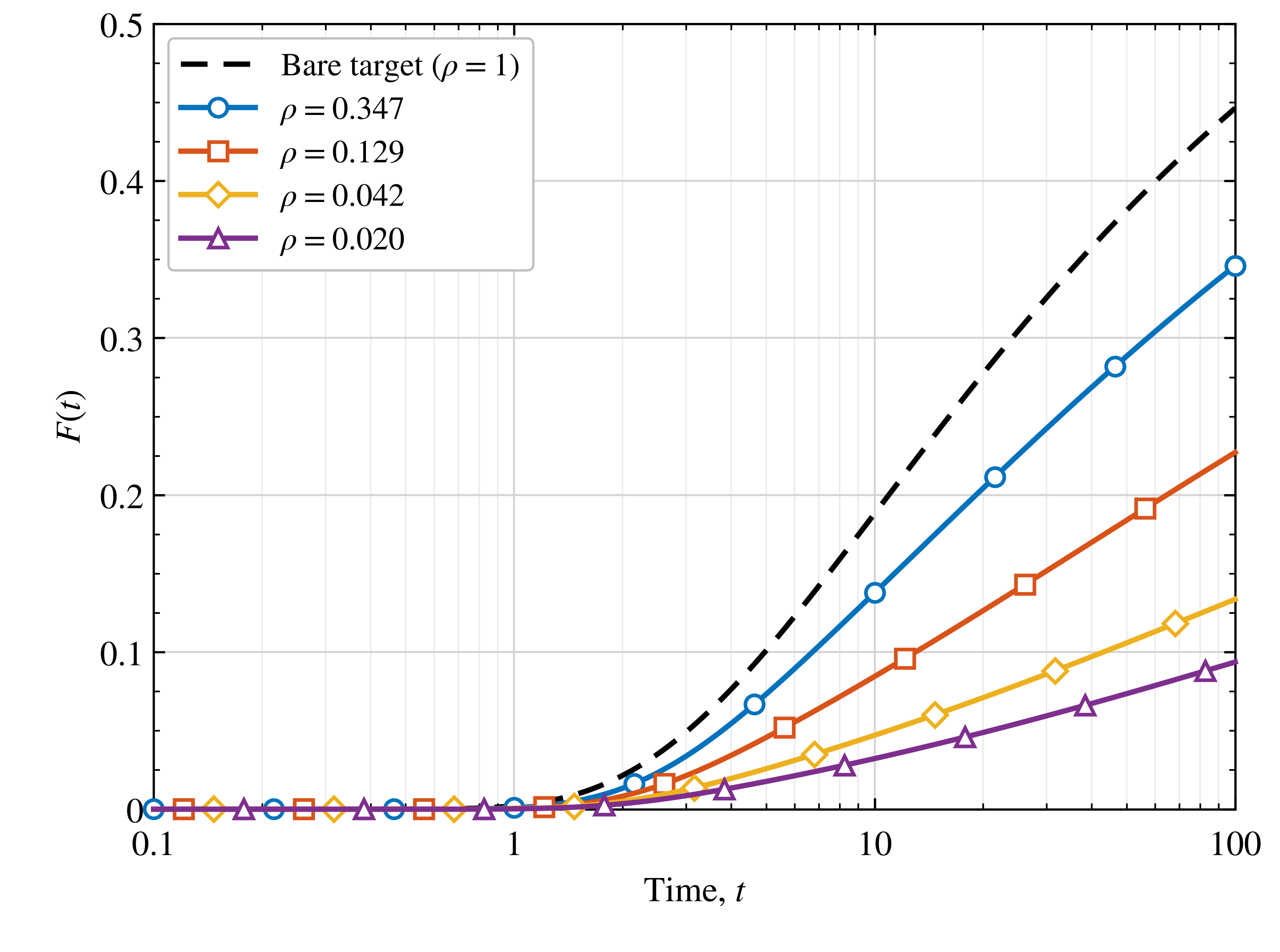}
    \caption{Cumulative capture for the EXP kernel ($\lambda_0=1$)
    at $\rho=0.347,0.129,0.042$, and $0.020$.
    The dashed black curve represents the bare target ($\rho=1$).}
    \label{fig:cage_radius}
\end{figure}

\Cref{fig:cage_radius} shows that cumulative capture decreases
with decreasing $\rho$, consistent with the results of
Cherry et al.~\cite{cherry2025}.
 In two dimensions the target eventually captures every particle, so shielding here means a delay of capture.

\paragraph{Effect of temporal memory at fixed geometry}
We next hold the geometry fixed at $R=1.125$ ($\rho\simeq0.020$)
and compare the EXP, GG, TPL, and Gamma waiting-time laws.

\begin{figure}[htbp]
    \centering
    \includegraphics[width=\linewidth,height=0.82\textheight,keepaspectratio]
        {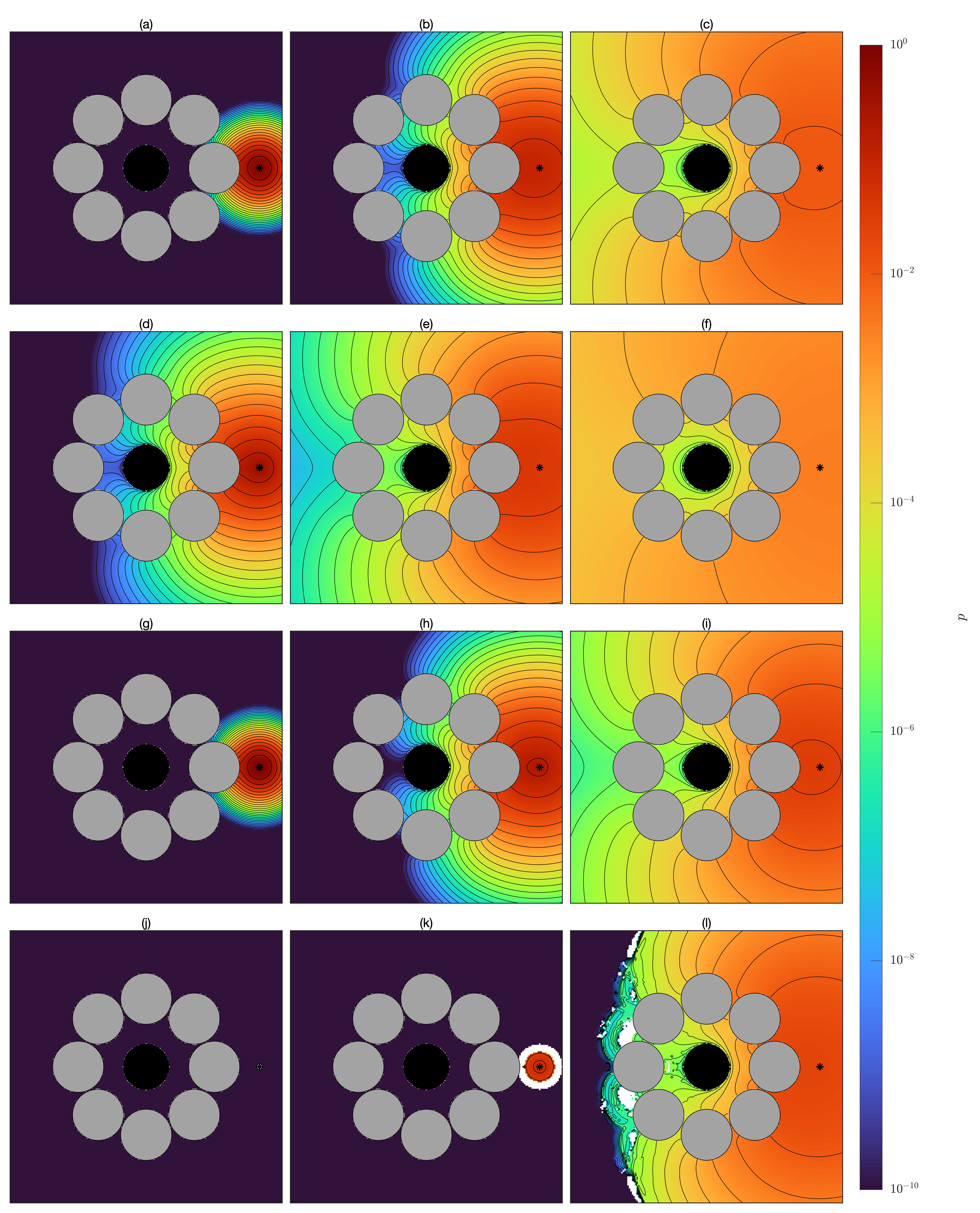}
    \caption{Spatial probability density for the fixed Faraday-cage
    geometry $R=1.125$ ($\rho\simeq0.020$).
    From top to bottom, the rows correspond to EXP, GG, TPL, and
    standard Gamma ($\kappa=2$, $\lambda_0=1$).
    From left to right, the columns correspond to $t=0.1$, $1$, and
    $10$. All panels share the same logarithmic density scale
    ($10^{-10}$ to $1$) and contour convention as
    \cref{fig:cage_exp_density}.
    White exterior pixels denote nonfinite or significantly negative
    numerical values ($p<-10^{-9}$), which cannot be displayed
    on a logarithmic scale; they do not represent zero density.}
    \label{fig:cage_memory_density}
\end{figure}

\Cref{fig:cage_memory_density} compares the density fields
for these four kernels at the same three evaluation times,
$t=0.1$, $1$, and $10$. Because the geometry and release position
are identical, the differences between the fields arise from the
waiting-time statistics. The spatial comparison distinguishes
differences in the rate of spreading from differences in the
distribution of probability around and within the cage. At $t=1$ the EXP, GG, and TPL densities have entered the cage, whereas the Gamma density is still confined to the disk $|\mathbf x-\boldsymbol\xi_0|\le t$ and has not reached the gaps.

\begin{figure}[htbp]
    \centering
    \includegraphics[width=0.58\linewidth]
        {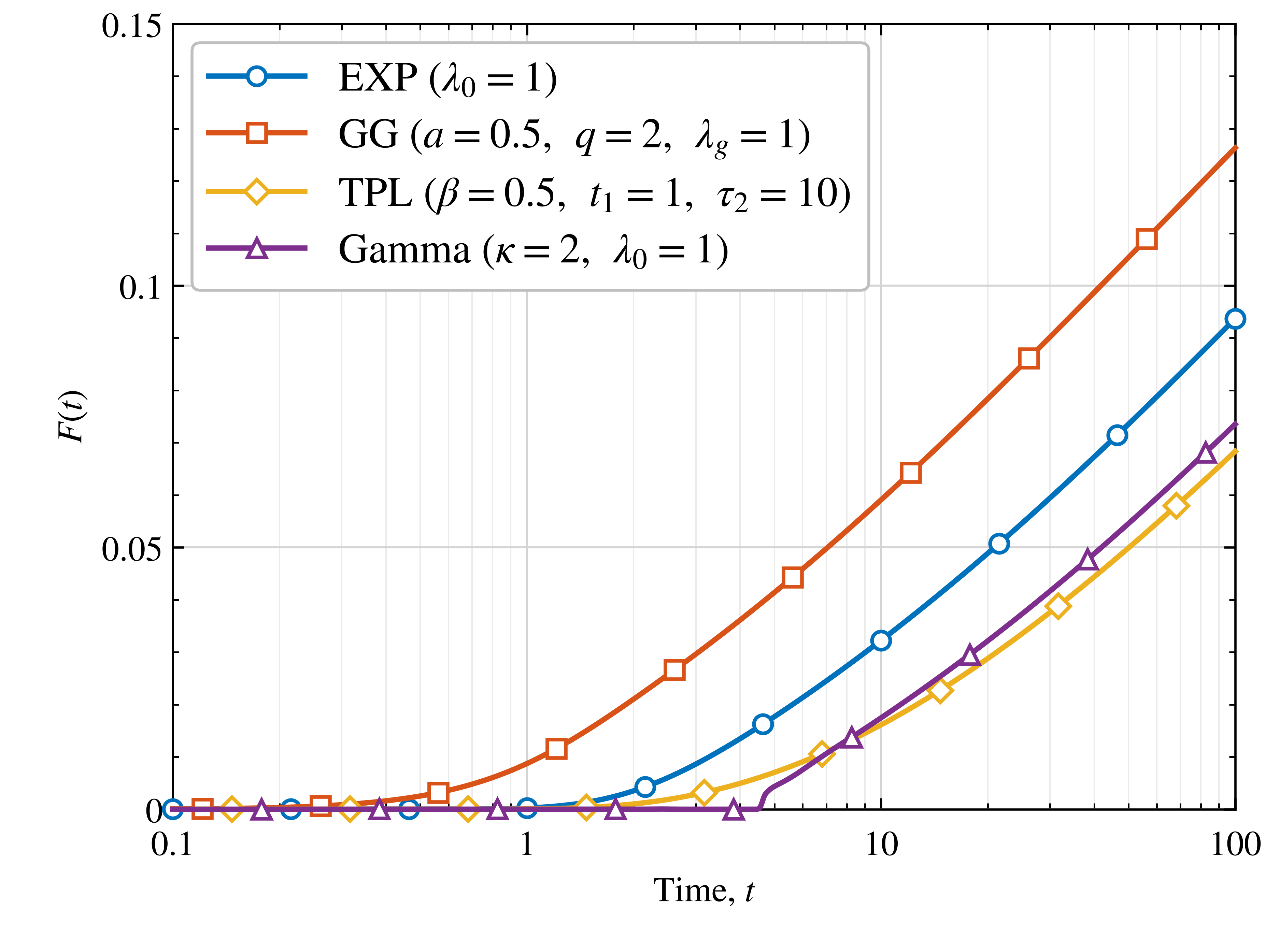}
    \caption{Effect of the waiting-time distribution on cumulative
    capture at fixed confinement, $R=1.125$ ($\rho\simeq0.020$).
    The curves correspond to EXP, GG, TPL, and standard Gamma kernels;
    the waiting-time parameters are given in the legend.}
    \label{fig:cage_memory}
\end{figure}

For the selected parameters, GG produces the earliest and greatest
capture among the four kernels (\cref{fig:cage_memory}). At $t=20$, the cumulative capture probabilities
for EXP, GG, TPL, and Gamma are approximately $0.0489$, $0.0784$,
$0.0288$, and $0.0321$, respectively.

A distinct early-time response is obtained for the Gamma law with
$\kappa=2$. For the chosen rate and diffusivity, the transformed
memory kernel is $\widehat{M}(s)=1/(s+2)$, and the governing equation
reduces to a damped wave equation,
\begin{equation}
    \frac{\partial^2 p}{\partial t^2}
    +2\frac{\partial p}{\partial t}
    =\Delta p,\qquad p(\boldsymbol{x},0)=\delta(\boldsymbol{x}-\boldsymbol{\xi}_0), \qquad \frac{\partial p}{\partial t}(\boldsymbol{x},0)=0.
\end{equation}
Unlike classical diffusion, the two-dimensional telegraph
equation does not necessarily preserve positivity
\cite{porra1997}. The negative values observed near the
propagation front in \cref{fig:cage_memory_density} may therefore reflect both
the continuum approximation and numerical inversion errors.
Consequently, the Gamma results should be interpreted
with caution as first-passage statistics.
The propagation speed is unity. Consequently, the bare target cannot be reached before $t=4$, and the presence of the source-facing reflector further increases the minimum admissible travel distance.

With all mean waiting times set to one, the capture probabilities at $t=20$ become $0.0489$, $0.0489$, $0.0490$, and $0.0488$. As for the five traps, the kernels differ at this time only through their means.

\begin{figure}[htbp]
    \centering
    \includegraphics[width=\linewidth]
        {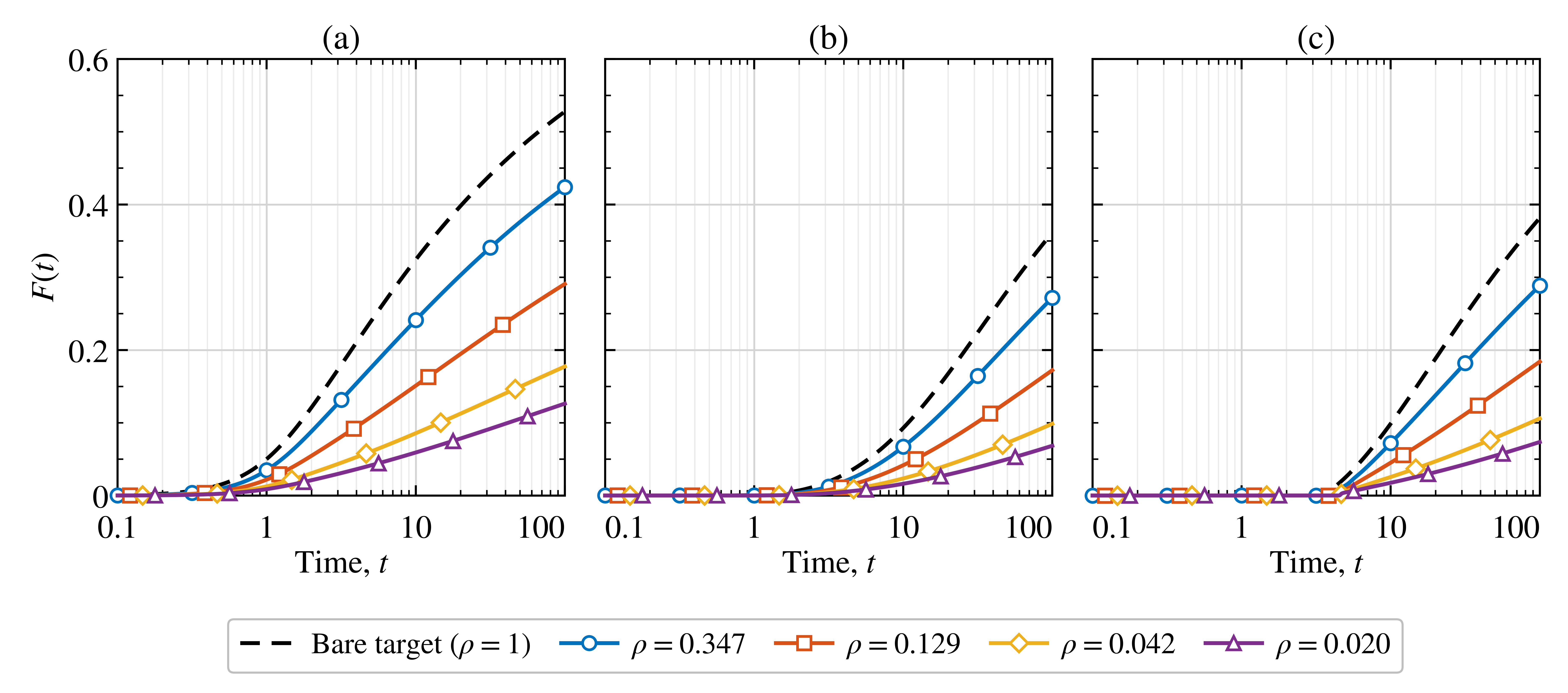}
    \caption{Effect of geometric confinement on cumulative capture
    for (a) GG ($a=0.5$, $q=2$, $\lambda_g=1$),
    (b) TPL ($\beta=0.5$, $t_1=1$, $\tau_2=10$), and
    (c) standard Gamma ($\kappa=2$, $\lambda_0=1$).
    Each panel compares the four confining ratios
    $\rho=0.347,0.129,0.042$, and $0.020$ with the corresponding bare
    target ($\rho=1$, dashed black curve).
    The EXP comparison is shown separately in
    \cref{fig:cage_radius}.}
    \label{fig:cage_memory_gap}
\end{figure}

\FloatBarrier
\paragraph{Combined effect of geometric confinement and memory}
 \Cref{fig:cage_memory_gap} extends the classical
comparison in \cref{fig:cage_radius} to the GG, TPL, and Gamma
kernels.

For all four waiting-time distributions, decreasing $\rho$
substantially reduces cumulative capture over the transient interval
considered.

A smaller cumulative capture for a
particular memory law alone does not establish stronger geometric
shielding; the appropriate comparison is with the bare target for
that same law. The Fourier--Bessel framework provides a unified
description of these effects even in the presence of narrow passages
between neighboring boundaries.

\par
\begin{figure}[htbp]
    \centering
    \includegraphics[width=0.88\linewidth]
        {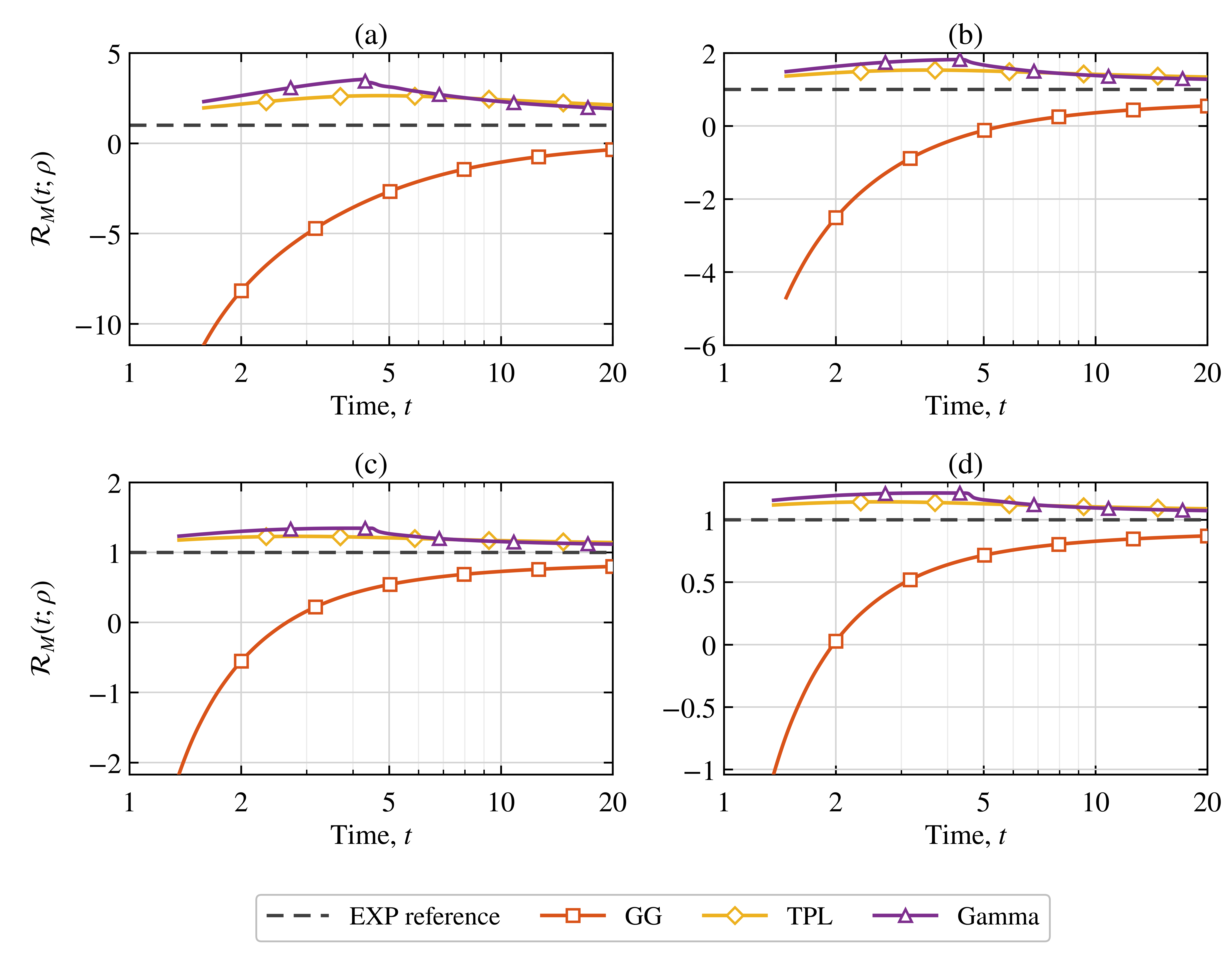}
    \caption{Relative net shielding $\mathcal{R}_M$ for (a) $\rho=0.347$, (b) $\rho=0.129$, (c) $\rho=0.042$, and (d) $\rho=0.020$. The dashed line marks the EXP reference, $\mathcal{R}_M=1$. The vertical scales differ across panels.}
    \label{fig:cage_relative_shielding}
\end{figure}

To quantify the combined effect of memory and geometric confinement
relative to classical diffusion, we introduce
\begin{equation}
    \mathcal{R}_{M}(t;\rho)
    =
    \frac{F_{0,\mathrm{EXP}}(t)-F_{\mathrm{cage},M}(t;\rho)}
         {F_{0,\mathrm{EXP}}(t)-F_{\mathrm{cage},\mathrm{EXP}}(t;\rho)}.
    \label{eq:faraday_relative_shielding}
\end{equation}
Here, $F_{0,\mathrm{EXP}}$ is the cumulative capture by the bare target without temporal memory. Values above one mean that the cage captures less with memory than without it, and negative values mean that it captures more than the bare EXP target. \Cref{fig:cage_relative_shielding} shows $\mathcal R_M$ where the denominator is at least $5\times10^{-3}$. It exceeds one for TPL and Gamma and is below one for GG at every confinement, and all three move toward one at later times. These ratios quantify the combined behavior, not the geometric shielding alone.

\FloatBarrier
\subsection{Transport in mixed-boundary circle lattices}
\label{subsec:lattice_arrays}

\begin{figure}[htbp]
    \centering
    \includegraphics[width=0.85\linewidth]{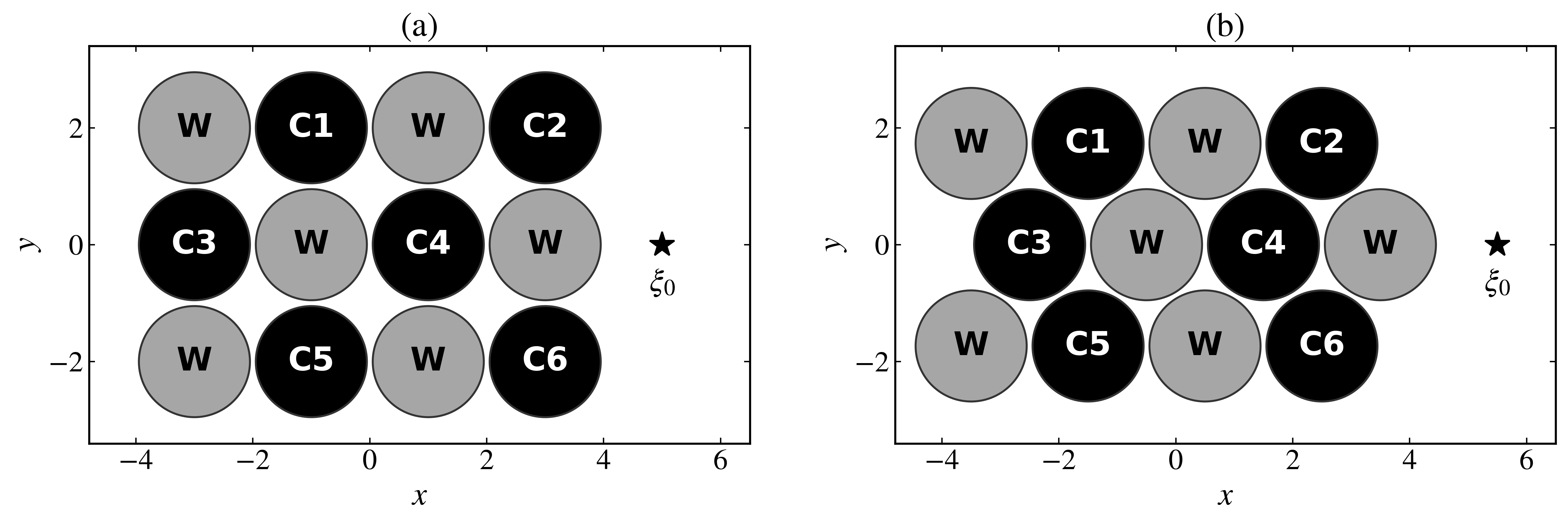}
    \caption{Mixed-boundary lattices at $R=0.95$: (a) square
    checkerboard and (b) staggered lane lattice. Black disks
    denote absorbing collectors $C_1,\ldots,C_6$, gray disks labeled W denote
    reflecting obstacles, and the black star denotes the release point.}
    \label{fig:lattice_geometry}
\end{figure}

We extend the Faraday-cage problem to two finite arrays of
interacting circular obstacles: a square checkerboard and a
staggered (offset) lane lattice (\cref{fig:lattice_geometry}).
Each configuration contains six perfectly absorbing collectors
and six perfectly reflecting circles in an unbounded exterior
domain.

The circle centers in the checkerboard and staggered lattices,
respectively, are
\begin{align}
    \mathbf{x}_{ij}^{\mathrm{ch}}
        &= (2j-3,\,2(1-i)), \\
    \mathbf{x}_{ij}^{\mathrm{st}}
        &= (2j-3+\delta_i,\,\sqrt{3}(1-i)),
\end{align}
where $i=0,1,2$, $j=0,\ldots,3$, and
$(\delta_0,\delta_1,\delta_2)=(-0.5,0.5,-0.5)$.
Circles with $i+j$ odd are absorbing and the others are reflecting.
Both arrays have nearest-neighbor center spacing $d=2$.
The common radius $R=0.65$, $0.85$, or $0.95$ gives the minimum gap
\begin{equation}
    g=d-2R=0.70,\;0.30,\;0.10,
    \label{eq:lattice_gap}
\end{equation}
respectively. A unit point mass is released at
$\boldsymbol{\xi}_0=(5,0)$ for the checkerboard and $(5.5,0)$
for the staggered lattice, maintaining the same horizontal
clearance from the rightmost circle of the middle row for each
radius. We  focus on $0.1\leq t\leq20$.

\begin{figure}[htbp]
    \centering
    \includegraphics[width=0.82\linewidth]{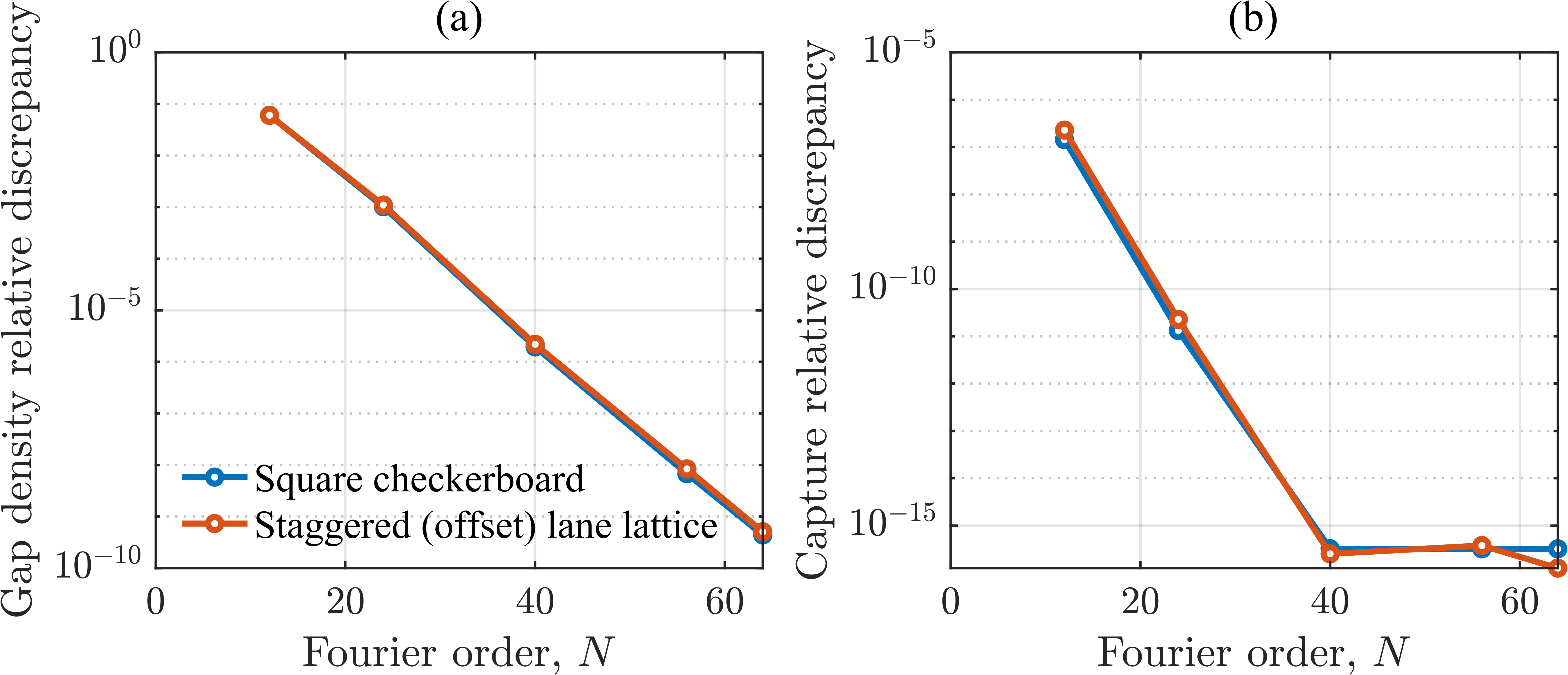}
    \caption{Fourier-order convergence for EXP at $R=0.95$:
    (a) gap density and (b) cumulative capture in the Laplace domain,
    with $N_{\mathrm{ref}}=80$.}
    \label{fig:lattice_convergence}
\end{figure}

\paragraph{Numerical convergence and narrow-gap resolution}
For EXP at $R=0.95$, the relative discrepancy is
evaluated at $s\in\{0.1,1,1+\mathrm{i},10\}$,
with $\widehat p$ sampled at 21 gap locations.
The density discrepancy falls below $10^{-9}$ at $N=64$,
while cumulative capture reaches near-machine precision
at $N=40$ (\cref{fig:lattice_convergence}).

We use $N=24,40,64$ for $R=0.65,0.85,0.95$, respectively,
with de Hoog parameters $M=20$ and $\mathrm{tol}=10^{-9}$.

\begin{figure}[htbp]
    \centering
    \includegraphics[width=0.92\linewidth]{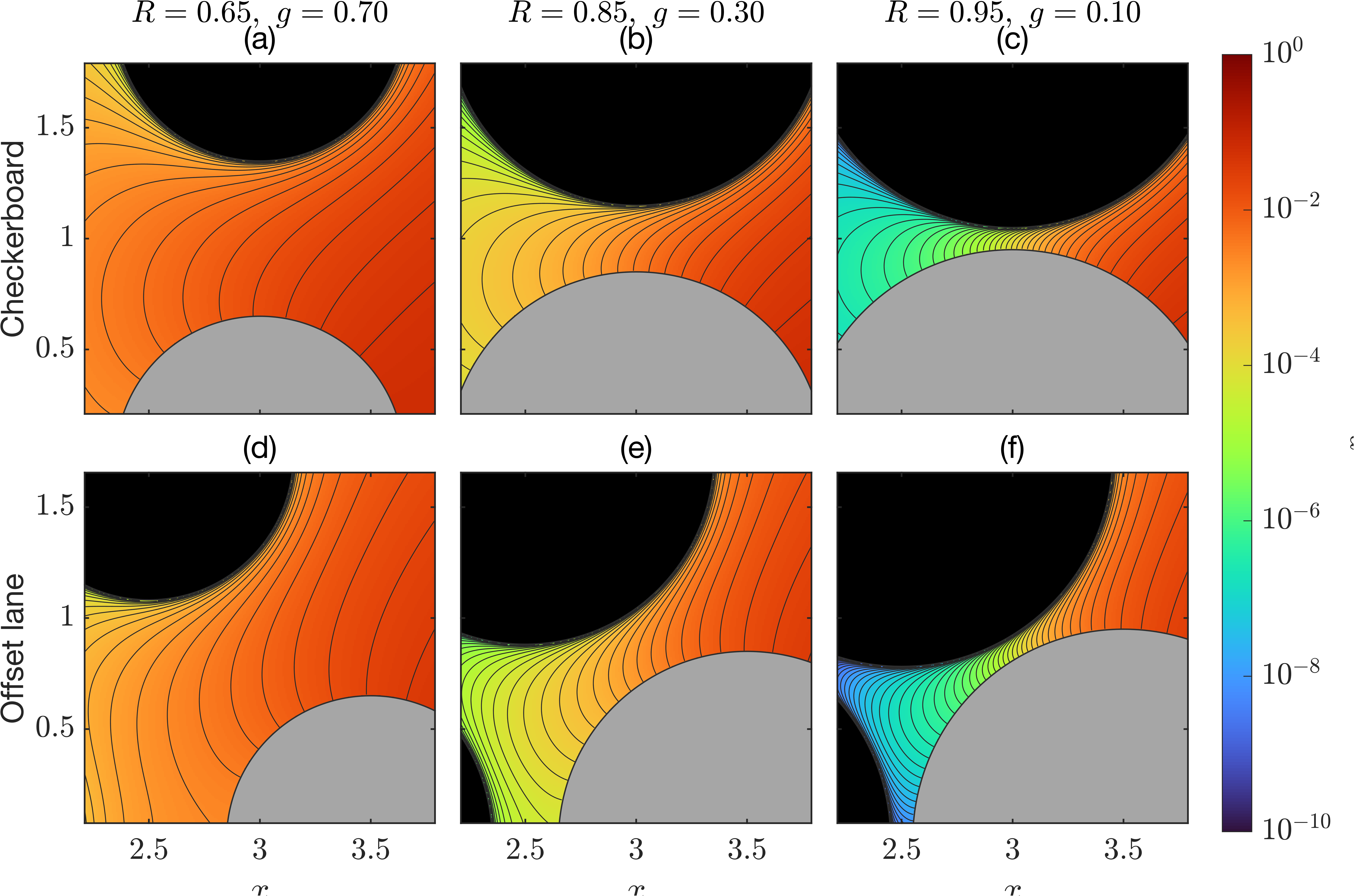}
    \caption{Magnified density fields for EXP at $t=1$.
    Top: checkerboard; bottom: staggered lattice.
    Columns correspond to $g=0.70$, $0.30$, and $0.10$.
    All panels use common contour levels and a logarithmic color scale.}
    \label{fig:lattice_necks}
\end{figure}

The magnified fields in \cref{fig:lattice_necks} reveal
increasingly crowded contours as $g$ decreases from $0.70$
to $0.10$, together with reduced density on the interior
side of the gap.

\begin{figure}[htbp]
    \centering
    \begin{minipage}[t]{0.49\linewidth}
        \centering
        \includegraphics[width=\linewidth]
            {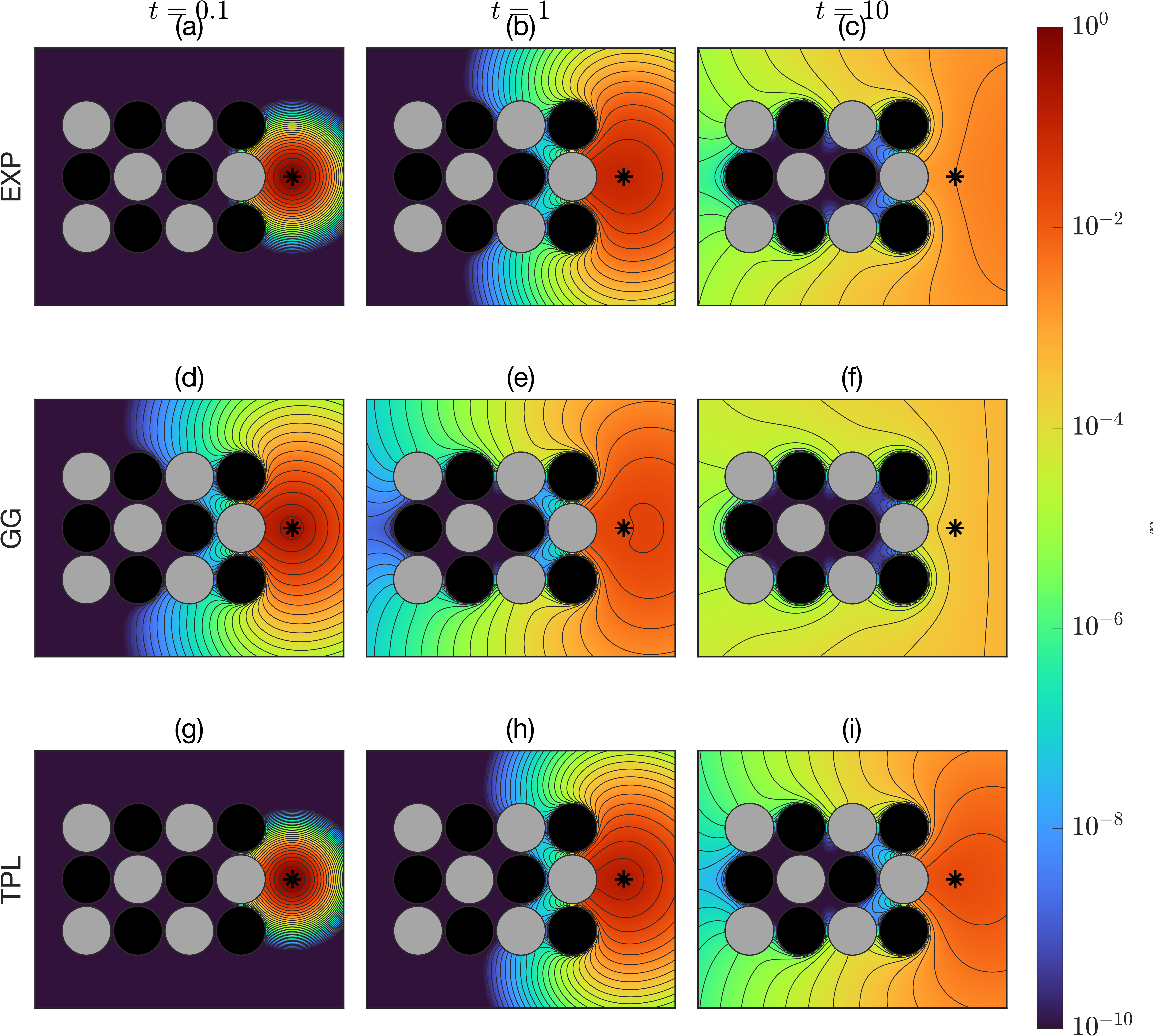}
    \end{minipage}
    \hfill
    \begin{minipage}[t]{0.49\linewidth}
        \centering
        \includegraphics[width=\linewidth]
            {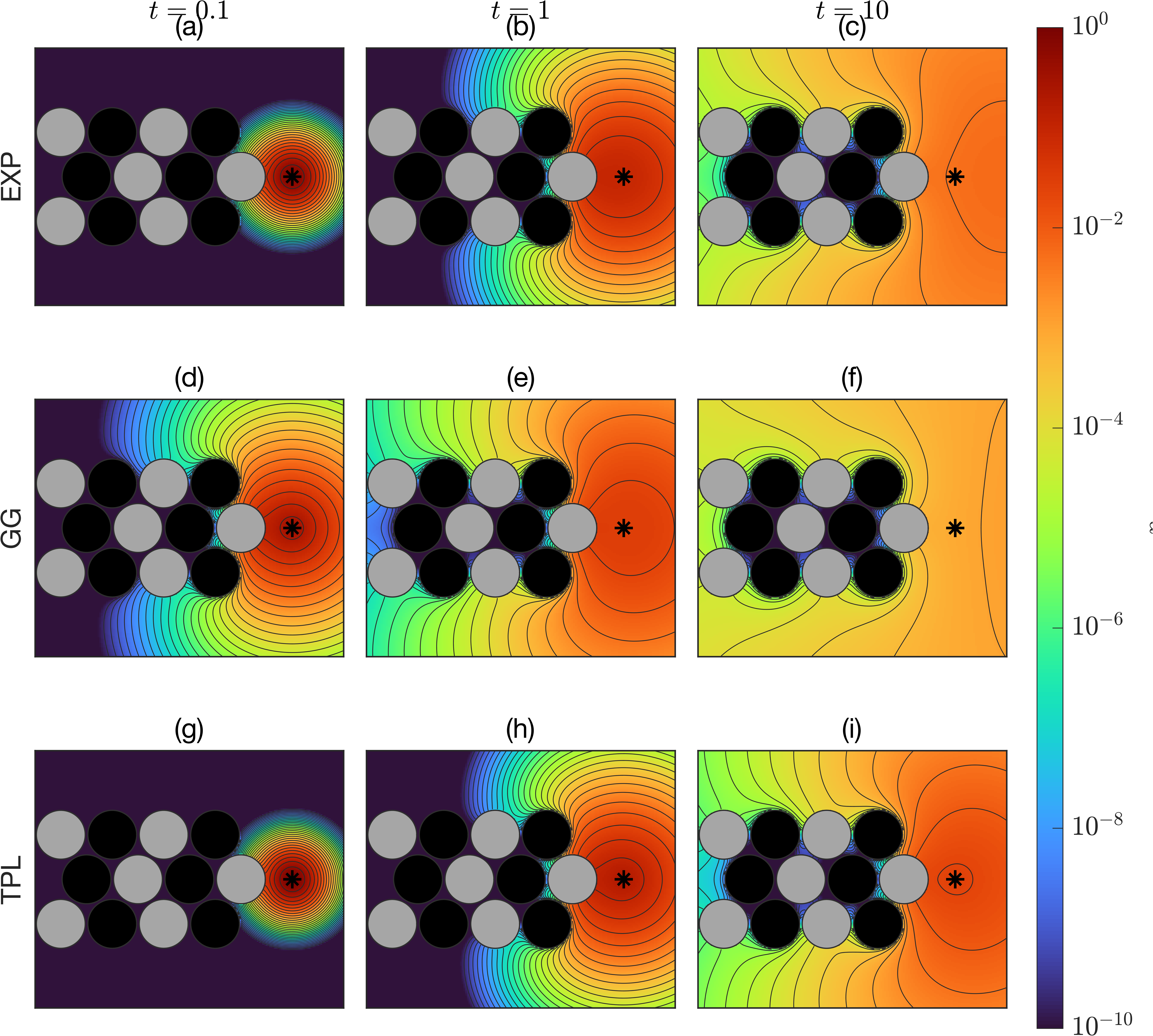}
    \end{minipage}
    \caption{Spatial probability density at $R=0.95$ in the checkerboard
    (left) and staggered (right) lattices. In each lattice, rows correspond to
    EXP, GG, and TPL, and columns to $t=0.1$, $1$, and $10$. All panels share
    a logarithmic density scale from $10^{-10}$ to $1$. White exterior pixels,
    if present, denote masked numerical values, not regions of zero density.}
    \label{fig:lattice_density}
\end{figure}

\FloatBarrier
\paragraph{Effect of temporal memory at fixed geometry}
\Cref{fig:lattice_density} compares spatial spreading and
penetration into the arrays for $R=0.95$ at $t=0.1$, $1$, and $10$.
For both arrays, GG exhibits substantially faster early-time
spreading than EXP and TPL. By $t=10$, all three kernels
show reduced density inside the array, whereas TPL retains
more probability density near the release location.
The staggered arrangement further restricts penetration
through the source-facing passages.

As in the Faraday-cage example, we compare the original
waiting-time parameters with a second set for which
$\langle t\rangle=1$ for all kernels.

\begin{figure}[htbp]
    \centering
    \includegraphics[width=0.83\linewidth]{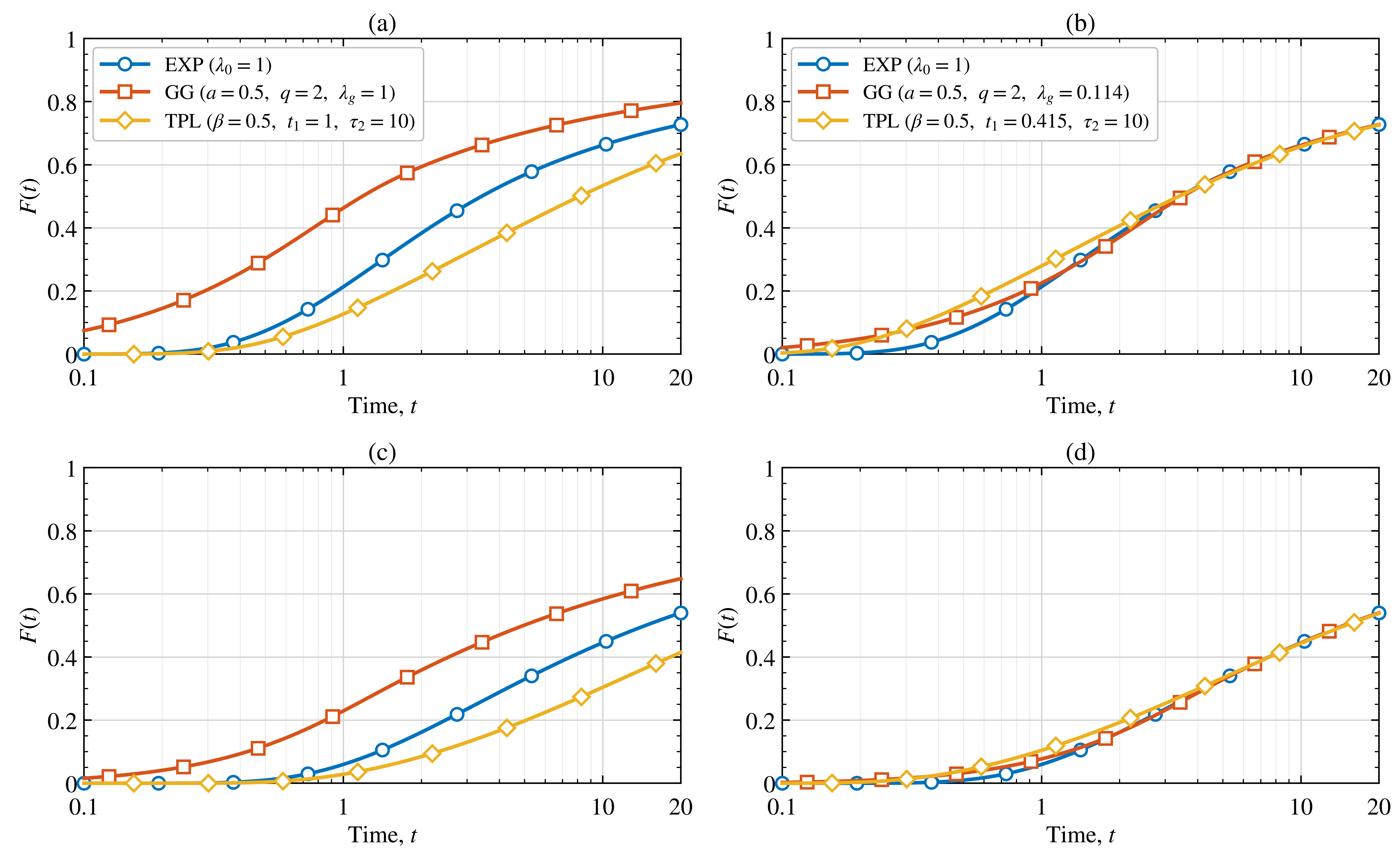}
    \caption{Cumulative capture for EXP, GG, and TPL at $R=0.95$.
    Top: checkerboard; bottom: staggered lattice.
    Left: original waiting-time parameters; right: equal
    mean waiting times ($\langle t\rangle=1$).}
    \label{fig:lattice_fixed_memory}
\end{figure}

\Cref{fig:lattice_fixed_memory}(a,c) shows that, with the
original parameters, GG produces earlier capture than EXP,
while TPL delays capture. At $t=20$, the cumulative capture
probabilities for EXP, GG, and TPL are approximately
$0.73$, $0.80$, and $0.63$ for the checkerboard and
$0.54$, $0.65$, and $0.41$ for the staggered lattice.

When the mean waiting times are matched (\cref{fig:lattice_fixed_memory}(b,d)), the curves nearly coincide at moderate times and differ only during the early transient.

\FloatBarrier
\paragraph{Interplay of lattice geometry and temporal memory}
For each waiting-time law, we vary the common radius $R$
while keeping the circle centers and release point fixed.
Unlike the Faraday cage, increasing $R$ both enlarges
the absorbing collectors and narrows the passages between circles.

\begin{figure}[htbp]
    \centering
    \includegraphics[width=0.95\linewidth]
        {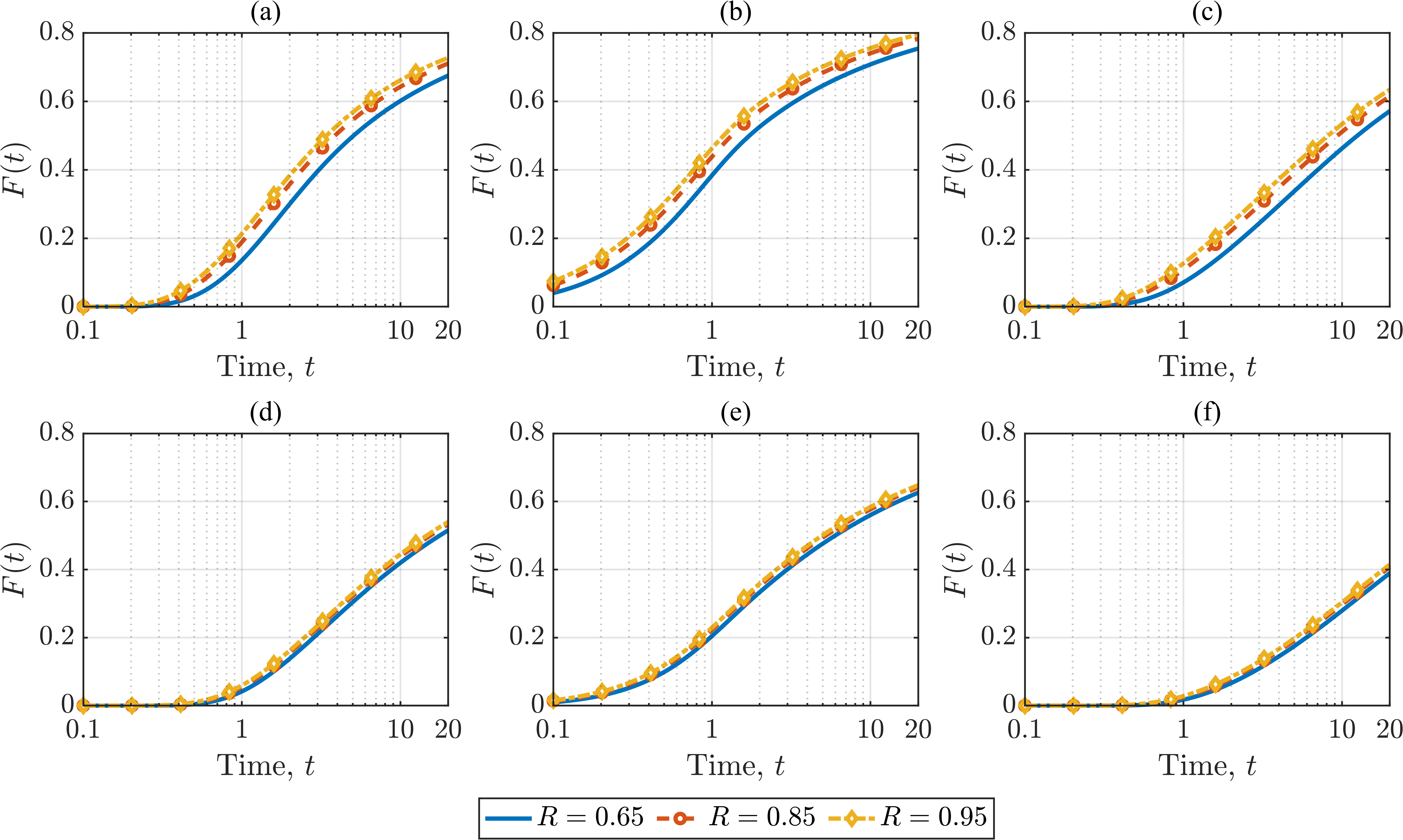}
\caption{Cumulative capture for the checkerboard (a--c)
and staggered (d--f) lattices for $R=0.65,0.85,0.95$.
Columns correspond to EXP, GG, and TPL with mean waiting
times $\langle t\rangle=1$, $0.338$, and $2.411$, respectively.}
    \label{fig:lattice_radius_memory}
\end{figure}

For all three waiting-time laws, cumulative capture increases
with $R$, more markedly in the checkerboard lattice
(\cref{fig:lattice_radius_memory}).
The enhanced capture associated with larger collectors
outweighs the reduced accessibility of the lattice interior.

The staggered lattice exhibits smaller cumulative capture
than the checkerboard over the examined time interval.
Although the distance from the source to the front reflector
is identical, the nearest collector centers are at distances
$\sqrt{12}$ and $\sqrt{8}$, respectively.
The differences therefore reflect both lattice arrangement
and collector accessibility.

\FloatBarrier
\section{Conclusions}
\label{sec:conclusions}

We developed a semi-analytical framework for non-Markovian
diffusion and first-passage statistics in two-dimensional domains
containing multiple absorbing and reflecting circular boundaries.
The formulation combines a continuous-time random walk description
of temporal memory with a Fourier--Bessel multipole expansion of
the Laplace-domain transport equation, explicitly accounting for
interactions between neighboring boundaries without requiring
spatial discretization of the domain.

The accuracy of the method was assessed through convergence studies,
and, for the EXP kernel with five absorbing traps, by comparison with an independent solver.
Comparison with matched asymptotic solutions provides additional
verification in the small-radius limit, while the full multipole
formulation accommodates larger, closely spaced circular boundaries.

The numerical results demonstrate that waiting-time statistics
influence the timing and temporal distribution of particle capture.
Although finite-mean waiting-time distributions recover effective
Fickian behavior at sufficiently long times, their early-time first-passage statistics differ. When the mean waiting times are matched, the cumulative capture curves nearly coincide at moderate times. The Gamma waiting-time distribution with shape $\kappa=2$ leads
to a damped wave equation exhibiting finite-speed propagation,
in contrast to classical diffusion. The resulting sharp wavefronts
present additional challenges for numerical Laplace inversion and
limit the applicability of small-radius asymptotic approximations
at early times.

The Faraday-cage configuration demonstrates the combined influence
of geometric confinement and temporal memory on particle capture.
Increasing the reflector radii restricts access to the central
absorber, whereas the waiting-time distribution controls the
temporal evolution of capture. The Fourier--Bessel formulation
also resolves local density variations within narrow gaps between
closely spaced obstacles.

In mixed absorbing--reflecting lattices, the spatial arrangement
of the circles influences particle capture. For the release
locations considered, cumulative capture is lower in the
staggered lattice than in the checkerboard configuration.
At fixed geometry, temporal memory influences capture
primarily through the mean waiting time.

Although particle deformation and pore-scale interactions are not
explicitly resolved, their influence on residence-time statistics
can be represented through appropriate waiting-time distributions.
The proposed framework therefore provides a basis for investigating
non-Fickian transport and capture of flexible microfibers and other
deformable particles in microstructured media. Future developments
may include more general obstacle geometries, spatially heterogeneous
memory kernels, and explicit coupling between particle deformation,
surface interactions, and transport.

\appendix

\section{Evaluation of the kernel transforms}
\label{appendix:kernel_transforms}
The numerical inversion requires $\widehat\psi(s)$ and
$\widehat M(s)$ at every
de~Hoog node $s_j$.
For $t\in[10^{-4},10^{4}]$ these nodes range from
$|s|\approx5\times10^{-4}$ to $|s|\approx7\times10^{4}$, so each kernel must
be evaluated accurately in two opposite regimes. At large $|s|$, series
expansions in $s$ suffer catastrophic cancellation. At small $|s|$,
$1-\widehat\psi(s)\approx s\langle t\rangle$, so forming $\widehat M$ from
$\widehat\psi$ loses about $\log_{10}(1/|s|)$ significant digits. Below we
give, for each kernel, a representation that is free of both difficulties.
All representations were checked against direct quadrature of
$\int_0^\infty e^{-st}\psi(t)\,dt$ in 40-digit arithmetic at nodes spanning
the full range above.

\paragraph{Exponential kernel}
Both quantities are elementary,
$\widehat\psi_{\mathrm{EXP}}(s)=\lambda_0/(s+\lambda_0)$ and
$\widehat M_{\mathrm{EXP}}(s)=\lambda_0$, and no numerical issue arises.

\paragraph{Truncated power-law kernel}
The closed form \cref{eq:psi_tpl_laplace} requires the upper incomplete gamma
function $\Gamma(-\beta,z)$ at complex $z=t_1s+1/\tau_2$, which standard
libraries do not provide. Instead, we write the time-domain density as
$\psi_{\mathrm{TPL}}(t)\propto e^{-t/t_2}(1+t/t_1)^{-1-\beta}$ and use
\[
(1+t/t_1)^{-1-\beta}
=\frac{1}{\Gamma(1+\beta)}\int_0^\infty u^{\beta}e^{-u(1+t/t_1)}\,du.
\]
Integrating over $t$ first gives
\begin{equation}
\widehat\psi_{\mathrm{TPL}}(s)=\frac{I(s)}{I(0)},
\qquad
I(s)=\int_0^\infty\frac{u^{\beta}e^{-u}}{u+c_0+t_1s}\,du,
\qquad c_0=\frac{1}{\tau_2}.
\label{eq:psi_tpl_integral}
\end{equation}
Subtracting the two integrals removes the cancellation in $1-\widehat\psi$
analytically:
\begin{equation}
\widehat M_{\mathrm{TPL}}(s)=\frac{I(s)}{t_1\,J(s)},
\qquad
J(s)=\int_0^\infty\frac{u^{\beta}e^{-u}}{(u+c_0)(u+c_0+t_1s)}\,du,
\label{eq:M_tpl_integral}
\end{equation}
which also gives $\langle t\rangle_{\mathrm{TPL}}=1/\widehat M_{\mathrm{TPL}}(0)
=t_1J(0)/I(0)$, or in closed form
\begin{equation}
\langle t\rangle_{\mathrm{TPL}}=t_2\left[\frac{\tau_2^{\beta}e^{-1/\tau_2}}{\Gamma(-\beta,1/\tau_2)}-\beta-\frac{1}{\tau_2}\right].
\label{eq:TPL_mean}
\end{equation}
For $\Re s\ge0$ the denominators in
\crefrange{eq:psi_tpl_integral}{eq:M_tpl_integral} do not vanish, the
weight $u^{\beta}e^{-u}$ is positive, and both integrals are evaluated
by adaptive quadrature. For $\beta=0.5$, $t_1=1$, $\tau_2=10$,
\cref{eq:psi_tpl_integral} agrees with \cref{eq:psi_tpl_laplace} to working
precision, and $\langle t\rangle_{\mathrm{TPL}}=2.4113$.

\paragraph{Generalized gamma kernel}
Expanding $e^{-st}$ in the Laplace transform of
\cref{eq:mixed_psi_GG_time} and integrating term by term yields
\begin{equation}
    \widehat{\psi}_{\mathrm{GG}}(s)
    =
    \frac{1}{\Gamma(a/q)}
    \sum_{n=0}^{\infty}
    \frac{(-s)^n}{n!}
    \lambda_g^{-n/q}
    \Gamma\!\left(\frac{a+n}{q}\right).
    \label{eq:psi_GG_series}
\end{equation}
The series converges for all complex $s$ when $q>1$, has radius
of convergence $\lambda_g$ when $q=1$, and has zero radius of
convergence when $0<q<1$. Even for $q>1$, its numerical evaluation
at large $|s|$ suffers from severe cancellation.

For $q=2$, the value used in this work, the transform has the closed form
\begin{equation}
    \widehat{\psi}_{\mathrm{GG}}(s)
    =
    \frac{\Gamma((a+1)/2)}{\sqrt{\pi}}\,
    U\!\left(\frac{a}{2},\frac{1}{2},
    \frac{s^2}{4\lambda_g}\right),
    \qquad \Re(s)>0,
    \label{eq:psi_GG_p2}
\end{equation}
where $U$ is Tricomi's confluent hypergeometric function on its principal
branch. This follows from \cite[Eq.~3.462.1]{gradshteyn2007} and
\cite[\S12.7(iv)]{dlmf}.

In the simulations, the transform is evaluated by adaptive
quadrature after the substitution $t=v^{1/a}$, which removes the
endpoint singularity $t^{a-1}$ present for $a<1$:
\begin{equation}
    \widehat{\psi}_{\mathrm{GG}}(s)
    =
    \frac{q\lambda_g^{a/q}}{a\Gamma(a/q)}
    \int_0^\infty
    \exp\!\left(-sv^{1/a}-\lambda_gv^{q/a}\right)\,dv,
    \qquad \Re(s)\ge0.
    \label{eq:psi_GG_quad}
\end{equation}
This representation holds for any $a,q>0$. For $q=2$ it agrees with \cref{eq:psi_GG_p2} to a relative error below $10^{-24}$, in 25-digit arithmetic, at sampled inversion nodes for $t\in[10^{-4},10^4]$.

For small $|s|$ and $q>1$, cancellation in
$1-\widehat{\psi}_{\mathrm{GG}}(s)$ is avoided by canceling the common factor $s$ analytically in \cref{eq:mixed_psi_GG_time}:
\begin{equation}
    \widehat M_{\mathrm{GG}}(s)
    =
    \widehat{\psi}_{\mathrm{GG}}(s)
    \left[
    \frac{1}{\Gamma(a/q)}
    \sum_{n=1}^{\infty}
    \frac{(-1)^{n+1}s^{n-1}}{n!}
    \lambda_g^{-n/q}
    \Gamma\!\left(\frac{a+n}{q}\right)
    \right]^{-1}.
    \label{eq:M_GG_small_s}
\end{equation}
This representation gives
$\widehat M_{\mathrm{GG}}(0)=1/\langle t\rangle_{\mathrm{GG}}$ exactly.
We use \cref{eq:M_GG_small_s} when the magnitude of the largest
term in the denominator series does not exceed $10^3$ times
the magnitude of its sum, so that at most about three digits are lost. Otherwise, the defining expression
$\widehat M=s\widehat\psi/(1-\widehat\psi)$ is used. For $a=0.5$, $q=2$, $\lambda_g=1$, the switch occurs near $|s|\approx6$, where $|1-\widehat\psi_{\mathrm{GG}}|>0.6$, so the defining expression involves no significant cancellation.

\section{Entries of the coupling matrices (Absorbing and Reflecting)}
\label{appendix:EntriesofCouplingMatricesND}

Let
\begin{equation}
\eta_k=\alpha R_k,
\qquad
\eta_\ell=\alpha R_\ell,
\qquad
\delta_{k\ell}=\alpha d_{k\ell}.
\label{eq:app_eta_delta}
\end{equation}

All entries carry the common factor
\begin{equation}
\mu_{mn}(\mathbf T_{k\ell})=(-1)^n\,\frac{\mathcal S_{m,k}}{\mathcal Q_{n,\ell}},
\qquad m,n=0,1,\ldots,N,
\label{eq:app_mu}
\end{equation}
where $\mathcal Q_{n,\ell}$ and $\mathcal S_{m,k}$ are given in \cref{eq:mixed_radial_basis} and \cref{eq:mixed_source_receiver_factor}, and $\mathbf T_{k\ell}$ denotes any of the four interaction matrices. Written
out, the factor for each pair of boundary types is
\begin{equation}
\begin{array}{c|c|c|c}
\text{Matrix} & \text{Receiving circle } k & \text{Source circle } \ell & \mu_{mn}(\mathbf T_{k\ell})\\ \hline
\mathbf F_{k\ell} & \mathcal D & \mathcal D &
\displaystyle(-1)^n\,\frac{I_m(\eta_k)}{K_n(\eta_\ell)}\\[3mm]
\mathbf G_{k\ell} & \mathcal D & \mathcal N &
\displaystyle(-1)^n\,\frac{I_m(\eta_k)}{\alpha K_n'(\eta_\ell)}\\[3mm]
\mathbf H_{k\ell} & \mathcal N & \mathcal D &
\displaystyle(-1)^n\,\frac{\alpha I_m'(\eta_k)}{K_n(\eta_\ell)}\\[3mm]
\mathbf L_{k\ell} & \mathcal N & \mathcal N &
\displaystyle(-1)^n\,\frac{I_m'(\eta_k)}{K_n'(\eta_\ell)}
\end{array}
\label{eq:app_mu_table}
\end{equation}
The entries below hold for every
$\mathbf T_{k\ell}\in\{\mathbf F_{k\ell},\mathbf G_{k\ell},\mathbf H_{k\ell},\mathbf L_{k\ell}\}$;
only $\mu_{mn}$ changes with the boundary types.

The cosine-to-cosine matrix
$\mathbf T_{k\ell}^{AA}\in\mathbb C^{(N+1)\times(N+1)}$ has entries
\begin{equation}
\left(\mathbf T_{k\ell}^{AA}\right)_{0,0}
=
\mu_{00}(\mathbf T_{k\ell})\,
K_0(\delta_{k\ell}),
\label{eq:app_TAA00}
\end{equation}
\begin{equation}
\left(\mathbf T_{k\ell}^{AA}\right)_{0,n}
=
\mu_{0n}(\mathbf T_{k\ell})\,
K_n(\delta_{k\ell})
\cos(n\phi_{k\ell}),
\qquad n=1,\ldots,N,
\label{eq:app_TAA0n}
\end{equation}
\begin{equation}
\left(\mathbf T_{k\ell}^{AA}\right)_{m,0}
=
2\mu_{m0}(\mathbf T_{k\ell})\,
K_m(\delta_{k\ell})
\cos(m\phi_{k\ell}),
\qquad m=1,\ldots,N,
\label{eq:app_TAAm0}
\end{equation}
and, for $m,n\geq 1$,
\begin{equation}
\left(\mathbf T_{k\ell}^{AA}\right)_{m,n}
=
\mu_{mn}(\mathbf T_{k\ell})
\big[
K_{|m-n|}(\delta_{k\ell})
\cos((n-m)\phi_{k\ell})
+
K_{m+n}(\delta_{k\ell})
\cos((n+m)\phi_{k\ell})
\big].
\label{eq:app_TAAmn}
\end{equation}

The sine-to-cosine matrix
$\mathbf T_{k\ell}^{AB}\in\mathbb C^{(N+1)\times N}$ has entries
\begin{equation}
\left(\mathbf T_{k\ell}^{AB}\right)_{0,n}
=
\mu_{0n}(\mathbf T_{k\ell})\,
K_n(\delta_{k\ell})
\sin(n\phi_{k\ell}),
\qquad n=1,\ldots,N,
\label{eq:app_TAB0n}
\end{equation}
and, for $m,n\geq 1$,
\begin{equation}
\left(\mathbf T_{k\ell}^{AB}\right)_{m,n}
=
\mu_{mn}(\mathbf T_{k\ell})
\big[
K_{|m-n|}(\delta_{k\ell})
\sin((n-m)\phi_{k\ell})
+
K_{m+n}(\delta_{k\ell})
\sin((n+m)\phi_{k\ell})
\big].
\label{eq:app_TABmn}
\end{equation}

The cosine-to-sine matrix
$\mathbf T_{k\ell}^{BA}\in\mathbb C^{N\times(N+1)}$ has entries
\begin{equation}
\left(\mathbf T_{k\ell}^{BA}\right)_{m,0}
=
2\mu_{m0}(\mathbf T_{k\ell})\,
K_m(\delta_{k\ell})
\sin(m\phi_{k\ell}),
\qquad m=1,\ldots,N,
\label{eq:app_TBAm0}
\end{equation}
and, for $m,n\geq 1$,
\begin{equation}
\left(\mathbf T_{k\ell}^{BA}\right)_{m,n}
=
\mu_{mn}(\mathbf T_{k\ell})
\big[
-
K_{|m-n|}(\delta_{k\ell})
\sin((n-m)\phi_{k\ell})
+
K_{m+n}(\delta_{k\ell})
\sin((n+m)\phi_{k\ell})
\big].
\label{eq:app_TBAmn}
\end{equation}

The sine-to-sine matrix
$\mathbf T_{k\ell}^{BB}\in\mathbb C^{N\times N}$ has entries, for
$m,n\geq 1$,
\begin{equation}
\left(\mathbf T_{k\ell}^{BB}\right)_{m,n}
=
\mu_{mn}(\mathbf T_{k\ell})
\big[
K_{|m-n|}(\delta_{k\ell})
\cos((n-m)\phi_{k\ell})
-
K_{m+n}(\delta_{k\ell})
\cos((n+m)\phi_{k\ell})
\big].
\label{eq:app_TBBmn}
\end{equation}

\section*{Acknowledgments}
A.E.L. acknowledges support from the NSF under grant DMS-2052636.
This research was supported in part by grants from the NSF (DMS-2235451) and
Simons Foundation (MPS-NITMB-00005320) to the NSF-Simons National Institute
for Theory and Mathematics in Biology (NITMB).

\section*{Disclosure on AI use}
Claude (Anthropic) and ChatGPT (OpenAI) were used in preparing this manuscript
to edit and draft portions of the text, including some mathematical
derivations and arguments, to assist in writing code for the numerical
simulations and figures, to create schematic figures, to restyle figures, to check derivations and
cross-references, and to verify selected numerical values with independently
written code. The authors assume responsibility for all content.

\bibliographystyle{siamplain}
\bibliography{references}

@book{abramowitz1964,author={Abramowitz, M. and Stegun, I. A.},title={Handbook of Mathematical Functions with Formulas, Graphs, and Mathematical Tables},series={Applied Mathematics Series},number={55},publisher={National Bureau of Standards},address={Washington, DC},year={1964}}

@article{berkowitz2006,author={Berkowitz, B. and Cortis, A. and Dentz, M. and Scher, H.},title={Modeling non-{F}ickian transport in geological formations as a continuous time random walk},journal={Rev. Geophys.},volume={44},number={2},pages={RG2003},year={2006}}

@article{bijeljic2011signature,author={Bijeljic, B. and Mostaghimi, P. and Blunt, M. J.},title={Signature of non-{F}ickian solute transport in complex heterogeneous porous media},journal={Phys. Rev. Lett.},volume={107},number={20},pages={204502},year={2011}}

@article{bijeljic2013predictions,author={Bijeljic, B. and Raeini, A. and Mostaghimi, P. and Blunt, M. J.},title={Predictions of non-{F}ickian solute transport in different classes of porous media using direct simulation on pore-scale images},journal={Phys. Rev. E},volume={87},number={1},pages={013011},year={2013}}

@article{Lindsay2022,author={Cherry, J. and Lindsay, A. E. and Navarro Hern{\'a}ndez, A. and Quaife, B.},title={Trapping of planar {B}rownian motion: {F}ull first passage time distributions by kinetic {M}onte {C}arlo, asymptotic, and boundary integral methods},journal={Multiscale Model. Simul.},volume={20},number={4},pages={1284--1314},year={2022},doi={10.1137/21M146380X}}

@article{cherry2025,author={Cherry, J. and Lindsay, A. E. and Quaife, B. D.},title={Boundary integral methods for particle diffusion in complex geometries: {S}hielding, confinement, and escape},journal={J. Comput. Phys.},volume={534},pages={114032},year={2025}}

@article{cortis2004numerical,author={Cortis, A. and Gallo, C. and Scher, H. and Berkowitz, B.},title={Numerical simulation of non-{F}ickian transport in geological formations with multiple-scale heterogeneities},journal={Water Resour. Res.},volume={40},number={4},pages={W04209},year={2004},doi={10.1029/2003WR002750}}

@article{dentz2004time,author={Dentz, M. and Cortis, A. and Scher, H. and Berkowitz, B.},title={Time behavior of solute transport in heterogeneous media: {T}ransition from anomalous to normal transport},journal={Adv. Water Resour.},volume={27},number={2},pages={155--173},year={2004}}

@article{dentz2008transport,author={Dentz, M. and Scher, H. and Holder, D. and Berkowitz, B.},title={Transport behavior of coupled continuous-time random walks},journal={Phys. Rev. E},volume={78},number={4},pages={041110},year={2008}}

@article{dentz2018mechanisms,author={Dentz, M. and Icardi, M. and Hidalgo, J. J.},title={Mechanisms of dispersion in a porous medium},journal={J. Fluid Mech.},volume={841},pages={851--882},year={2018}}

@misc{dlmf,key={DLMF},title={{NIST} {D}igital {L}ibrary of {M}athematical {F}unctions},howpublished={\url{https://dlmf.nist.gov/}},note={F. W. J. Olver et al., eds.}}

@article{DuLiuYu2005,author={Du, Q. and Liu, C. and Yu, P.},title={{FENE} dumbbell model and its several linear and nonlinear closure approximations},journal={Multiscale Model. Simul.},volume={4},number={3},pages={709--731},year={2005},doi={10.1137/040612038}}

@article{gordeliy2008,author={Gordeliy, E. and Crouch, S. L. and Mogilevskaya, S. G.},title={Transient heat conduction in a medium with two circular cavities: {S}emi-analytical solution},journal={Int. J. Heat Mass Transf.},volume={51},pages={3556--3570},year={2008},doi={10.1016/j.ijheatmasstransfer.2007.10.021}}

@book{gradshteyn2007,author={Gradshteyn, I. S. and Ryzhik, I. M.},title={Table of Integrals, Series, and Products},publisher={Academic Press},address={Amsterdam},edition={7th},year={2007}}

@article{HyonDuLiu2008,author={Hyon, Y. and Du, Q. and Liu, C.},title={An enhanced macroscopic closure approximation to the micro-macro {FENE} model for polymeric materials},journal={Multiscale Model. Simul.},volume={7},number={2},pages={978--1002},year={2008},doi={10.1137/070708287}}

@article{LaCroix2026,author={La Croix, H. and Lindsay, A. E.},title={The lightning method for the heat equation},journal={J. Sci. Comput.},volume={107},number={1},pages={12},year={2026},doi={10.1007/s10915-026-03222-x}}

@article{LinLiuZhang2007,author={Lin, F.-H. and Liu, C. and Zhang, P.},title={On a micro-macro model for polymeric fluids near equilibrium},journal={Comm. Pure Appl. Math.},volume={60},number={6},pages={838--866},year={2007},doi={10.1002/cpa.20159}}

@article{lindsay2016hybrid,author={Lindsay, A. E. and Spoonmore, R. T. and Tzou, J. C.},title={Hybrid asymptotic-numerical approach for estimating first-passage-time densities of the two-dimensional narrow capture problem},journal={Phys. Rev. E},volume={94},number={4},pages={042418},year={2016}}

@article{metzler2000,author={Metzler, R. and Klafter, J.},title={The random walk's guide to anomalous diffusion: {A} fractional dynamics approach},journal={Phys. Rep.},volume={339},number={1},pages={1--77},year={2000}}

@article{nissan2019anomalous,author={Nissan, A. and Berkowitz, B.},title={Anomalous transport dependence on {P}{\'e}clet number, porous medium heterogeneity, and a temporally varying velocity field},journal={Phys. Rev. E},volume={99},number={3},pages={033108},year={2019}}

@article{rasoulzadeh2022anomalous,author={Rasoulzadeh, M.},title={Anomalous transport in a porous medium with randomly packed ellipse cavities},journal={Phys. Fluids},volume={34},number={12},year={2022}}

@article{scher1975,author={Scher, H. and Montroll, E. W.},title={Anomalous transit-time dispersion in amorphous solids},journal={Phys. Rev. B},volume={12},pages={2455--2477},year={1975}}

@book{watson1944,author={Watson, G. N.},title={A Treatise on the Theory of Bessel Functions},publisher={Cambridge University Press},address={Cambridge},edition={2nd},year={1944}}

@article{dehoog1982,
    author  = {de Hoog, F. R. and Knight, J. H. and Stokes, A. N.},
    title   = {An Improved Method for Numerical Inversion of {Laplace} Transforms},
    journal = {SIAM J. Sci. Statist. Comput.},
    volume  = {3},
    number  = {3},
    pages   = {357--366},
    year    = {1982},
    doi     = {10.1137/0903022}
}

@article{bressloff2013intracellular,author={Bressloff, P. C. and Newby, J. M.},title={Stochastic models of intracellular transport},journal={Rev. Mod. Phys.},volume={85},number={1},pages={135--196},year={2013},doi={10.1103/RevModPhys.85.135}}

@book{bressloff2014cell,author={Bressloff, P. C.},title={Stochastic Processes in Cell Biology},series={Interdisciplinary Applied Mathematics},publisher={Springer},address={Cham},year={2014},doi={10.1007/978-3-319-08488-6}}

@article{bressloff2015gated,author={Bressloff, P. C. and Lawley, S. D.},title={Stochastically gated diffusion-limited reactions for a small target in a bounded domain},journal={Phys. Rev. E},volume={92},number={6},pages={062117},year={2015},doi={10.1103/PhysRevE.92.062117}}

@article{bressloff2021narrow,author={Bressloff, P. C.},title={Asymptotic analysis of extended two-dimensional narrow capture problems},journal={Proc. R. Soc. A},volume={477},number={2246},pages={20200771},year={2021},doi={10.1098/rspa.2020.0771}}

@article{bressloff2022encounter,author={Bressloff, P. C.},title={Narrow capture problem: {A}n encounter-based approach to partially reactive targets},journal={Phys. Rev. E},volume={105},number={3},pages={034141},year={2022},doi={10.1103/PhysRevE.105.034141}}

@article{bressloff2023subdiffusion,author={Bressloff, P. C.},title={Encounter-based reaction-subdiffusion model {II}: partially absorbing traps and the occupation time propagator},journal={J. Phys. A},volume={56},number={43},pages={435005},year={2023},doi={10.1088/1751-8121/acfcf4}}

@article{grebenkov2020paradigm,author={Grebenkov, D. S.},title={Paradigm shift in diffusion-mediated surface phenomena},journal={Phys. Rev. Lett.},volume={125},number={7},pages={078102},year={2020},doi={10.1103/PhysRevLett.125.078102}}

@article{lawley2020reaction,author={Lawley, S. D.},title={Anomalous reaction-diffusion equations for linear reactions},journal={Phys. Rev. E},volume={102},number={3},pages={032117},year={2020},doi={10.1103/PhysRevE.102.032117}}

@article{lawley2020subdiffusion,author={Lawley, S. D.},title={Extreme statistics of anomalous subdiffusion following a fractional {F}okker--{P}lanck equation: subdiffusion is faster than normal diffusion},journal={J. Phys. A},volume={53},number={38},pages={385005},year={2020},doi={10.1088/1751-8121/aba39c}}

@article{trefethen2018,author={Trefethen, L. N.},title={Series solution of {L}aplace problems},journal={ANZIAM J.},volume={60},number={1},pages={1--26},year={2018},doi={10.1017/S1446181118000093}}

@article{gopal2019corner,author={Gopal, A. and Trefethen, L. N.},title={Solving {L}aplace problems with corner singularities via rational functions},journal={SIAM J. Numer. Anal.},volume={57},number={5},pages={2074--2094},year={2019},doi={10.1137/19M125947X}}

@article{gopal2019helmholtz,author={Gopal, A. and Trefethen, L. N.},title={New {L}aplace and {H}elmholtz solvers},journal={Proc. Natl. Acad. Sci. USA},volume={116},number={21},pages={10223--10225},year={2019},doi={10.1073/pnas.1904139116}}

@article{linton1990,author={Linton, C. M. and Evans, D. V.},title={The interaction of waves with arrays of vertical circular cylinders},journal={J. Fluid Mech.},volume={215},pages={549--569},year={1990},doi={10.1017/S0022112090002750}}

@book{martin2006,author={Martin, P. A.},title={Multiple Scattering: {I}nteraction of Time-Harmonic Waves with {$N$} Obstacles},publisher={Cambridge University Press},address={Cambridge},year={2006},doi={10.1017/CBO9780511735110}}

@article{greengard1994,author={Greengard, L. and Moura, M.},title={On the numerical evaluation of electrostatic fields in composite materials},journal={Acta Numer.},volume={3},pages={379--410},year={1994},doi={10.1017/S0962492900002464}}

@article{cheng1998,author={Cheng, H. and Greengard, L.},title={A method of images for the evaluation of electrostatic fields in systems of closely spaced conducting cylinders},journal={SIAM J. Appl. Math.},volume={58},number={1},pages={122--141},year={1998},doi={10.1137/S0036139996297614}}

@article{iyaniwura2021cluster,author={Iyaniwura, S. and Ward, M. J.},title={Asymptotic analysis for the mean first passage time in finite or spatially periodic {2D} domains with a cluster of small traps},journal={ANZIAM J.},volume={63},number={1},pages={1--22},year={2021},doi={10.1017/S1446181121000018}}

@article{dkebiec2023corotational,
  title={Corotational {H}ookean models of dilute polymeric fluids: existence of global weak solutions, weak-strong uniqueness, equilibration, and macroscopic closure},
  author={D{\k{e}}biec, Tomasz and S{\"u}li, Endre},
  journal={SIAM J. Math. Anal.},
  volume={55},
  number={1},
  pages={310--346},
  year={2023},
  doi={10.1137/22M149867X}
}

@article{bhattacharjee2019,author={Bhattacharjee, T. and Datta, S. S.},title={Bacterial hopping and trapping in porous media},journal={Nat. Commun.},volume={10},pages={2075},year={2019},doi={10.1038/s41467-019-10115-1}}

@article{cohen2025,author={Cohen, N. and Edery, Y. and Radian, A.},title={Pore-scale insights into microplastic fiber transport and retention in porous media},journal={Environ. Sci. Technol.},volume={59},number={50},pages={27657--27667},year={2025},doi={10.1021/acs.est.5c12359}}

@article{fouty2024,author={Fouty, T. T. and Engdahl, N. B.},title={Experimental visualization and modeling of the transport behaviors of monofilament microplastic fibers through an idealized porous media},journal={Water Resour. Res.},volume={60},number={11},pages={e2024WR037901},year={2024},doi={10.1029/2024WR037901}}

@article{meng2005,author={Meng, Y. and Li, Y. and Galvani, C. D. and Hao, G. and Turner, J. N. and Burr, T. J. and Hoch, H. C.},title={Upstream migration of \emph{Xylella fastidiosa} via pilus-driven twitching motility},journal={J. Bacteriol.},volume={187},number={16},pages={5560--5567},year={2005},doi={10.1128/JB.187.16.5560-5567.2005}}

@article{porra1997,author={Porr{\`a}, J. M. and Masoliver, J. and Weiss, G. H.},title={When the telegrapher's equation furnishes a better approximation to the transport equation than the diffusion approximation},journal={Phys. Rev. E},volume={55},number={6},pages={7771--7774},year={1997},doi={10.1103/PhysRevE.55.7771}}

@article{sinaasappel2025,author={Sinaasappel, R. and Fazelzadeh, M. and Hooijschuur, T. and Di, Q. and Jabbari-Farouji, S. and Deblais, A.},title={Locomotion of active polymerlike worms in porous media},journal={Phys. Rev. Lett.},volume={134},number={12},pages={128303},year={2025},doi={10.1103/PhysRevLett.134.128303}}

@article{amitai2012,author={Amitai, A. and Kupka, I. and Holcman, D.},title={Analysis of the mean first looping time of a rod-polymer},journal={Multiscale Model. Simul.},volume={10},number={2},pages={612--632},year={2012},doi={10.1137/110842624}}

@article{blanc2016,author={Blanc, E. and Engblom, S. and Hellander, A. and L{\"o}tstedt, P.},title={Mesoscopic modeling of stochastic reaction-diffusion kinetics in the subdiffusive regime},journal={Multiscale Model. Simul.},volume={14},number={2},pages={668--707},year={2016},doi={10.1137/15M1013110}}

@article{duroure2019,author={du Roure, O. and Lindner, A. and Nazockdast, E. N. and Shelley, M. J.},title={Dynamics of flexible fibers in viscous flows and fluids},journal={Annu. Rev. Fluid Mech.},volume={51},pages={539--572},year={2019},doi={10.1146/annurev-fluid-122316-045153}}

@article{mokhtari2019,author={Mokhtari, Z. and Zippelius, A.},title={Dynamics of active filaments in porous media},journal={Phys. Rev. Lett.},volume={123},number={2},pages={028001},year={2019},doi={10.1103/PhysRevLett.123.028001}}

@article{mommer2009,author={Mommer, M. S. and Lebiedz, D.},title={Modeling subdiffusion using reaction diffusion systems},journal={SIAM J. Appl. Math.},volume={70},number={1},pages={112--132},year={2009},doi={10.1137/070681648}}

@article{nykypanchuk2002,author={Nykypanchuk, D. and Strey, H. H. and Hoagland, D. A.},title={Brownian motion of {DNA} confined within a two-dimensional array},journal={Science},volume={297},pages={987--990},year={2002},doi={10.1126/science.1073277}}

@article{skaug2013,author={Skaug, M. J. and Mabry, J. and Schwartz, D. K.},title={Intermittent molecular hopping at the solid-liquid interface},journal={Phys. Rev. Lett.},volume={110},number={25},pages={256101},year={2013},doi={10.1103/PhysRevLett.110.256101}}

@article{grebenkov2020traps,
  author  = {Grebenkov, D. S.},
  title   = {Diffusion toward non-overlapping partially reactive spherical traps: {F}resh insights onto classic problems},
  journal = {J. Chem. Phys.},
  volume  = {152},
  number  = {24},
  pages   = {244108},
  year    = {2020},
  doi     = {10.1063/5.0012719}
}

\end{document}